\documentclass{amsart}

\usepackage{url}
\DeclareUnicodeCharacter{221E}{infinity}
\usepackage[T1]{fontenc}

\usepackage[utf8]{inputenc}
\usepackage[english]{babel}
\usepackage{lmodern}
\usepackage{xcolor}
\usepackage{amsmath,amssymb,amstext,amsthm}
\usepackage{mathrsfs}
\usepackage{mathtools}
\usepackage{todonotes}
\usepackage{xcolor}
\usepackage{esint}
\usepackage[shortlabels]{enumitem}
\usepackage{tikz-cd}
\usepackage[all,cmtip]{xy}

\usepackage[
colorlinks=true,
linkcolor=blue!50!black,
citecolor=green!40!black,
urlcolor=blue!70!black
]{hyperref}
\makeatletter
\AtBeginDocument{%
  \pdfstringdefDisableCommands{\def\and{; }}%
  \hypersetup{pdftitle={\@title},pdfauthor={\authors}}%
}
\makeatother

\usepackage{graphicx}
\usepackage{wrapfig}
\usepackage{microtype}
\usepackage[weather]{ifsym}
\usepackage{wasysym}
\usepackage{appendix}

\usepackage{accents} 

\usepackage{tikz}
\usetikzlibrary{
arrows,
arrows.meta,
calc,
positioning,
decorations.markings
}

\tikzset{arrow data/.style 2 args={
      decoration={
         markings,
         mark=at position #1 with {\arrow[scale=0.7]{#2}}}, 
         postaction=decorate}
}

\usetikzlibrary{matrix,arrows,decorations.pathmorphing,decorations.pathreplacing,decorations.markings}
\tikzset{
    dot/.style={circle,draw,fill,inner sep=1pt},
    arrow/.style={->,thick,shorten <=2pt,shorten >=2pt},
    twoarrow/.style={double,double distance=1.5pt,shorten <=9pt,shorten >=10pt,decoration={markings,mark=at position -8pt with {\arrow[scale=1.75]{>}}},preaction={decorate}},
    twoarrowlonger/.style={double,double distance=1.5pt,shorten <=5pt,shorten >=6pt,decoration={markings,mark=at position -4pt with {\arrow[scale=1.75]{>}}},preaction={decorate}},
    twoarrowshorter/.style={double,double distance=1.5pt,shorten <=13pt,shorten >=14pt,decoration={markings,mark=at position -12pt with {\arrow[scale=1.75]{>}}},preaction={decorate}},
    twoarrowshorthead/.style={double,double distance=1.5pt,shorten <=9pt,shorten >=20pt,decoration={markings,mark=at position -18pt with {\arrow[scale=1.75]{>}}},preaction={decorate}},
    threearrowpart1/.style={ thick,double,double distance=3pt,shorten <=9pt,shorten >=11pt},
    threearrowpart2/.style={ thick,shorten <=9pt,shorten >=10pt},
    threearrowpart3/.style={ shorten <=9pt,shorten >=10pt,decoration={markings,mark=at position -8pt with {\arrow[scale=3]{>}}},preaction={decorate}},
fourarrowpart1/.style={thick, double,double distance=4pt,shorten <=1pt,shorten >=2.75pt},
fourarrowpart2/.style={thick,  double,double distance=1pt,shorten <=1pt,shorten >=1.25pt,decoration={markings,mark=at position -.05pt with {\arrow[scale=3,ultra thin]{>}}},preaction={decorate} }
}

\tikzset{
strand/.style={
	line width=0.9pt,
	rounded corners
},
boundary/.style={
	line width=2.2pt,
	rounded corners
},
coupon/.style={
	draw,
	fill=white,
	inner sep=2pt,
	minimum width=9mm,
	minimum height=5mm
},
threecell/.style={
	circle,
	draw,
	fill=white,
	inner sep=1.2pt
},
cut/.style={
	dashed,
	red!70!black,
	line width=1pt
},
matearrow/.style={
	-{Latex[length=2.5mm]},
	line width=.8pt
},
labelbox/.style={
	align=center,
	text width=35mm
}
}

\usepackage{tensor}
\usepackage{faktor}
\usepackage{bbm}	

\usepackage[margin=30mm]{geometry}
\newcommand{\Cube}{\mybox[0pt]{7pt}{7pt}}
\newcommand{\mybox}[3][0pt]{\begingroup\fboxsep=-\fboxrule\fbox{\rule{#2}{0pt}\rule[#1]{0pt}{#3}}\endgroup}

\usepackage[noabbrev,nameinlink,capitalise,nosort]{cleveref}		

\theoremstyle{definition} 
\numberwithin{equation}{section}

\newtheorem{introtheorem}{Theorem}[section]

\newtheorem*{introdefin}{Definition}
\newtheorem{introprop}[introtheorem]{Proposition}
\newtheorem*{introrem}{Remark}
\newtheorem*{introexm}{Example}
\newtheorem*{introquest}{Question}

\newtheorem{theorem}{Theorem}[section]
\newtheorem*{theorem*}{Theorem}
\newtheorem{lemma}[theorem]{Lemma}
\newtheorem{cor}[theorem]{Corollary}
\newtheorem{prop}[theorem]{Proposition}
\newtheorem*{prop*}{Proposition}
\newtheorem{conj}[theorem]{Conjecture}

\newtheorem{constr}[theorem]{Construction}
\newtheorem{ex}[theorem]{Example}
\newtheorem*{ex*}{Example}

\newtheorem{defin}[theorem]{Definition}
\newtheorem*{defin*}{Definition}
\newtheorem{obs}[theorem]{Observation}
\newtheorem{reminder}[theorem]{Reminder}
\newtheorem{notat}[theorem]{Notation}

\newtheorem{rem}[theorem]{Remark}
\newtheorem*{rem*}{Remark}
\newtheorem{warning}[theorem]{Warning}

\crefname{rem}{Remark}{Remarks}
\crefname{notat}{Notation}{Notations}
\crefname{prop}{Proposition}{Propositions}
\crefname{cor}{Corollary}{Corollaries}
\crefname{defin}{Definition}{Definitions}
\crefname{thm}{Theorem}{Theorems}
\crefname{corollary}{Corollary}{Corollaries}
\crefname{introcor}{Corollary}{Corollaries}
\crefname{axioms}{Axiom}{Axioms}
\crefname{exercise}{Exercise}{Exercises}
\crefname{exercisenum}{Exercise}{Exercises}
\crefname{constr}{Construction}{Constructions}
\crefname{problem}{Problem}{Problems}
\crefname{theorem}{Theorem}{Theorems}
\crefname{introtheorem}{Theorem}{Theorems}
\crefname{introdefin}{Definition}{Definitions}
\crefname{introprop}{Proposition}{Propositions}
\crefname{introrem}{Remark}{Remarks}
\crefname{introexm}{Example}{Examples}
\crefname{introquest}{Question}{Questions}
\crefname{definition}{Definition}{Definitions}
\crefname{proposition}{Proposition}{Propositions}
\crefname{lemma}{Lemma}{Lemmas}
\crefname{lem}{Lemma}{Lemmas}
\crefname{remark}{Remark}{Remarks}
\crefname{obs}{Observation}{Observations}
\crefname{reminder}{Reminder}{Reminders}
\crefname{ex}{Example}{Examples}
\crefname{section}{Section}{Sections}
\crefname{subsection}{Subsection}{Subsections}
\crefname{summary}{Summary}{Summaries}
\crefname{warning}{Warning}{Warnings}
\crefname{part}{Part}{Parts}
\crefname{conj}{Conjecture}{Conjectures}
\crefname{quest}{Question}{Questions}

\Crefname{rem}{Remark}{Remarks}
\crefname{notat}{Notation}{Notations}
\Crefname{prop}{Proposition}{Propositions}
\Crefname{cor}{Corollary}{Corollaries}
\crefname{introcor}{Corollary}{Corollaries}
\Crefname{defin}{Definition}{Definitions}
\Crefname{thm}{Theorem}{Theorems}
\Crefname{corollary}{Corollary}{Corollaries}
\Crefname{axioms}{Axiom}{Axioms}
\Crefname{exercise}{Exercise}{Exercises}
\Crefname{exercisenum}{Exercise}{Exercises}
\Crefname{constr}{Construction}{Constructions}
\Crefname{problem}{Problem}{Problems}
\Crefname{theorem}{Theorem}{Theorems}
\Crefname{introtheorem}{Theorem}{Theorems}
\Crefname{introdefin}{Definition}{Definitions}
\Crefname{introprop}{Proposition}{Propositions}
\Crefname{introrem}{Remark}{Remarks}
\Crefname{introexm}{Example}{Examples}
\Crefname{introquest}{Question}{Questions}
\Crefname{definition}{Definition}{Definitions}
\Crefname{proposition}{Proposition}{Propositions}
\Crefname{lemma}{Lemma}{Lemmas}
\Crefname{lem}{Lemma}{Lemmas}
\Crefname{remark}{Remark}{Remarks}
\Crefname{obs}{Observation}{Observations}
\Crefname{reminder}{Reminder}{Reminders}
\Crefname{ex}{Example}{Examples}
\Crefname{section}{Section}{Sections}
\Crefname{subsection}{Subsection}{Subsections}
\Crefname{summary}{Summary}{Summaries}
\Crefname{warning}{Warning}{Warnings}
\Crefname{part}{Part}{Parts}
\Crefname{conj}{Conjecture}{Conjectures}
\Crefname{quest}{Question}{Questions}

\crefformat{nul}{(#2#1#3)} 
\crefname{nul}{}{}
\Crefformat{nul}{(#2#1#3)}
\Crefname{nul}{}{}

\newcommand{\N}{\mathbb{N}}

\newcommand{\E}{\mathbb{E}}

\newcommand{\To}{\Rightarrow}

\newcommand{\Hom}{\operatorname{Hom}}
\newcommand{\Endo}{\operatorname{End}}
\newcommand{\Fun}{\operatorname{Fun}}

\newcommand{\LinFun}{\Fun^\rL_{\mathcal{V}}}
\newcommand{\LinEnd}{\Endo^\rL_{\mathcal{V}}}

\newcommand{\Nat}{\operatorname{Nat}}
\newcommand{\Arr}{\operatorname{Arr}}
\newcommand{\Ind}{\operatorname{Ind}}
\newcommand{\lInd}{\Ind_{\tav}}

\newcommand{\iHom}{\underline{\Hom}}

\newcommand{\RMod}{\operatorname{RMod}}
\newcommand{\Mod}{\operatorname{Mod}}

\newcommand{\Spc}{\mathcal{S}}
\newcommand{\Sp}{\mathcal{S} {p}}
\newcommand{\Spcn}{\Sp^{\mathrm{cn}}}
\newcommand{\Spaces}{\Spc}

\newcommand{\Ab}{\operatorname{Ab}}

\newcommand{\Set}{\operatorname{Set}}

\newcommand{\id}{\mathrm{id}}
\newcommand{\ev}{\mathrm{ev}}

\newcommand{\BMod}[2]{{}_{#1 \!} \operatorname{Bimod}_{#2}}

\newcommand{\Alg}{\operatorname{Alg}}
\newcommand{\CAlg}{\operatorname{CAlg}}
\newcommand{\CMon}{\operatorname{CMon}}

\newcommand{\PrL}{\operatorname{Pr}^{\mathrm{L}}}
\newcommand{\PrR}{\operatorname{Pr}^{\mathrm{R}}}
\newcommand{\PrV}{\Pr_{\mathcal{V}}}

\newcommand{\PrW}{\Pr_{\mathcal{W}}}
\newcommand{\PrViL}{\operatorname{Pr}_\mathcal{V}^{\mathrm{iL}}}
\renewcommand{\Pr}{\operatorname{Pr}\nolimits}
\newcommand{\Prk}{\Pr_\kappa}

\newcommand{\Map}{\operatorname{Map}}

\newcommand{\pb}{\arrow[dr, phantom, "\scalebox{1}{$\lrcorner$}" , very near start, color=black]}
\newcommand{\po}{\arrow[dr, phantom, "\ulcorner", very near end]}

\newcommand{\PSh}{{\mathcal{P}}} 
\newcommand{\lPSh}{\hat{\PSh}}

\newcommand{\PShV}{{\PSh_\mathcal{V}}}
\newcommand{\PShW}{{\PSh_\mathcal{W}}}
\newcommand{\coPShV}{\mathop{\PSh^{\vee\!}_{\cV}}\nolimits}

\newcommand{\Retr}{\mathrm{Retr}}
\newcommand{\Idem}{\mathrm{Idem}}

\newcommand{\Adj}{\mathrm{Adj}}

\newcommand{\LMod}{\mathrm{LMod}}

\newcommand{\Mul}{\operatorname{Mul}}

\newcommand{\kerodon}[1]{\cite[\href{https://kerodon.net/tag/#1}{Tag #1}]{kerodon}}

\newcommand{\PrVag}{\Pr_{\cV \mathrm{, ag}}}
\newcommand{\Ag}[1]{\Pr^{\mathrm{iL}}_{{#1}\mathrm{, ag}}}
\newcommand{\AgV}{\Ag{\mathcal{V}}}

\newcommand{\lPr}{\widehat{\Pr}}

\newcommand{\FunV}{\Fun^{\cV}}

\newcommand{\ob}{ob}

\newcommand{\FreeV}{\operatorname{Free}\nolimits^{\mathcal{V}}} 

\newcommand{\op}{\mathrm{op}}

\newcommand{\rig}{\mathrm{rig}}

\newcommand{\rev}{\mathrm{rev}}
\newcommand{\at}{\mathrm{at}}
\newcommand{\co}{\mathrm{co}}

\renewcommand{\Im}{\operatorname{Im}}

\newcommand{\Cat}{\mathrm{Cat}}
\newcommand{\Catcolim}{\widehat{\Cat} {}^{\mathrm{colim}}}

\newcommand{\CCat}{\Cat_+}
\newcommand{\CCatV}{\CCat(\mathcal{V})}
\newcommand{\CatV}{\Cat(\mathcal{V})}

\newcommand{\vCat}{\mathrm{vCat}}
\newcommand{\lvCat}{\widehat{\vCat}}

\newcommand{\lCat}{\widehat{\Cat}}

\newcommand{\vCatV}{\vCat(\mathcal{V})}

\newcommand{\Enr}{\mathop{\mathcal{E}nr}\nolimits}
\newcommand{\Enrp}{\mathop{\mathcal{E}nr_{+}}\nolimits}

\newcommand{\ICat}{\mathbb{C}\mathrm{at}}

\newcommand{\ICatcolim}{\widehat{\ICat} {}^{\mathrm{colim}}}

\newcommand{\Prof}{\mathrm{Prof}}

\newcommand{\IPr}{\mathbb{P}\mathrm{r}}

\newcommand{\ItwoPr}{2\IPr}
\newcommand{\twoPrV}{2\!\Pr_{\mathcal{V}}}

\newcommand{\ItwoPrV}{\ItwoPr_{\mathcal{V}}}

\newcommand{\IPrV}{\IPr_{\cV}}

\newcommand{\IPShV}{\mathbb{P}_{\mathcal{V}}}

\newcommand{\nCat}{n\Cat}
\newcommand{\vnCat}{\mathrm{v} n\Cat}

\newcommand{\twoCat}{2\Cat}

\newcommand{\inftyCat}{\infty\Cat}

\newcommand{\nminusCat}{(n-1)\Cat}
\newcommand{\nplusCat}{(n+1)\Cat}

\newcommand{\xCat}[1]{{#1}\Cat}

\newcommand{\xCCat}[1]{{#1}\CCat}

\newcommand{\nCCat}{n\CCat}
\newcommand{\nmCCat}{(n-1)\CCat}
\newcommand{\RigCat}{2\Cat^{\mathrm{rig}}}
\newcommand{\RignCat}{n\Cat^{\mathrm{rig}}}
\newcommand{\RignmCat}{(n-1)\Cat^{\mathrm{rig}}}

\newcommand{\CCV}[1]{\widehat{#1} {}^{\cV}}

\newcommand{\iNat}{\underline{\Nat}}
\newcommand{\oplax}{\mathrm{oplax}}
\newcommand{\lax}{\mathrm{lax}}
\newcommand{\Funoplax}{\Fun^{\oplax}}
\newcommand{\Funlax}{\Fun^{\lax}}
\newcommand{\Funmoplax}{\Fun^{m\oplax}}
\newcommand{\Funmlax}{\Fun^{m\lax}}
\newcommand{\Arroplax}{\Arr^{\oplax}}
\newcommand{\Arrlax}{\Arr^{\lax}}

\newcommand{\Funoneoplax}{\Fun^{1\oplax}}
\newcommand{\Funonelax}{\Fun^{1\lax}}

\newcommand{\Arroneoplax}{\Arr^{1\oplax}}
\newcommand{\Arronelax}{\Arr^{1\lax}}
\newcommand{\Arrmoplax}{\Arr^{m\oplax}}

\DeclareMathOperator*\colim{colim}

\def\prof{\relbar\joinrel\mapstochar\joinrel\rightarrow}	

\makeatletter
\newcommand{\otriang}{\mathbin{\mathpalette\make@circled{\triangleright}}}
\newcommand{\ostar}{\mathbin{\mathpalette\make@circled{\star}}}
\newcommand{\ootimes}{\mathbin{\mathpalette\make@bigcircled\otimes}}
\newcommand{\make@circled}[2]{%
	\ooalign{$\m@th#1\smallbigcirc{#1}$\cr\hidewidth$\m@th#1#2$\hidewidth\cr}%
}
\newcommand{\smallbigcirc}[1]{%
	\vcenter{\hbox{\scalebox{0.77778}{$\m@th#1\bigcirc$}}}%
}
\newcommand{\make@bigcircled}[2]{%
	\ooalign{$\m@th#1\bigsmallbigcirc{#1}$\cr\hidewidth$\m@th#1#2$\hidewidth\cr}%
}
\newcommand{\bigsmallbigcirc}[1]{%
	\vcenter{\hbox{\scalebox{1}{$\m@th#1\bigcirc$}}}%
}
\makeatother

\makeatletter
\newcommand{\oeert}{\mathbin{\mathpalette\eert@h\relax}}
\newcommand{\otree}{\mathbin{\mathpalette\tree@h\relax}}
\newcommand{\tree@h}[2]{%
	\ooalign{%
		\hfil$\m@th#1\ominus$\hfil\cr
		\hfil\scalebox{0.5}[1]{$\m@th#1<$}\hfil\cr
	}%
}
\newcommand{\eert@h}[2]{%
	\rotatebox[origin = c]{180}{\ooalign{%
			\hfil$\m@th#1\ominus$\hfil\cr
			\hfil\scalebox{0.5}[1]{$\m@th#1<$}\hfil\cr
		}%
	}
}
\makeatother

\makeatletter												
\newcommand{\doublehat}[1]{%
	\begingroup%
	\let\macc@kerna\z@%
	\let\macc@kernb\z@%
	\let\macc@nucleus\@empty%
	\hat{\raisebox{.2ex}{\vphantom{\ensuremath{#1}}}\smash{\hat{#1}}}%
	\endgroup%
}
\makeatother

\makeatletter												
\newcommand{\doublewidehat}[1]{%
	\begingroup%
	\let\macc@kerna\z@%
	\let\macc@kernb\z@%
	\let\macc@nucleus\@empty%
	\widehat{\raisebox{.2ex}{\vphantom{\ensuremath{#1}}}\smash{\widehat{#1}}}%
	\endgroup%
}
\makeatother

\makeatletter
\newcommand{\oset}[3][0ex]{%
	\mathrel{\mathop{#3}\limits^{
			\vbox to#1{\kern-2\ex@
				\hbox{$\scriptstyle#2$}\vss}}}}
\makeatother

\DeclareSymbolFont{bbold}{U}{bbold}{m}{n}
\DeclareSymbolFontAlphabet{\mathbbold}{bbold}
\makeatletter
\newcommand{\ICC}[1]{\mathrel{\mathpalette\ICC@wide{#1}}}
\newcommand{\ICC@wide}[2]{%
  \begingroup
  \setbox\z@=\hbox{$\m@th#1#2$}%
  \setbox\tw@=\hbox{$\m@th#1\mathbbold{\Lambda}$}%
  \ifdim\wd\z@>1.3\wd\tw@
    \oset{\resizebox{\wd\z@}{.5\ht\tw@}{\copy\tw@}}{#2}%
  \else
    \oset{\scalebox{1.3}[0.5]{\copy\tw@}}{#2}%
  \fi
  \endgroup}
\makeatother

\usepackage{eucal}                  

\DeclareFontFamily{T1}{cbgreek}{}
\DeclareFontShape{T1}{cbgreek}{m}{n}{<-6>  grmn0500 <6-7> grmn0600 <7-8> grmn0700 <8-9> grmn0800 <9-10> grmn0900 <10-12> grmn1000 <12-17> grmn1200 <17-> grmn1728}{}
\DeclareSymbolFont{quadratics}{T1}{cbgreek}{m}{n}
\DeclareMathSymbol{\qoppa}{\mathord}{quadratics}{19}
\DeclareMathSymbol{\Qoppa}{\mathord}{quadratics}{21}

\DeclareFontFamily{U}{rcjhbltx}{}	
\DeclareFontShape{U}{rcjhbltx}{m}{n}{<->rcjhbltx}{}
\DeclareSymbolFont{hebrewletters}{U}{rcjhbltx}{m}{n}

\DeclareMathSymbol{\lamed}{\mathord}{hebrewletters}{108}
\DeclareMathSymbol{\mem}{\mathord}{hebrewletters}{109}
\DeclareMathSymbol{\ayin}{\mathord}{hebrewletters}{96}
\DeclareMathSymbol{\tsadi}{\mathord}{hebrewletters}{118}
\DeclareMathSymbol{\qof}{\mathord}{hebrewletters}{113}
\DeclareMathSymbol{\shin}{\mathord}{hebrewletters}{152}
\DeclareMathSymbol{\tav}{\mathord}{hebrewletters}{116}

\DeclareFontFamily{U}{dmjhira}{}
\DeclareFontShape{U}{dmjhira}{m}{n}{ <-> dmjhira }{}

\DeclareRobustCommand{\yo}{\text{\usefont{U}{dmjhira}{m}{n}\symbol{"48}}}

\newcommand{\yoV}{\yo {}^{\!\mathcal{V}}}

\def\cA{\mathcal A}

\def\cK{\mathcal K}
\def\cM{\mathcal M}\def\cN{\mathcal N}\def\cP{\mathcal P}
\def\cS{\mathcal S}
\def\cV{\mathcal V}\def\cW{\mathcal W}

\newcommand{\bD}{{\mathbb D}}
\newcommand{\bE}{{\mathbb E}}

\newcommand{\rC}{{\mathrm C}}
\newcommand{\rD}{{\mathrm D}}

\newcommand{\rK}{{\mathrm K}}
\newcommand{\rL}{{\mathrm L}}

\newcommand{\rO}{{\mathrm O}}

\newcommand{\rR}{{\mathrm R}}

\newcommand{\HAsubsec}[1]{\href{http://www.math.ias.edu/~lurie/papers/HA.pdf\#subsection.#1}{\S #1}}

\newcommand{\HTTthm}[2]{\href{http://www.math.ias.edu/~lurie/papers/HTT.pdf\#theorem.#2}{#1~#2}}
\newcommand{\HAthm}[2]{\href{http://www.math.ias.edu/~lurie/papers/HA.pdf\#theorem.#2}{#1~#2}}

\newcommand{\HTT}[2]{\cite[\HTTthm{#1}{#2}]{HTT}}
\newcommand{\HA}[2]{\cite[\HAthm{#1}{#2}]{HA}}

\newcommand{\markedthm}[2]{\href{http://www.markus-zetto.com/marked-rootfile.pdf\#theorem.#2}{#1~#2}}
\newcommand{\marked}[3]{\cite[\markedthm{#1}{#2}]{marked}}

\newcommand{\operadsthm}[2]{\href{http://www.markus-zetto.com/symmetric-rootfile.pdf\#theorem.#2}{#1~#2}}
\newcommand{\operads}[3]{\cite[\operadsthm{#1}{#2}]{markedalgebras}}

\title{Cauchy completeness and dualizability in higher category theory}
\author{David Reutter}
\address{Fachbereich Mathematik, Universit\"at Hamburg}
\email{david.reutter@uni-hamburg.de}
\urladdr{https://www.davidreutter.com}

\author{Markus Zetto}
\address{Max-Planck-Institut f\"ur Mathematik, Bonn}
\email{zetto@mpim-bonn.mpg.de}
\urladdr{https://www.markus-zetto.com}
\date{\today{}, Hamburg}

\begin{document}
	
	\pagenumbering{gobble}
	\clearpage
	\hypersetup{pageanchor=false}
	\begin{abstract}
	We extend Lawvere's notion of Cauchy completeness to enriched $\infty$-categories, unifying various  notions from higher algebra, such as idempotent completeness, semiadditivity, and stability. This naturally suggests defining an $(\infty,n)$-category to be fully Cauchy complete if all its hom-$(\infty,n-1)$-categories are fully Cauchy complete and if it is itself Cauchy complete for this enrichment. We show that an $(\infty,n)$-category is fully Cauchy complete in this sense if and only if it is higher idempotent complete in the sense of Gaiotto--Johnson-Freyd. Our main theorem establishes that full Cauchy completion preserves the existence of adjoints at all levels, and, in the symmetric monoidal setting, the existence of duals. In particular, the full Cauchy completion of the $n$-fold delooping of a symmetric monoidal $(\infty,1)$-category with all duals is a symmetric monoidal $(\infty,n+1)$-category with all duals and adjoints. Hence, via the cobordism hypothesis, every object therein defines a fully extended framed $(n+1)$-dimensional topological field theory. 
	\end{abstract}
	\maketitle
	\hypersetup{pageanchor=true}
	
	\tableofcontents
	
	\pagenumbering{roman}

	\pagenumbering{arabic}

\section{Introduction}
\label{sec:cauchyintro}

In his seminal paper \cite{lawvere}, Lawvere observed that metric spaces $M$ are  categories enriched over the poset $[0, \infty)$ of non-negative reals, with addition as monoidal structure: for $x,y \in M$, the enriched hom $d(x,y) \in [0, \infty)$ encodes the metric, and the composition law encodes the  triangle inequality. Lawvere used this perspective to generalize the notion of Cauchy completeness from metric spaces to arbitrary enriched categories. In this paper, we develop  Lawvere's notion for enriched $\infty$-categories~\cite{haugseng}. 

Given a presentably\footnote{A locally small $\infty$-category is presentable if it has small colimits and is accessible \cite[Def.~5.5.0.1]{HTT} and it is presentably symmetric monoidal if it is  moreover symmetric monoidal and $\otimes : \cV \times \cV \to \cV$ preserves colimits separately in both variables; equivalently if $\cV$ is closed monoidal. } symmetric monoidal $\infty$-category $\cV$  and a $\cV$-enriched category $C$, Yoneda's lemma implies that every representable presheaf $F \in \PShV(C)$  is \emph{atomic}: the internal hom $\iHom_{\PShV(C)}(F, -): \PShV(C) \to \cV$ preserves small colimits and the $\cV$-action.


\begin{introdefin} A $\cV$-enriched $\infty$-category $C\in \CatV$ is \emph{Cauchy complete} if every atomic presheaf $F \in \PShV(C)$ is representable. \end{introdefin} 
The $\infty$-category $\CCatV$ of Cauchy-complete categories forms a reflective full subcategory of the $\infty$-category $\CatV$ of $\cV$-enriched $\infty$-categories. The left adjoint $\CatV \to \CCatV$, sending $C$ to the full $\cV$-enriched subcategory of $\PShV(C)$ on the atomic objects,  is called \emph{Cauchy completion}. 

Many natural notions from higher algebra can be characterized as Cauchy completeness for suitable enrichment (see \cref{prop:basic-examples}\ref{item:basic-spaces}, \ref{item:basic-cmon} and \ref{item:basic-sp}): 
\begin{itemize}
\item An $\infty$-category is Cauchy complete for its canonical enrichment in $\infty$-groupoids if and only if it is idempotent complete~\HTT{Cor.}{4.4.5.15}, extending the classical characterization for $\Set$-enriched categories; 
\item The Cauchy-complete $\infty$-categories enriched in the $\infty$-category $\CMon$ of commutative monoids in $\infty$-groupoids are precisely the semiadditive and idempotent-complete $\infty$-categories; 
\item The Cauchy-complete $\infty$-categories enriched in the $\infty$-category $\Sp$ of spectra are precisely the stable idempotent-complete $\infty$-categories. 
\end{itemize}
In \cref{sec:cauchy} we develop a number of perspectives on --- and characterizations of --- Cauchy-complete $\infty$-categories. For example, we show  in \cref{thm:normmap}  that a presheaf $m \in \PShV(C)$ is atomic if and only if $\id_m$ factors through the following composition morphism in $\cV$:
\[
\colim_{[n]\in\Delta^{\op}}
\colim_{c_0,\ldots,c_n\in\ob C}
\left(
\iHom_{\PShV(C)}(m,c_0 )
\otimes\Hom_C(c_0,c_1)\otimes\cdots
\otimes \iHom_{\PShV(C)}(c_n, m)
\right)
\longrightarrow\iHom_{\PShV(C)}(m,m)
\](Here, we abuse notation and identify objects in $C$ with their images in $\PShV(C)$ under the Yoneda embedding.) Building on a theorem of Ramzi~\cite[Cor.~3.15]{ramzi2024dualizable}, we also show the following: 
\begin{introprop}[{\cref{thm:CCatVpres}}]\label{prop:Ramzi}
Let $\Pr$ denote the $\infty$-category of presentable $\infty$-categories and small-colimit-preserving functors~\HTT{Def.}{5.5.3.1}, equipped with Lurie's symmetric monoidal structure~\HA{Prop.}{4.8.1.15}. 
Then the assignment $\cV \mapsto \CCat(\cV)$ assembles into a lax symmetric monoidal functor  \[\Cat_+(-): \Alg(\Pr) \to \Pr\] and hence induces a functor $\CAlg(\Pr) \to \CAlg(\Pr)$.
\end{introprop}

A key application of enriched $\infty$-category theory is the following inductive characterization of $(\infty,n)$-categories, analogous to the classical definition of a strict $n$-category: An $(\infty,n)$-category is an $\infty$-category enriched in $(\infty,n-1)$-categories,
\[n \Cat:= \Cat(\Cat(\cdots \Cat)),
\] see \cite[Cor.~7.21]{rectification}. Using \cref{prop:Ramzi}, this suggests the following inductive definition:

\begin{introdefin}
An $(\infty,n)$-category is \emph{fully Cauchy complete} if it is enriched in fully Cauchy-complete $(\infty,n-1)$-categories and if it is Cauchy complete for this enrichment. The inclusion of the full sub-$\infty$-category \[n\Cat_+:= \CCat(\CCat(\cdots\CCat)) \subseteq n\Cat\] on the fully Cauchy-complete $(\infty,n)$-categories has a left adjoint: \emph{full Cauchy completion}. 
\end{introdefin}

Our first theorem is a characterization of such $(\infty,n)$-categories. Following Gaiotto--Johnson-Freyd, we inductively define: 

\begin{introdefin}[{\cite[Def.~2.1.1]{gaiotto}}] A $0$-retraction in an $\infty$-groupoid is an isomorphism. For $n\geq 1$, an $n$-retraction in an $(\infty,n)$-category $C$ from an object $a$ to an object $b$ is a $1$-morphism $r:a\to b$ together with a $1$-morphism $s:b \to a$ (the $n$-section) and an $(n-1)$-retraction from $rs$ to $\id_b$ in $\Hom_C(b,b)$. 
 Denote the free $(\infty,n)$-category on this data by  $\Retr_n$ and let $\Idem_n$ be the full subcategory of $\Retr_n$ on the ``larger'' object $a$. An \emph{$n$-idempotent} in $C$ is a functor $\Idem_n \to C$ and we say it \emph{splits} if it factors through $\Idem_n \to \Retr_n $. 
 \end{introdefin}
 For example, a $2$-retraction amounts to a $1$-morphism $r:a\to b$ together with a $1$-morphism $s:b\to a$ and $2$-morphisms $\id_b \Rightarrow rs \Rightarrow \id_b$ whose composite is the identity. 
 
 The following theorem was anticipated in \cite[Thm.~4.2.2]{gaiotto}:

\begin{introtheorem}[{\cref{thm:fullCauchyIdempotent,cor:nIdempotentSplitting}}]\label{introthm:ic}
An $(\infty,n)$-category $C$ is fully Cauchy complete if and only if it is  \emph{fully idempotent complete}: all its hom-$(\infty,n-1)$-categories are fully idempotent complete and all $n$-idempotents  split. 
\end{introtheorem}
In particular, if $C$ is an $(\infty,n)$-category all of whose hom-$(\infty,n-1)$-categories are fully idempotent complete, then a splitting of an $n$-idempotent is contractibly unique\footnote{For general $(\infty,n)$-categories, this is not true, as we show in \cref{warn:nonuniquesplitting}.} if it exists.
The proof of \cref{introthm:ic} relies on \cref{prop:atomicsarenrectracts} characterizing atomic presheaves on a homwise fully Cauchy-complete $(\infty,n)$-category as $n$-retracts of representables.

The second, and main, contribution of this paper is a close connection between idempotent completeness and dualizability: 
\begin{introtheorem}[{\cref{cor:nicrigid,cor:monoidalCCrigid}}]\label{mainthm} Let $n\geq 2$ and let $C$ be an $(\infty,n)$-category all of whose $k$-morphisms, for $1\leq k \leq n-1$, have both adjoints. Then the same is true for the full  Cauchy completion $\widehat{C}$. 
In particular, if $C$ is a symmetric monoidal $(\infty,n)$-category all of whose objects are dualizable and whose $k$-morphisms for $1\leq k \leq n-1$ have both adjoints,  then so is $\widehat{C}$. 
\end{introtheorem}
In the symmetric monoidal case, this implies that the objects in the full Cauchy completion of $C$ are  \emph{fully dualizable}~\cite[Def.~2.3.21]{cobo}: they have duals, the units and counits exhibiting these dualities have both adjoints, and so on.  Hence, assuming the \emph{cobordism hypothesis} \cite[Thm.~2.4.6]{cobo}, all objects in $\widehat{C}$ give rise to fully extended framed $n$-dimensional topological field theories. Typically, finding interesting fully dualizable objects in symmetric monoidal $(\infty,n)$-categories is hard.  \cref{mainthm} yields a large supply: If $M$ is any symmetric monoidal idempotent-complete $(\infty,1)$-category all of whose objects are dualizable, then  for any $n\geq 1$, all objects  in the  full Cauchy completion $\widehat{B}^n M \in (n+1)\CCat$ of the $n$-fold delooping $B^nM \in (n+1)\Cat$ of $M$ are fully dualizable and all $k$-morphisms for $1\leq k\leq n$ are fully adjunctible.

\begin{introexm}\hypertarget{ex:intro-nvec}{}
Let $\mathrm{Vec}_k^{\mathrm{f.d.}}$ be the ordinary symmetric monoidal category of finite-dimensional vector spaces over a field $k$. In \cref{exm:separablealgebras} we show that the full Cauchy completion $\widehat{B}\mathrm{Vec}_k^{\mathrm{f.d.}}$ agrees with the full abelian-group-enriched Cauchy completion of $B^2k \in 2\Cat(\Ab)$ and is equivalent to the Morita $(2,2)$-category of separable finite-dimensional $k$-algebras and their finite-dimensional bimodules. 
More generally, we will show in a companion paper~\cite{higherfusion} that the full Cauchy completion \[ (n+1) \mathrm{Vec}_k^{\mathrm{f.d.}}:= \widehat{B}^n \mathrm{Vec}_k^{\mathrm{f.d.}} \in (n+1)\CCat\] is  equivalent to the Morita $(n+1,n+1)$-category of separable multifusion $(n-1)$-categories. In particular,  \cref{mainthm} shows that higher separable multifusion categories are fully dualizable.  The associated TQFTs may be thought of as framed versions of  the Turaev--Viro state-sum construction for spherical fusion categories~\cite{turaev1992state,barrett1996invariants} and should admit framed state-sum descriptions, as sketched in \cite[\S2.4 and Cor.~4.1.3]{gaiotto}. \end{introexm}

More generally, starting with another presentably symmetric monoidal base enrichment $\cV$, we may consider the $\infty$-category $n\Cat(\cV):= \Cat(\Cat(\cdots\Cat(\cV)))$ of $(\infty,n)$-categories enriched at the level of $n$-morphisms in $\cV$. Then $n\CCat(\cV):= \Cat_+(\Cat_+(\cdots \Cat_+(\cV)))$ defines a full reflective subcategory whose left adjoint we refer to as \emph{full Cauchy completion}.   The first step in the proof of \cref{mainthm} generalizes to this setting: 
\begin{introprop}[{\cref{cor:topleveladjoints}}] \label{introprop:dualizableV}For $n\geq 2$, full Cauchy completion $\widehat{-}^{\cV}: n \Cat(\cV) \to  n\CCat(\cV) $ preserves $n$-categories all of whose $1$-morphisms have both adjoints.
\end{introprop}

A key step in the proof of \cref{introprop:dualizableV} is \cref{thm:rigidchar}, where we characterize the existence of adjoints in a homwise Cauchy-complete $\cV$-enriched $2$-category in terms of rigidity, in the sense of \cite[Def.~2.2.1]{gr,stefanichtannaka}, of its homwise presheaf category, viewed as an algebra in a certain monoidal $2$-category. 

For $n>2$, this leaves open the following $\cV$-enriched version of \cref{mainthm}: 
\begin{introquest}\hypertarget{quest:intro-adjoints}{}Does $\widehat{-}^{\cV}$ preserve $\cV$-enriched $(\infty,n)$-categories with adjoints at all levels? 
\end{introquest}
\begin{introrem}
Let $C\in \Cat(2\Cat_+(\cV))$ be a $\cV$-enriched $(\infty,3)$-category whose hom-$(\infty,2)$-categories are Cauchy complete and assume that its underlying $(\infty,3)$-category has all adjoints for $1$- and $2$-morphisms. Then the $n=3$ case of \hyperlink{quest:intro-adjoints}{the question above} boils down to the following: Do the hom-$(\infty,2)$-categories between `new' objects in the $2\Cat_+(\cV)$-enriched Cauchy completion  $\widehat{C}^{\cV} \in 3\Cat_+(\cV)$ have all adjoints? Equivalently, let $2\Cat_+(\cV)^{\mathrm{rig}} \subseteq 2\Cat_+(\cV)$ denote the full subcategory on those fully Cauchy-complete $\cV$-enriched $(\infty,2)$-categories whose underlying $(\infty,2)$-categories have all adjoints. Then does Cauchy completion with respect to $2\Cat_+(\cV)^{\mathrm{rig}}$-enrichment agree with Cauchy completion with respect to $2\Cat_+(\cV)$-enrichment?
Higher values of $n$ involve inductive versions of this condition. \cref{mainthm} shows that this is indeed the case when $\cV$ is the $\infty$-category of $\infty$-groupoids.
\end{introrem}

The key property establishing \cref{mainthm} and answering  \hyperlink{quest:intro-adjoints}{the above question} for enrichment in $\infty$-groupoids is the following statement, which might be of independent interest.

\begin{introprop}[{\cref{prop:retractisosandadjoints}}] \label{introprop:retr}Let $n\geq 1$ and let $C\in \Cat(n\Cat_+)$ be an $(\infty,n+1)$-category all of whose hom-$(\infty,n)$-categories are fully Cauchy complete. Then an $(n+1)$-retract  in $\Fun([1], C)$ of a left adjoint $1$-morphism (respectively of an isomorphism) in $C$ is again a left adjoint $1$-morphism (respectively an isomorphism). \end{introprop}
Ultimately, our proof of \cref{introprop:retr} is combinatorial, relying on the interplay between the mate calculus in $(\infty,n)$-categories and higher retracts, which we develop in \cref{sec:gray}.

\subsection{Outline}
We begin in \cref{sec:enrichedbg} with a recollection of enriched $\infty$-category theory.  In \cref{sec:cauchy} we introduce the notion of Cauchy completeness, collect some basic examples, study its compatibility with base change and monoidal structure, and prove the lifting criterion of \cref{thm:normmap}.   \cref{sec:highercauchy} iteratively extends this notion to enriched $(\infty, n)$-categories. 
 In \cref{sec:nretracts}, we study higher retracts and higher idempotents in detail and characterize $\nCCat(\Spaces) \subseteq \nCat$ as the fully idempotent-complete $(\infty,n)$-categories. This section also contains \cref{introprop:retr}. 
Its proof relies on \mbox{\cref{sec:gray}}, which establishes relevant statements about the interaction between higher retracts and the Gray tensor product and mate calculus. 
Finally,  \cref{sec:rigid} establishes how full Cauchy completion interacts with adjoints and contains the proofs of \cref{mainthm} and \cref{introprop:dualizableV}.

\subsection{Related work}
This paper is inspired by the work of Davide Gaiotto and Theo Johnson-Freyd on condensations in higher categories~\cite{gaiotto}, which can be regarded as a framed version of {orbifold data} in the sense of \cite{orbifOld}, \cite{orbifold1}, \cite{orbifold2}. The definition of higher retract and higher idempotent is due to \cite{gaiotto}, where they are called condensation and condensation monad, respectively. Many of the results proven here were already anticipated in their work, including \cref{introthm:ic,mainthm}.
Theorem~4.2.2 of \cite{gaiotto} sketches a proof of the equivalence between higher idempotent completeness and Cauchy completeness, relying on an informal description of enriched colimits. We give a rigorous implementation of their strategy in \cref{sec:nretracts}.

In Theorem~4.1.2 of \cite{gaiotto}, Gaiotto and Johnson-Freyd also sketch a proof of \cref{mainthm}. 
However, beyond the case of $(2,2)$-categories, we do not know how to implement their argument. Our proof of \cref{mainthm} proceeds differently: We first give an abstract argument for preservation of adjoints for $1$-morphisms in general enrichment (\cref{introprop:dualizableV}), based on a characterization of
adjointability in terms of Gaitsgory and Rozenblyum's notion of rigidity~\cite[Ch.~1, Def.~9.1.2]{gr} (\cref{thm:rigidchar}). To establish the existence of adjoints for higher morphisms, we study the interaction of higher retracts with the Gray tensor product and mate calculus (\cref{sec:gray}). 

Cauchy completeness for enriched $\infty$-categories has also been studied by Heine~\cite{heineweighted} in terms of absolute weighted colimits. Our approach builds on the study
of atomic objects in presentable module categories by Ben-Moshe and Schlank~\cite{redshift}, Ben-Moshe~\cite{ben2024naturality}, Ramzi~\cite{ramzi2024dualizable,ramzi2024locally} and the authors~\cite{marked}.

\subsection{Acknowledgements}
We are grateful to Theo Johnson-Freyd for his continued interest in this work and for many inspiring discussions. We also thank Shay Ben-Moshe, Germ{\'a}n Stefanich and Jan Steinebrunner for valuable discussions related to this work. MZ additionally thanks Fernando Abellán, Ko Aoki, Nikolaus Betker, Tim Campion, Nils Carqueville, Tobias Dyckerhoff, Jonte Gödicke, Rune Haugseng, Jonas Linßen, Maxime Ramzi and Claudia Scheimbauer for many helpful conversations at various stages of this project.

DR and MZ were supported by the Deutsche Forschungsgemeinschaft under the Emmy Noether program – 493608176, and DR also under the Collaborative Research Center (SFB) 1624 “Higher structures, moduli spaces and integrability” – 506632645. MZ was supported by the Max Planck Institute for Mathematics in Bonn.

\subsection{AI disclosure}
We used large language models (LLMs) for editorial purposes, including proofreading, locating references and cross-references, and ensuring consistency of notation. All mathematical ideas, results and proofs were developed independently by the authors, who also wrote the manuscript. We also used an LLM for a mathematical review of  a final draft, which led to the correction of several inaccuracies and improvements to some of the proofs, without affecting the main results.

\subsection{Notation and Conventions}
Throughout this paper we freely use language and statements of $\infty$-category theory as developed in \cite{joyal2002quasi}, \cite{HTT}, \cite{HA} and \cite{kerodon}. We also make extensive use of $(\infty,2)$-categories and enriched $\infty$-categories, for which we mostly refer to \cite{bienriched}, \cite{heinemonads} and \cite{marked}.

\begin{itemize}
	\item We write $\Spaces$ for the $\infty$-category of `spaces' or `$\infty$-groupoids'.
	\item By a category, $2$-category or $\cV$-category we always refer to an $(\infty, 1)$-category, $(\infty, 2)$-category or a $\cV$-enriched $\infty$-category. All categorical constructions, like functors, limits and algebra objects, are homotopy coherent.%
	
	\item We fix uncountable inaccessible cardinals $\tav < \hat{\tav} < \doublehat{\tav}$, and call them the universes of \emph{small}, \emph{large} and \emph{very large} sets, respectively\footnote{$\tav$ (\emph{tav} or \emph{taw}) is the last letter in the Hebrew alphabet, used by Cantor to denote the ``absolute infinite''.}.
	
	\item Unless stated otherwise (e.g.\ by calling them presentable), categories are always small, and by having or preserving all colimits we refer to small colimits. The large analog of a construction is then denoted by a hat; for instance $\Cat$ denotes the large category of small categories, while $\widehat{\Cat}$ denotes the very large category of large categories.
	\item The mapping space in a category $\rC$ is denoted $\Map_\rC$, the morphism object in an enriched category $C$ by $\Hom_C$, and the internal Hom in a module category $\cM$ by $\iHom_\cM$.
	\item We denote by $\rC \hookrightarrow \rD$ a (not necessarily full) subcategory inclusion, i.e.\ a functor $F: \rC \to \rD$ inducing a monomorphism $\rC^\simeq \hookrightarrow \rD^\simeq$ on maximal subspaces, and monomorphisms $\Map_\rC(c, c') \hookrightarrow \Map_\rD(Fc, Fc')$ for all $c, c' \in \rC$. Equivalently, these are the monomorphisms in $\Cat$ by \kerodon{04W5}.
	\item We write $\Arr(\rC) := \Fun([1], \rC)$ for the \emph{arrow category} of a category $\rC$, where $[1]$ is the walking arrow.
	\item A category $\rC$ is called \emph{weakly contractible} if its localization $|\rC| \in \Spaces$ at all of its morphisms is isomorphic to the point $*$.
	\item Given a class of colimit shapes $\cK \subseteq \Cat$, a functor $F: \rC \to \rD$ \emph{reflects $\cK$-shaped colimits} if for any cone $\bar{p} : \rK^\triangleright \to \rC$ with $\rK \in \cK$ such that $F \circ \bar{p}$ is a colimit cone in $\rD$, already $\bar{p}$ was a colimit cone in $\rC$. Further, $F$ \emph{creates $\cK$-shaped colimits} if it both preserves and reflects them. Similarly for limits.
	\item We write $F: \rC \rightleftarrows \rD : G$ or $F \dashv G$ for functors $F: \rC \to \rD$ and $G: \rD \to \rC$ such that $F$ is left adjoint to $G$.
	\item For $\rC$ a small category denote by $\PSh(\rC) := \Fun(\rC^{\op}, \Spaces)$ its presheaf category, which is the recipient of the fully faithful Yoneda embedding $\yo : \rC \hookrightarrow \PSh(\rC)$ by \HTT{Prop.}{5.1.3.1}, as well as the free cocompletion of $\rC$ under small colimits by \HTT{Thm.}{5.1.5.6}. Similarly for $\cM$ a large category, we write $\lPSh(\cM) := \Fun(\cM^{\op}, \hat{\Spaces})$ which is its free cocompletion under large colimits, and contains the free cocompletion $\PSh^{\tav\text{-rex}}(\cM)$ of $\cM$ under small colimits as its full subcategory on $\tav$-compact objects. If $\cM$ is locally small, this is a full subcategory of $\Fun(\cM^{\op}, \Spaces)$ but generally \emph{not} equivalent to it (consider e.g.\ the discrete category on $\tav$). 
	\item Given a regular cardinal $\kappa$, we denote by $\Pr_\kappa$ the non-full subcategory of $\Pr$ on $\kappa$-compactly generated categories and functors preserving colimits and $\kappa$-compact objects.
	\item By an operad we refer to a small symmetric coloured $\infty$-operad in the sense of \cite{HA}.
\end{itemize}

\section{Background on enriched categories}
\label{sec:enrichedbg}

Enriched $\infty$-categories admit several equivalent descriptions,
developed by Lurie \cite[\HAsubsec{4.2.1}]{HA}, Gepner--Haugseng
\cite{haugseng}, Hinich \cite{hinich}, and Stefanich
\cite[\S2]{stefanich}, and compared by Macpherson
\cite{macpherson2019operad} and Heine \cite{heine}.
Here we mostly follow their description in terms of marked presentable modules
established in our paper \cite{marked}, building on Heine's comparison
results. We briefly recall the definitions and results used below.

\subsection{Enriched categories and presentable modules}
\label{subsec:PrVbg}

\begin{notat}\label{notat:PrV}
 We write $\Pr$ for the subcategory of  $\lCat$ on the  presentable categories and small-colimit-preserving --- equivalently left adjoint --- functors
 \HTT{Def.}{5.5.3.1}, equipped with Lurie's symmetric monoidal
 tensor product \HA{Prop.}{4.8.1.15}.
For a presentably monoidal category $\cV\in\Alg(\Pr)$, we write
$\PrV:=\RMod_\cV(\Pr)$ for the category of presentable right
$\cV$-modules and colimit-preserving $\cV$-linear functors.
\end{notat}

The tensor product of presentable categories makes $\PrV$ a closed
left $\Pr$-module, with internal hom $\LinFun(\cM,\cN)$ the category
of colimit-preserving $\cV$-linear functors $\cM\to\cN$
\marked{Prop.}{2.17}{prop:LinFuniHom}.
This enhances $\PrV$ to a $\Pr$-enriched category, hence a
$2$-category $\IPrV$; see \cite{heine} and
\cite[\S4]{ben2024naturality}.
We reserve $\PrV$ to denote its underlying $1$-category.

For a small space $X$, the free presentable $\cV$-module on $X$ is
$\PSh(X)\otimes\cV\simeq\Fun(X^{\op},\cV)$: for any
$\cM\in\PrV$, restriction along $X\to\PSh(X)\otimes\cV$
induces an equivalence
\[
\LinFun(\PSh(X)\otimes\cV,\cM)\simeq\Fun(X,\cM).
\]
In particular, composition of endofunctors equips
\[
\LinEnd(\PSh(X)\otimes\cV)\simeq\Fun(X^{\op}\times X,\cV)
\]
with a monoidal structure. Explicitly, the binary tensor product of  $P,Q\in\Fun(X^{\op}\times X,\cV)$, defined by composing the endofunctor
 associated to $Q$ followed by that associated to $P$, is given by
\[
(P\odot Q)(x,z)\simeq\colim_{y\in X}P(x,y)\otimes Q(y,z),
\]
see \marked{Cor.}{2.29}{cor:profunctorcomp}. 

Following Hinich
\cite[Proposition~4.5.3]{hinich}, we define:
\begin{defin}[{\marked{Def.}{2.33}{def:valentVcat}}]
\label{defin:valentenriched}
For $\cV\in\Alg(\Pr)$ and $X\in\Spaces$, a
\emph{valent $\cV$-enriched category with space of objects $X$}
is an algebra in $\Fun(X^{\op}\times X,\cV)$ with the above
monoidal structure. We write
\[
\vCat_X(\cV):=\Alg(\Fun(X^{\op}\times X,\cV)).
\]
For $C\in\vCat_X(\cV)$, we denote its underlying object by
$\Hom_C\in\Fun(X^{\op}\times X,\cV)$ and write $\ob C=X$.
\end{defin}
Informally, $C$ consists of $\Hom_C$ together with identities and
composition maps
\[
1_\cV\longrightarrow\Hom_C(c,c),
\qquad
\Hom_C(c,d)\otimes\Hom_C(d,e)\longrightarrow\Hom_C(c,e)
\]
for $c,d,e\in\ob C$, with coherent associativity and unitality data.

\begin{ex} \label{ex:delooping}
For $X=*$,  $\vCat_*(\cV) = \Alg(\cV)$; given an algebra $A\in \Alg(\cV)$ we write $BA \in \vCat_*(\cV)$ for the associated $\cV$-enriched category with one object. 
\end{ex}

\begin{defin}
\label{def:enrpresheaf}
For $X \in \Spaces$ and $\cV \in \Alg(\Pr)$, the category 
\[\Fun(X^{\op},\cV) \simeq \PSh(X) \otimes \cV\in \PrV
\]
carries, by definition, a left action of $\LinEnd(\PSh(X)\otimes\cV)$. For $C\in\vCat_X(\cV) = \Alg(\LinEnd(\PSh(X) \otimes \cV))$, we define its \emph{enriched presheaf category} by 
\[
\PShV(C):=\LMod_C(\Fun(X^{\op},\cV))\in\RMod_\cV(\Pr).
\]
The \emph{Yoneda functor} is the composite
\[
\yoV_C:X\longrightarrow\PSh(X)\otimes\cV
\xrightarrow{\mathrm{Free}} \LMod_{C}(\PSh(X) \otimes \cV)=:\PShV(C).
\]
 For $c\in\ob C$, we call $\yoV_C(c)\in\PShV(C)$ the
 \emph{representable presheaf} associated to $c$.
\end{defin}

By the adjoint functor theorem, every $\cM\in\PrV$ has an internal hom
\[
\iHom_\cM(-,-):\cM^{\op}\times\cM\longrightarrow\cV,
\qquad
\Map_\cV(v,\iHom_\cM(m,n))\simeq\Map_\cM(m\otimes v,n),
\]
for $m,n\in\cM$ and $v\in\cV$; see \marked{Ex.}{2.11}{theorem.2.11}.  The free--forgetful adjunction and ordinary Yoneda give, for
$m\in\PShV(C)$ and $c,d\in\ob C$,
\[
\iHom_{\PShV(C)}(\yoV_c,m)\simeq m(c),
\qquad
\iHom_{\PShV(C)}(\yoV_c,\yoV_d)\simeq\Hom_C(c,d),
\]
where $m(c)$ denotes evaluation of the underlying functor
$(\ob C)^{\op}\to\cV$ at $c$; see \marked{Obs.}{2.43}{theorem.2.43}. Indeed, the main result of \cite{marked}, recalled below as
\cref{prop:markedmodulesrem}, recovers the whole enriched category $C$
from $\PShV(C)$ and its Yoneda functor $\ob C\to\PShV(C)$.

Extending \cref{def:enrpresheaf}, we define:
\begin{defin}
\label{defin:profunctor}
For $X,Y\in\Spaces$ and $\cV\in\Alg(\Pr)$, the category
\[
\Fun(Y^{\op}\times X,\cV)\simeq
\LinFun(\PSh(X)\otimes\cV,\PSh(Y)\otimes\cV)
\]
carries a  $\LinEnd(\PSh(Y)\otimes\cV)$-$\LinEnd(\PSh(X)\otimes\cV)$-bimodule structure  by post- and precomposition; see \marked{Prop.}{2.24}{theorem.2.24}.
For $C\in\vCat_X(\cV)$ and $D\in\vCat_Y(\cV)$, we define the
\emph{category of profunctors  $C \prof D$} by
\[
\Prof_\cV(C,D):=\BMod{D}{C}\bigl(\Fun(Y^{\op}\times X,\cV)\bigr).
\]
\end{defin}

By definition, $\Prof_\cV(B1_\cV,C)\simeq\PShV(C)$.
Dually, we define the category of \emph{copresheaves} on $C$ by
\[
\coPShV(C):=\Prof_\cV(C,B1_\cV)
\simeq\RMod_C\bigl(\Fun(\ob C,\cV)\bigr).
\]

\begin{obs}
\label{obs:eilenberg-watts}
For $C\in\vCat_X(\cV)$ and $D\in\vCat_Y(\cV)$, there is an
\emph{enriched Eilenberg--Watts correspondence}:
\[
\begin{aligned}
\LinFun(\PShV(C),\PShV(D))
&=\LinFun\bigl(\LMod_C(\PSh(X)\otimes\cV),
                         \LMod_D(\PSh(Y)\otimes\cV)\bigr)\\
&\simeq\RMod_C\LMod_D\bigl(
       \LinFun(\PSh(X)\otimes\cV,\PSh(Y)\otimes\cV)\bigr)\\
&\simeq\BMod{D}{C}\bigl(\Fun(Y^{\op}\times X,\cV)\bigr)\\
&=\Prof_\cV(C,D)
\end{aligned}
\]
For the second equivalence, recall that the enriched presheaf categories of $C$ and $D$
are their Eilenberg--Moore objects in $\IPrV$, hence also their Kleisli objects by
\operads{Prop.}{A.30}{prop:locgr} since composition in $\IPrV$ preserves colimits separately in each variable.
Thus moving $\LMod_C$ out of the first slot is the Kleisli universal property,
while moving $\LMod_D$ out of the second slot is the Eilenberg--Moore universal property,
which is compatible with the right $C$-action by precomposition.
\end{obs}

\begin{obs}
\label{obs:bar}
Under \cref{obs:eilenberg-watts}, composition of colimit-preserving
$\cV$-linear functors corresponds to the relative tensor product
of bimodules, \HA{Rem.}{4.8.4.9}.
For valent $\cV$-enriched categories $C,D,E$, let
\[
\begin{aligned}
P&\in\Prof_\cV(D,E)
=\BMod{E}{D}\bigl(\Fun((\ob E)^{\op}\times\ob D,\cV)\bigr),\\
Q&\in\Prof_\cV(C,D)
=\BMod{D}{C}\bigl(\Fun((\ob D)^{\op}\times\ob C,\cV)\bigr).
\end{aligned}
\]
Combining the bar construction \HA{Thm.}{4.4.2.8} with
\marked{Cor.}{2.29}{cor:profunctorcomp} gives, for
$c\in\ob C$ and $e\in\ob E$,
\[
\begin{aligned}
(P\otimes_D Q)(e,c)
&\simeq\Bigl(\colim_{[n]\in\Delta^{\op}}
P\odot(\Hom_D)^{\odot n}\odot Q\Bigr)(e,c)\\
&\simeq\colim_{[n]\in\Delta^{\op}}
\colim_{d_0,\ldots,d_n\in\ob D}
P(e,d_0)\otimes
\bigotimes_{j=0}^{n-1}\Hom_D(d_j,d_{j+1})
\otimes Q(d_n,c),
\end{aligned}
\]with colimits computed in $\cV$. 
\end{obs}

The displayed formula generalizes the classical enriched coend
expression for composition of profunctors.

\subsection{Enriched categories as marked modules}
\label{subsec:markedbg}

\begin{defin}
A functor $F:\cM\to\cN$ in $\PrV$ is \emph{internally left adjoint}
if its right adjoint $F^{\mathrm R}:\cN\to\cM$ preserves small colimits
and its canonical lax $\cV$-linear structure is strong.
Equivalently, $F$ is a left adjoint $1$-morphism in the $2$-category $\IPrV$.
We write $\PrV^{\mathrm{iL}}\subseteq\PrV$ for the subcategory
on all objects and internally left adjoint functors.

An object $m\in\cM\in\PrV$ is \emph{atomic} if
$\iHom_\cM(m,-):\cM\to\cV$ preserves small colimits and its canonical
lax $\cV$-linear structure is strong. Under
$\LinFun(\cV,\cM)\simeq\cM$, this equivalently means that the corresponding
$1$-morphism $m\otimes-:\cV\to\cM$ is internally left adjoint.
\end{defin}

By definition, internally left adjoint functors preserve atomic objects.

A presentable $\cV$-module $\cM$ is said to be \emph{generated} by a set of objects if the smallest full subcategory of $\cM$ which contains this set and is closed under colimits and $\cV$-tensoring is $\cM$ itself.

\begin{defin}
A presentable $\cV$-module $\cM$ is \emph{atomically generated} if
it is generated by a small set of atomic objects under small colimits
and the $\cV$-action.
\end{defin}

If $\cM$ is atomically generated, a functor $F:\cM\to\cN$ in
$\PrV$ is internally left adjoint precisely when it preserves
atomic objects \marked{Prop.}{3.32}{prop:iLpreserve}.

For a small space $X$, write
\[
(\PrV)_{X/}:=
\widehat{\Cat}_{X/}\times_{\widehat{\Cat}}\PrV,
\]
where the maps to $\widehat{\Cat}$ are the target projection and
forgetful functor, respectively; compare
\marked{Not.}{5.3}{theorem.5.3}.

\begin{theorem}[{\marked{Thm.}{5.5}{thm:charessim}}]
\label{prop:markedmodulesrem}
For $X\in\Spaces$ and $\cV \in \Alg(\Pr)$, the functor
\[
\vCat_X(\cV)\longrightarrow(\PrV)_{X/},
\qquad C\longmapsto(\yoV_C:X\to\PShV(C))
\]
is fully faithful. Its essential image consists of what we call \emph{marked modules}, functors
$X\to\cM$ whose images consist of atomic objects and generate
$\cM$ under small colimits and the $\cV$-action. 
\end{theorem}

Restriction in the space of objects and change of enrichment assemble
these categories into a functor
\[
\vCat_{-}(-):\Spaces^{\op}\times\Alg(\Pr)\longrightarrow\widehat{\Cat},
\]
 see \cite[\S4.3]{haugseng} and
\marked{Not.}{6.27}{theorem.6.27}.
Its Cartesian unstraightening in the first variable is denoted
$\vCat(\cV)$. The projection $\ob:\vCat(\cV)\to\Spaces$ is
both a Cartesian and a coCartesian fibration and preserves limits
and colimits; see \marked{Cor.}{6.6}{theorem.6.6} and
\marked{Cor.}{6.9}{prop:CatVcolimSpace}.

The functor $\vCat(-):\Alg(\Pr)\to\widehat{\Cat}$
factors through $\Pr$: $\vCat(\cV)$ is presentable (\cite[Prop.~4.3.5]{haugseng}) and a morphism $f:\cV\to\cW$ in $\Alg(\Pr)$
induces an adjunction
\[
f_!:\vCat(\cV)\rightleftarrows\vCat(\cW):f_!^{\mathrm R}
\]
by \marked{Cor.}{6.19}{cor:coerelativeadjoint} and \cite[Lemma~4.3.19]{haugseng}.
Both $f_!$ and $f_!^\rR$ preserve object spaces and apply, respectively,
$f:\cV\to\cW$ and its lax monoidal right adjoint $f^{\mathrm R}:\cW\to\cV$ to hom-objects. 


\begin{theorem}[{\marked{Thm.}{6.37}{thm:functorialcomparison}}]
The functor
\[
\begin{aligned}
\vCat(\cV)&\longrightarrow
\Spaces\times_{\widehat{\Cat}}
\Arr(\widehat{\Cat})\times_{\widehat{\Cat}}\PrV,\\
C&\longmapsto(\yoV_C:\ob C\to\PShV(C))
\end{aligned}
\]
is fully faithful, with essential image the marked modules.
It is natural in $\cV\in\Alg(\Pr)$: for $f:\cV\to\cW$,
change of enrichment $f_!$ corresponds to extension of scalars
\[
(X\xrightarrow{\yo}\cM)\longmapsto
(X\xrightarrow{\yo}\cM\longrightarrow\cM\otimes_\cV\cW).
\]
\end{theorem}

In particular, the presheaf functor assembles into a natural transformation \[\PSh_{-}: \vCat(-) \to \Pr_{-}\] of functors $\Alg(\Pr) \to \widehat{\Cat}$, see \cite[Obs.~6.38]{marked}.

\begin{theorem}[{\marked{Cor.}{8.9}{theorem.8.9} and
\marked{Cor.}{8.10}{constr:internaltensor}}]\label{thm:vcatlax}
The functor
$\vCat(-):(\Alg(\Pr),\otimes)\to(\widehat{\Cat},\times)$
admits a unique lax symmetric monoidal structure making the
marked-module natural transformation
\[
\vCat(-)\longrightarrow
\Spaces\times_{\widehat{\Cat}}
\Arr(\widehat{\Cat})\times_{\widehat{\Cat}}\Pr_{-}
\]
symmetric monoidal. The target carries the structure sending
markings $X\to\cM$ and $Y\to\cN$ to
$X\times Y\to\cM\otimes\cN$.
In particular, for $\cV\in\Alg_{\E_k}(\Pr)$, $k\geq2$,
this equips $\vCat(\cV)$ with an internal $\E_{k-1}$-monoidal structure.
\end{theorem}

For $\cV \in \Alg(\Pr)$, let $\iota_{\cV}: \Spaces \to \cV$ be the unit; the unique monoidal left adjoint. 
The \emph{underlying valent category} of a $C\in\vCat(\cV)$ is
$(\iota_\cV)_!^{\mathrm R}C\in\vCat(\Spaces)$; its hom-spaces are
$\Map_\cV(1_\cV,\Hom_C(c,d))$ for $c,d\in\ob C$.
By \marked{Thm.}{7.17}{thm:vcatS}, $\vCat(\Spaces)$ is equivalent to the category of \emph{flagged categories} --- categories equipped with an essentially surjective functor from a space. Under this identification, $(\iota_\cV)_!^{\mathrm R}C$ corresponds
to the flagged category  $\ob C\to\operatorname{Im}(\yoV_C) \subseteq \PShV(C)$, the full image of the Yoneda embedding \marked{Obs.}{7.18}{theorem.7.18}. By \cite{flagged},  flagged categories are in turn equivalent to Segal spaces (without a univalence/Rezk completeness condition).

\begin{defin}
\label{defin:univalent}
A valent $\cV$-enriched category $C$ is \emph{univalent} if its
underlying Segal space is Rezk complete. Equivalently, the Yoneda
functor $\yoV_C:\ob C\to\PShV(C)$ is a subcategory inclusion,
or $\ob C\to\PShV(C)^{\simeq}$ is a monomorphism of spaces
\marked{Def.}{7.1}{theorem.7.1} and
\marked{Cor.}{7.22}{theorem.7.22}.
We write $\Cat(\cV)\subseteq\vCat(\cV)$ for the full subcategory
of univalent categories.
\end{defin}
In particular, $\Cat(\Spaces)\simeq\Cat$
\marked{Cor.}{7.24}{thm:spacesenruniv}.

The inclusion admits a left adjoint $u:\vCat(\cV)\to\Cat(\cV)$, called \emph{univalization}.
On marked modules, it replaces $\yoV_C:\ob C \to\PShV(C)$ by
$\operatorname{Im}(\yoV_C)^{\simeq}\to\PShV(C)$
\marked{Prop.}{7.8}{prop:univalization}. In particular, the presheaf functor $\PShV: \vCat(\cV) \to \PrV$ factors through $u: \vCat(\cV) \to \Cat(\cV)$.

\begin{obs}
\label{obs:basechangeunivalence}
Since $\Spaces$ is initial in $\Alg(\Pr)$, it follows that right adjoint change of enrichment
$f^\rR_!:\vCat(\cW)\to\vCat(\cV)$ preserves the underlying
valent (equivalently, flagged) category. 
Consequently, it preserves and reflects
univalence and commutes with univalization:
\[
u(f^\rR_!D)\simeq f^\rR_!(uD).
\]
On the other hand, the left adjoint $f_!$ typically does not  preserve univalence; consider for example the terminal $f: \cV \to *$ so that $f_!$ sends a marked module $X\to \cM$ to $X\to \cM \otimes_{\cV} * \simeq *$ which is only univalent if $X$ is empty or contractible. 

Thus change of enrichment restricts to an adjunction
\[
u f_!:\Cat(\cV)\rightleftarrows\Cat(\cW):f^\rR_!,
\]
 see
\cite[Cor.~7.27 and Obs.~7.28]{marked}.
\end{obs}

By \marked{Cor.}{7.29}{theorem.7.29} and \cref{obs:basechangeunivalence}, univalent enriched
categories assemble into a functor
\[
\Cat(-):\Alg(\Pr)\to\Pr
\]
and univalization into a natural transformation
$u:\vCat(-)\To\Cat(-)$.

\begin{theorem}[{\cite[Obs.~8.13 and Cor.~8.20--8.21]{marked}}]
\label{thm:catlax}
The functor
$\Cat(-):(\Alg(\Pr),\otimes)\to(\lCat,\times)$
admits a unique lax symmetric monoidal structure making
the univalization natural transformation
$u:\vCat(-)\To\Cat(-)$ symmetric monoidal.

For $\rO$ an operad and $\cV\in\Alg_{\rO\otimes\E_1}(\Pr)$,
this equips $\Cat(\cV)$ with a unique $\rO$-monoidal
structure making $u:\vCat(\cV)\to\Cat(\cV)$
$\rO$-monoidal. This structure is compatible with colimits
and the enriched presheaf category functor
$\PShV:\CatV\to\PrV$ is $\rO$-monoidal.
\end{theorem}

We refer to this $\rO$-monoidal structure as the
\emph{univalized internal tensor product}.
In particular, for $\cV\in\Alg_{\E_k}(\Pr)$, $k\geq 2$,
$\Cat(\cV)$ inherits a closed $\E_{k-1}$-monoidal structure and hence is self-enriched.

\begin{lemma}\label{lem:presheafenriched}
For $\cV\in\Alg_{\E_2}(\Pr)$, the enriched presheaf category
functor $\PShV:\CatV\to\PrV$ canonically enhances to a
$\lCat(\cV)$-enriched functor, where the hom-$\cV$-categories
of $\PrV$ are $\LinFun(\cM,\cN)$ equipped with their
canonical $\cV$-enrichment.
\end{lemma}
\begin{proof}
By \cref{thm:catlax}, $\PShV$ is right $\CatV$-linear for the
$\CatV$-tensoring of $\PrV$ given by
$(\cM,C)\mapsto\cM\otimes_\cV\PShV(C)$.
By the adjunction $\cM\otimes_\cV-\dashv\LinFun(\cM,-)$ in $\PrV$ and
\cite[Prop.~6.33(2)]{marked}, the associated internal hom
is precisely $\LinFun(\cM,\cN)$ with its canonical
$\cV$-enrichment.
\end{proof}

In the remainder of the paper, $\cV$-enriched category
will mean univalent $\cV$-enriched category.

\subsection{Fully faithful functors}

\begin{defin}\label{def:fullyfaithful}
An enriched functor $F:C\to D$ is \emph{fully faithful} if
$\Hom_C(c,c')\to\Hom_D(Fc,Fc')$ is an equivalence for all
$c,c'\in\ob C$.
\end{defin}

By \marked{Prop.}{6.43}{prop:charff}, an enriched functor is fully faithful if and only if the induced functor $F_!:\PShV(C)\to\PShV(D)$ is fully faithful in the ordinary sense. Since taking presheaves factors through univalization $\vCat(\cV) \to \Cat(\cV) \to \PrV$, it follows that $F:C \to D$ is fully faithful if and only if $uF: uC\to uD$ is. 

The following statement is independently due to \cite[Thm. 2.4]{pushouts} in the non-enriched setting:
\begin{prop}
	\label{prop:pushoutff}
In a pushout square
\[
\begin{tikzcd}
A \po \ar[r] \ar[d] & B \ar[d]\\
C \ar[r] & D
\end{tikzcd}
\]
in $\vCat(\cV)$ or $\Cat(\cV)$, if the top horizontal arrow is fully faithful, then so is the bottom horizontal arrow. 
\end{prop}
\begin{proof}
	By \marked{Prop.}{6.40}{prop:PShVcolim} the functors $\vCatV\to \CatV \to \PrV$ preserve colimits, so using \marked{Prop.}{6.43}{prop:charff}, it suffices to show that fully faithful functors in $\PrV$ are closed under pushouts. Since the forgetful functor $\PrV \to \Pr$ creates colimits, we can instead prove that fully faithful functors in $\Pr$ are closed under pushouts. But colimits in $\Pr$ are calculated as limits in $\PrR$ or equivalently $\widehat{\Cat}$ over the right adjoint diagram.
	By \cite[Prop. 2.6]{pushouts}, functors admitting a fully faithful left adjoint are closed under pullbacks, so we conclude.
\end{proof}

\section{Cauchy-complete enriched categories}
\label{sec:cauchy}

\subsection{Cauchy-complete enriched categories}

By the main theorem of \cite[Thm.~6.37 and Rem.~7.5]{marked}, the data of a univalent $\cV$-enriched category $C$ is equivalent to the data of a presentable $\cV$-module, namely its presheaf category $\cP_{\cV}(C) \in \PrV$, together with a marked subset $ \pi_0 \ob C \subseteq \pi_0 \PShV(C)^{\at, \simeq}$ amongst the atomic objects generating $\PShV(C)$ under small colimits and the $\cV$-action. 

In particular, there always is a canonical maximal marking by \emph{all} atomic objects:

\begin{defin}[{\cite{lawvere}}]\label{def:cc}
	A $\cV$-enriched category $C$ is \emph{Cauchy complete} if any atomic object in $\PShV(C)$ is representable.  Denote by $\CCatV \subseteq \CatV$ the full subcategory on the Cauchy-complete $\cV$-enriched categories.
\end{defin}
Classically, \cref{def:cc} is due to Lawvere who also observed that it generalizes the familiar notion from metric spaces, by considering such a metric space as a category enriched over the poset of non-negative real numbers.

Equivalently, $C$ is Cauchy complete if and only if the enriched Yoneda embedding $C\to \PShV(C)$ exhibits $C$ as the full $\cV$-enriched subcategory of $\PShV(C)$ on the atomic objects.

The goal of this section will be to establish a number of basic results and examples of Cauchy-complete categories.

\begin{theorem}[{\cite[Theorem 5.20]{ben2024naturality}}]
	\label{thm:PShVatomic}
	The presheaf functor $\PShV: \CatV \to \PrV$ restricts to an adjunction 
	\[ 
	\PShV: \CatV \rightleftarrows \PrViL: (-)^{\at}
	\]
	where the right adjoint sends $\cM$ to its $\cV$-enriched full subcategory of atomic objects. 
\end{theorem}
\begin{proof}
This is an immediate corollary of \marked{Thm.}{6.37}{}: In terms of marked modules, the right adjoint sends $\cM \in \PrV$ to the marked module given by the full subcategory $\overline{\cM^{\at}}$ of $\cM$ generated under colimits and $\cV$-action by the atomics, marked by the space $\cM^{\at, \simeq}$ of atomic objects in $\cM$. Since the space $\cM^{\at, \simeq}$ of  atomic objects in $\cM$ is small \marked{Prop.}{3.25}{} and since  atomics in $\cM$ are also atomic in $\overline{\cM^{\at}}$ (as follows for example from \marked{Cor.}{3.35}{} applied to the internal left adjoint functor $\PSh(\cM^{\at, \simeq}) \otimes \cV \to \cM$), this indeed defines a marked module. Since internal left adjoints preserve atomics, this assembles into a functor from $\PrViL$ to the category of marked modules as defined in \marked{Def.}{6.1}{} and hence defines a functor $\PrViL \to \CatV$. It follows from \marked{Prop.}{7.3}{} that the first map in the composite \[\Map_{\CatV}(C, \cM^{\at}) \to \Map_{\PrViL}( \PShV(C), \overline{\cM^{\at}}) \to \Map_{\PrViL}(\PShV(C), \cM) 
\] 
exhibits the left hand side as the full subspace of $\Map_{\PrV}(\PShV(C), \overline{\cM^{\at}})$  on those functors sending the objects of $C$ to objects in $\cM^{\at}$.  By \marked{Prop.}{3.32}{}, these are precisely the internal left adjoints. Hence, the first map is an equivalence. Since $\PShV(C)$ is atomically generated, its image in $\cM$ under any internally left adjoint functor must be $\cV$-generated by the image of the atomic objects, in particular it must be contained in  $\overline{\cM^{\at}} \subseteq \cM$. Hence, the second map is an equivalence. 
\end{proof}


\begin{cor}
	\label{cor:cauchyag}
	The adjunction  $\PShV \dashv (-)^{\mathrm{at}}$ from \cref{thm:PShVatomic} restricts\footnote{Given an adjunction $F: \rC \rightleftarrows \rD : G$ between categories $\rC, \rD$, denote by $\rC' \subseteq \rC$ the full subcategory on those objects $c \in \rC$ where the unit $\eta_c : c \to GF(c)$ is an isomorphism. Similarly, let $\rD' \subseteq \rD$ denote the full subcategory where the counit is an isomorphism. Then by \kerodon{02EX}, $F$ and $G$ restrict to an equivalence $F|_{\rC'} : \rC' \rightleftarrows \rD' : G|_{\rD'}$ which we call the \emph{nucleus} of the adjunction $F \dashv G$.} to an equivalence \[\CCatV \simeq \AgV\] between the full subcategory $\CCatV \subseteq \CatV$ on the Cauchy-complete $\cV$-enriched categories and the full subcategory $\AgV\subseteq \PrViL$ on the  atomically generated presentable $\mathcal{V}$-module categories.
\end{cor}
\begin{proof}
For $\cM \in \PrV$ and in  terms of marked modules, the counit is the inclusion $\overline{\cM^{\mathrm{at}}} \hookrightarrow \cM$ of the smallest full subcategory of $\cM$ containing the atomics and closed under colimits and tensoring. Hence, it is an equivalence if and only if $\cM$ is atomically generated. 
	On the other hand, for a $C\in \Cat(\cV)$, the unit $C \to \PShV(C)^{\at}$ is in terms of marked modules the map $(\ob C \to \PShV(C)) \to (\PShV(C)^{\at, \simeq} \to \PShV(C))$ and hence is an equivalence if and only if $\ob C \to \PShV(C)^{\at, \simeq}$ is an isomorphism, i.e.\  $C$ is Cauchy complete. 
\end{proof}

\begin{obs}\label{obs:subcategory} \cref{cor:cauchyag} implies that the presheaf functor $\PShV(-): \CCatV \to \PrV$ is a subcategory inclusion, i.e.\ a monomorphism in (large) categories. 
\end{obs}

\begin{cor}
	\label{cor:cauchy-completion}
	The full inclusion $\CCat(\cV) \subseteq \CatV$ admits a left adjoint $\CatV \to \CCatV$,  sending $C$ to  the full $\cV$-enriched subcategory $\PShV(C)^{\at}$ of atomic presheaves. 
\end{cor}
\begin{proof}
By \cref{cor:cauchyag}, the full inclusion $\CCat(\cV) \subseteq \CatV$  is equivalent to the functor $(-)^{\at}: \AgV \hookrightarrow  \PrViL \to \CatV$. By \cref{thm:PShVatomic}, the  functor $(-)^{\at}: \PrViL \to \CatV$ has a left adjoint $\PShV: \CatV \to \PrViL$ which factors through the full subcategory $\AgV \subseteq \PrViL$ and hence defines a left adjoint to the restriction of $(-)^{\at}$ to $\AgV$.
\end{proof}
\begin{defin} We denote the left adjoint of the full inclusion $\CCat(\cV) \subseteq \CatV$  by $\CCV{(-)}: \CatV \to \CCat(\cV)$ and call it \emph{Cauchy completion}. We write $\hat{C}$ if the enrichment category $\cV$ is clear.
\end{defin}

\begin{lemma} For $C\in \CatV$, the unit $C\to \widehat{C}^{\cV}$ of the Cauchy completion adjunction from \cref{cor:cauchy-completion} is a fully faithful enriched functor. It is an equivalence if and only if $C$ is Cauchy complete. 
\end{lemma}
\begin{proof} 
By definition, the unit is the factorization $C \to \PShV(C)^{\at} \subseteq \PShV(C)$ and hence is  fully faithful by full faithfulness of the enriched Yoneda embedding \marked{Obs.}{2.43}{}. It is surjective, and hence an equivalence, if and only if $C$ is Cauchy complete, by definition. 
\end{proof}

\begin{obs}
	\label{obs:cauchypresff}
	If $F: C\to D$ is a fully faithful $\cV$-enriched functor, then so is $\widehat{F}^{\cV} : \widehat{C}^{\cV} \to \widehat{D}^{\cV}$. Indeed, by \marked{Prop.}{6.43}{}, the left Kan extension $\PShV(F): \PShV(C) \to \PShV(D)$ is fully faithful, and so is its restriction $\widehat{F}^{\cV}$.
\end{obs}

\begin{lemma}
	\label{lem:imageCC}
	Let $F:C \to D$ be an enriched functor in $\Cat(\cV)$ and suppose $D$ is Cauchy complete. Denote by $\widehat{F}^{\cV} : \widehat{C}^{\cV} \to D$ its unique extension to the Cauchy completion of $C$. Then, the full image $\mathrm{Im}(\widehat{F}^{\cV})$ is contained in the Cauchy completion of the image $\widehat{\operatorname{Im}(F)} {}^{\cV} \subseteq D$. 
\end{lemma}
\begin{proof}
	Applying $\widehat{(-)}^{\cV}$ to the image factorization $C \to \mathrm{Im}(F) \subseteq D$ yields functors $\widehat{C}^{\cV} \to \widehat{\operatorname{Im}(F)} {}^{\cV} \to \widehat{D}^{\cV} \simeq D$ composing to $\widehat{F}^{\cV}$. Also by \cref{obs:cauchypresff}, the second functor is fully faithful. Hence, it must contain the image of $\widehat{F}^{\cV}$, i.e.\ we obtain a further factorization $\widehat{C}^{\cV} \to \mathrm{Im}(\widehat{F}^{\cV}) \subseteq \widehat{\operatorname{Im}(F)} {}^{\cV} \subseteq D$.
\end{proof}


\begin{defin}
	A $\cV$-enriched functor $F: C \to D$ is called a \emph{Morita equivalence} if it induces an equivalence $\PShV(F) : \PShV(C) \overset{\simeq}{\to} \PShV(D)$ on presheaf categories. Two  $\mathcal{V}$-enriched categories are called \emph{Morita equivalent} if their enriched presheaf categories  are isomorphic in $\PrV$.%
\end{defin}

\begin{obs}
	\label{obs:cauchyfacts}
	The following observations are immediate:
	\begin{itemize}
		\item For $C\in \CatV$, the unit $C\to \widehat{C}^{\cV}$ is a Morita equivalence. 
		\item An enriched functor  $F:C\to D$ is a Morita equivalence if and only if $\widehat{F}^{\cV}: \widehat{C}^{\cV}\to \widehat{D}^{\cV}$ is an equivalence.
		\item Enriched categories $C,D\in \CatV$ are Morita equivalent if and only if $\widehat{C}^{\cV}$ and $\widehat{D}^{\cV}$ are equivalent.
	\end{itemize}
	In particular $\CCatV \subseteq \CatV$ is the (Bousfield) localization at the Morita equivalences (and inverts \emph{precisely} the Morita equivalences).
\end{obs}

\begin{warning}
	\label{warn:moritaequiv}
	If $C$ and $D$ are Morita equivalent, the equivalence $\PShV(C) \simeq \PShV(D)$ is in particular internally left adjoint and thus restricts to a Morita equivalence $C\to \widehat{D}^{\cV}$ since internally left adjoint functors preserve atomic objects. However, neither a Morita equivalence $C \to D$ nor $D \to C$ needs to exist: Consider for example $\cV = \Spaces$ where Cauchy completion agrees with idempotent completion \cref{prop:basic-examples}, with $C = \Retr \sqcup \Idem^{\times 2}$ and $D = \Idem \sqcup \Retr^{\times 2}$ where $\Idem$ is the walking idempotent and $\Retr$ its idempotent completion, the walking section--retraction datum.
\end{warning}

\subsection{First examples}

We now use \cref{cor:cauchyag} to characterize Cauchy-complete categories enriched over the categories of spaces, commutative monoids and groups in spaces, truncated versions of the previous examples, and spectra. All of these $\cV$ share the property that the forgetful functor $\PrV \to \Pr$ is fully faithful: being a $\cV$-module is a \emph{property} of a presentable category. Such $\cV$ were considered in \HA{before Prop.}{4.8.2.11} and called \emph{modes} \cite[Def. 5.2.4]{ambidexterity}, and the theory of Cauchy-complete categories simplifies in this case (compare also \cite{redshift}).

\begin{reminder}
	\label{reminder:idempotent}
	A \emph{unital idempotent object} in a monoidal category $V$ is an object $E$ together with a morphism  $e: 1_V \to E$ so that both induced maps
	\begin{equation*}
		E \simeq E \otimes 1_V \overset{\id \otimes e}{\to} {E \otimes E}\, , \quad E \simeq 1_V \otimes E \overset{e \otimes \id}{\to} {E \otimes E}
	\end{equation*}
	are isomorphisms. If $V$ is symmetric monoidal, then by \HA{Proposition}{4.8.2.9} the forgetful functor $\CAlg(V) \to \Alg_{E_0}(V)$ restricts to an equivalence between the full subcategories of idempotent commutative algebras and unital idempotents; that is, any unital idempotent admits a unique commutative algebra structure with the same unit. By \HA{Prop.}{4.8.2.7} , the forgetful functor $\Mod_E(V) \to V$ is fully faithful and identifies the former as the full image of $E\otimes -: V \to V$.
	Unital idempotents in $V=\Pr$ are called \emph{modes}. 
\end{reminder}

\newcommand{\CGrp}{\mathrm{CGrp}}

Important modes include the category $\Sp$ of spectra, the category $\CMon$ of commutative monoids in $\cS$, and $\CGrp\subseteq\CMon$ its full subcategory of grouplike objects which is equivalent to the category $\Spcn$ of connective spectra; each equipped with their symmetric monoidal structures~\cite{loop}. By \HA{Proposition}{4.8.2.18} $\Pr_{\Sp} \subseteq \Pr$ is the full subcategory of presentable stable categories, while by \cite[Cor.~4.8]{loop}  $\Pr_{\CMon}$ is the full subcategory on presentable semiadditive categories and $\Pr_{\CGrp}$ is the full subcategory on presentable additive categories.

In the remainder of this subsection, we characterize Cauchy-complete categories over these modes.


We recall the following central definition. 
\begin{defin}A category $C \in \Cat$ is \emph{idempotent complete} if and only if the Yoneda embedding $C\hookrightarrow \PSh(C)$ is closed under retracts. \end{defin}

\begin{prop}\label{prop:basic-examples}
\begin{enumerate}[(1)]
\item\label{item:basic-spaces}
The underlying-category functor identifies $\Cat_+(\Spaces)$ with
the full subcategory $\Cat^{\mathrm{ic}}\subseteq\Cat$ of
idempotent-complete categories. 
\item\label{item:basic-cmon}
The underlying-category functor identifies $\Cat_+(\CMon)$ with
the subcategory $\Cat^{\mathrm{semiadd},\mathrm{ic}}\subseteq\Cat$
of semiadditive idempotent-complete categories and
finite-coproduct-preserving functors.
Under the identification of 
$\Pr_{\CMon}$ with the full subcategory $\Pr_{\mathrm{semiadd}} \subseteq \Pr$ on the semiadditive presentable categories~\cite[Cor.~4.8]{loop}, the $\CMon$-enriched presheaf functor becomes 
sifted cocompletion $
 \cP^\Sigma\colon
  \Cat^{\mathrm{semiadd},\mathrm{ic}}
  \longrightarrow\Pr_{\mathrm{semiadd}}$.

\item
The forgetful functor  $\Cat_+(\CGrp)\to\Cat_+(\CMon)$ identifies
its source with the full subcategory
$\Cat^{\mathrm{add},\mathrm{ic}}$
of additive idempotent-complete categories.
Under  the identification of $\Pr_{\CGrp}$ with the full subcategory $\Pr_{\mathrm{add}} \subseteq \Pr$ on the additive presentable categories from 
\cite[Corollary~4.8]{loop}, the $\CGrp$-enriched presheaf functor becomes sifted cocompletion. 
\item\label{item:basic-sp}
The underlying-category functor identifies $\Cat_+(\Sp)$ with
the subcategory $\Cat^{\mathrm{st},\mathrm{ic}}\subseteq\Cat$
of stable idempotent-complete categories and exact functors.
Under the identification of  $\Pr_{\Sp}$ with the full subcategory $\Pr_{\mathrm{st}} \subseteq \Pr$ of stable presentable categories~
\cite[Proposition~4.8.2.18]{HA}, the $\Sp$-enriched presheaf functor becomes
Ind-completion $\Ind\colon
  \Cat^{\mathrm{st},\mathrm{ic}}
  \longrightarrow\Pr_{\mathrm{st}}$.
  \end{enumerate}
\end{prop}

\begin{proof}
For $\cV=\Spaces$, an object $m\in \cM \in \Pr$ is atomic iff $\Map_\cM(m,-): \cM\to \Spaces$ preserves colimits, i.e.\ is \emph{completely compact} in the sense of \HTT{Def.}{5.1.6.2}. The claim therefore follows from \HTT{Prop.}{5.1.6.8}.

For $\cV=\CMon$ or $\CGrp$, an object $m$ in $\mathcal{M} \in \Pr_{\cV}$ is atomic if and only if  it is compact projective by \marked{Ex.}{3.24}{prop:atomicex}, i.e.\ if $\Map_{\cM}(m,-): \cM \to \Spaces$ preserves sifted colimits. 
By \cite[Prop.~3.2.8(2)]{soergel}, the subcategory of $\Pr$ on the compact projectively generated categories and the colimit-preserving functors preserving compact projectives is identified via the sifted cocompletion with the category of small idempotent-complete categories with finite coproducts. By \cite[Cor.~2.4]{loop} and \cite[Prop.~3.3.4(1)]{soergel}, this restricts to an identification between their full subcategories on the (semi)additive categories, whence identifying $\Cat_+(\cV) = \PrVag^{\mathrm{iL}}$ with the category of small idempotent-complete (semi)additive categories. 

For $\cM \in \Pr_{\Sp} = \Pr_{\mathrm{st}}$, an object $m \in \cM$ is atomic if and only if  it is compact by \marked{Ex.}{3.24}{prop:atomicex}, so the category of atomically generated presentable $\Sp$-module categories and internal left adjoints is equivalent to that of compactly generated stable categories and colimit-preserving functors preserving compact objects. By~\cite[Prop.~3.3.4(2)]{soergel}, this is equivalent to the category of stable, idempotent-complete categories with equivalence implemented by the Ind-completion. 
	\end{proof}

\begin{warning}
For $\cV=\CMon,\CGrp$, or $\Sp$, the underlying-category functor
$\Cat(\cV)\to\Cat$ is not a subcategory inclusion --- a $\cV$-enrichment is data ---, only its restriction to the full subcategory $\Cat_+(\cV)$ is.
\end{warning}

\begin{rem}\label{rem:truncatedcmon}
Similar arguments show that the first three statements also hold for $(k+1,1)$-categories for $k \geq 0$,
with $\Spaces$, $\CMon$, and $\CGrp$ replaced by the modes 
$\Spaces_{\leq k}$,
$\CMon(\Spaces_{\leq k}) \simeq \Spaces_{\leq k} \otimes \CMon$, and
$\CGrp(\Spaces_{\leq k}) \simeq \Spaces_{\leq k} \otimes \CGrp$, respectively, classifying ((semi-)additive) presentable $(k+1,1)$-categories.
Thus, $\Cat_+(\Spaces_{\leq k}) \subseteq \Cat$ is the full subcategory on the idempotent-complete $(k+1,1)$-categories while $\Cat_+(\CGrp(\Spaces_{\leq k})) \subseteq \Cat_+(\CMon(\Spaces_{\leq k}))$ are the categories of (semi)additive idempotent-complete $(k+1,1)$-categories. 
In particular, for $\Ab = \CGrp(\Set)$, the ordinary category of abelian groups, the underlying-category functor $\Cat_+(\Ab) \to \Cat$ identifies its source with the subcategory on the idempotent-complete additive $(1,1)$-categories and finite-coproduct-preserving functors.
These characterizations also follow from the norm criterion
\cref{thm:normmap}; see \cref{ex:cartesianatomic,ex:CMonSpcncalc}.
\end{rem}


\newcommand\IPrW{\mathbb{P}r_{\cW}}

\

\subsection{Base change}
\label{subsec:cauchymodules}

Recall from \cref{subsec:markedbg} that any morphism $f:\cV\to\cW$ in $\Alg(\Pr)$ induces an adjunction
\[
u f_!:\Cat(\cV)\rightleftarrows\Cat(\cW):f^\rR_!
\]
where $f_!$ and $f^\rR_!$ are given by applying $f$ and $f^\rR$ homwise, respectively, and $u$ denotes univalization. 
We now investigate its compatibility with Cauchy completion.

\begin{prop}
\label{prop:contrachangeunicc}
Let $f:\cV\to\cW$ be a morphism in $\Alg(\Pr)$.
\begin{enumerate}[(1)]
\item Left adjoint change of enrichment $uf_!: \Cat(\cV) \to \Cat(\cW)$ preserves Morita equivalences. In particular, if $C\in \Cat(\cV)$, then the fully faithful functor $uf_!C \to uf_! \widehat{C}^{\cV}$ is a Morita equivalence, i.e.\ an equivalence after $\cW$-Cauchy completion. 
\item Right adjoint change of enrichment
$f^\rR_!:\Cat(\cW)\to\Cat(\cV)$ preserves Cauchy-complete
categories. Hence, for any $D\in \Cat(\cW)$, the inclusion $D \to \widehat{D}^{\cW}$ induces a fully faithful functor 
\[
\widehat{f^\rR_!D} {}^{\,\cV}
\longrightarrow f^\rR_!\bigl(\widehat D^{\,\cW}\bigr).\]
\end{enumerate}
\end{prop}
\begin{proof}
Since $\PShW(uf_! -) \simeq \PShV(-) \otimes_{\cV} \cW$, it follows that $uf_!$ preserves Morita equivalences. By adjunction, $f^\rR_!$ preserves the Morita-local objects, which are the Cauchy-complete categories by \cref{obs:cauchyfacts}.
Since $f^\rR_!$ preserves fully faithful functors and Cauchy-complete categories, it follows from \cref{obs:cauchypresff} that for any $D\in \Cat(\cW)$ the fully faithful functor $f^\rR_! D \to f^\rR_!(\widehat{D}^{\cW})$ extends to a fully faithful functor from the Cauchy completion of its domain. 
\end{proof}

\begin{warning}
Left adjoint change of enrichment $u f_!:\Cat(\cV)\to\Cat(\cW)$ need not preserve Cauchy completeness.
For example, the terminal category is Cauchy complete over $\Spaces$. Under $\Sigma^\infty_+:\Spaces\to\Sp$, its image has one object with endomorphism spectrum the sphere. Its univalization is not stable and hence is not Cauchy complete over $\Sp$.
\end{warning}

\begin{prop}
\label{lem:atomicmodules}
Let $f:\cV\to\cW$ be a morphism in $\Alg(\Pr)$ and
$\cN\in\PrW$.
\begin{enumerate}[(1)]
\item If $1_\cW$ is atomic for the right $\cV$-action on
$\cW$, then every $\cW$-atomic object of $\cN$ is also 
$\cV$-atomic.
\item If, moreover, $f^\rR:\cW\to\cV$ is conservative, $\cV$- and $\cW$-atomics coincide. 
\end{enumerate}
\end{prop}

\begin{proof}
Write $\cN|_{\cV}\in \PrV$ for $\cN$ with $\cV$-action restricted along $f: \cV \to \cW$.
For $n\in\cN$, there is a canonical equivalence
\[
\iHom_{\cN|_{\cV}}(n,-)
\simeq f^\rR\circ\iHom_\cN(n,-) : \cN \to \cV.
\]
Since $1_{\cW}$ is right $\cV$-atomic, $f^\rR$ preserves
colimits and is right $\cV$-linear, proving (1).
On the other hand,  if $f^\rR$ is conservative and $n$ is $\cV$-atomic so that $f^\rR\iHom_{\cN}(n,-): \cN \to \cV$ preserves colimits and the $\cV$-action, then so does $\iHom_{\cN}(n,-): \cN \to \cW$. Since the image of $f$ generates $\cW$ under colimits by \cite[Prop.~3.7]{marked}, it follows that $\iHom_{\cN}(n,-)$ in fact preserves the $\cW$-action.
\end{proof}

\begin{ex}
\label{ex:modulesatomic}
Let $\cV\in\Alg_{\E_2}(\Pr)$ and $A\in\Alg_{\E_2}(\cV)$.
The free--forgetful adjunction
\[
F:\cV\rightleftarrows\LMod_A(\cV):F^\rR
\]
has conservative, colimit-preserving, $\cV$-linear right
adjoint; see \HA{Cor.}{4.2.3.5}.
Thus, in any $\LMod_A(\cV)$-module, atomicity over
$\LMod_A(\cV)$ agrees with atomicity over $\cV$.
\end{ex}

\begin{rem}
A morphism $f:\cV\to\cW$ in $\Alg(\Pr)$ is
\emph{almost rigid} if multiplication
\[
\mu:\cW\otimes_\cV\cW\longrightarrow\cW
\]
is internally left adjoint in the $2$-category $\BMod{\cW}{\cW}(\Pr)$. It is \emph{rigid} if, additionally,
$f:\cV\to\cW$ is internally left adjoint in $\BMod{\cV}{\cV}(\Pr)$. 
These are \cite[Def.~2.2.1]{stefanichtannaka}
applied to the monoidal $2$-category
$\BMod{\cV}{\cV}(\Pr)$.
For $f$ in $\CAlg(\Pr)$, rigidity agrees with
\cite[Def.~4.36]{ramzi2024locally} as introduced for stable categories in \cite{gr}.
We return to these notions in \cref{subsec:rigidalgebras}.

By the associative analogue of
\cite[Cor.~4.55]{ramzi2024locally}, if $f:\cV\to\cW$ is rigid,
then $\cV$- and $\cW$-atomic objects in every $\cN\in\PrW$ coincide. This almost implies \cref{lem:atomicmodules}:
If $f^\rR$ is conservative and $1_\cW$ is atomic for the left \emph{and} right $\cV$-actions, then $f$ is rigid:
Indeed, the unit inclusions
$\cW\to\cW\otimes_{\cV}\cW$ are internal left adjoints
by \cite[\markedthm{Cor.}{3.40}(2)]{marked} and colimit dominant
in the sense of \marked{Def.}{3.6}{} by
\marked{Prop.}{3.7}{} and \marked{Cor.}{3.18}{}.
Applying \marked{Prop.}{3.34}{} to their composites with
$\cW\otimes_{\cV}\cW\to\cW$, which are identities,
shows that multiplication is an internal left adjoint
both in right and left $\cW$-modules. For an $\E_2$-monoidal $f$, the two atomicity conditions on $1_{\cW}$ agree. However, for merely associative $f$, there can be non-rigid $f$ for which the assumptions of \cref{lem:atomicmodules} still hold. 
\end{rem}

\begin{cor}
	\label{lem:modulesamepresheaf}
	Let $f: \cV \to \cW$ in $\Alg(\Pr)$ such that $1_\cW \in \cW$ is $\cV$-atomic for the right $\cV$-action and  $ f^\rR$ is conservative. Then, for $D\in \Cat(\cW)$, the canonical $\cV$-linear map 
	\[ \PShV(f^\rR_! D) \to \PShW(D) 
	\]is an equivalence. \end{cor}
\begin{proof}
In terms of marked modules, it follows from \marked{Ex.}{6.15}{} and \marked{Prop.}{6.18}{} that $f_!$ sends a marked $\cV$-module $(X\to \cM)$ to $(X\to \cM \otimes_{\cV} \cW)$. If $f^\rR$ is conservative, we claim that restriction of scalars sends  a marked $\cW$-module $(Y \to \cN)$ to a marked $\cV$-module $(Y \to \cN|_{\cV})$. Indeed, $\cV$-atomicity of the image follows from \cref{lem:atomicmodules} and the image generates under colimits and $\cV$-tensoring by \cref{lem:atomicmodules} and  \marked{Lem.}{3.9}{lem:colimdomtensor}. The extension--restriction adjunction $-\otimes_\cV\cW:\PrV
\rightleftarrows
\PrW:(-)|_\cV $ therefore induces an adjunction on marked modules whose right adjoint hence identifies with $f^\rR_!$. 
\end{proof}

\begin{prop}
\label{cor:modulescauchy}
Let $f:\cV\to\cW$ be a morphism in $\Alg(\Pr)$ such that
$1_\cW$ is $\cV$-atomic for the right $\cV$-action induced by $f$ and
$f^\rR:\cW\to\cV$ is conservative.
For every $D\in\Cat(\cW)$, the comparison in
\cref{prop:contrachangeunicc} is an equivalence:
\[
\widehat{f^\rR_!D} {}^{\,\cV}
\simeq f^\rR_!\bigl(\widehat D^{\,\cW}\bigr).
\]
Consequently, $D$ is Cauchy complete if and only if
$f^\rR_!D$ is Cauchy complete.
\end{prop}
\begin{proof}
Combine \cref{lem:modulesamepresheaf} and \cref{lem:atomicmodules}. 
\end{proof}

\begin{ex}
\label{ex:LModACauchy}
Let $\cV\in\Alg_{\E_2}(\Pr)$ and $A\in\Alg_{\E_2}(\cV)$. Following \cref{ex:modulesatomic}, any $\LMod_A(\cV)$-enriched category is $\LMod_A(\cV)$-Cauchy complete if and only if its underlying $\cV$-enriched category is $\cV$-Cauchy complete. 
\end{ex}

Hence, the forgetful functor $\CCat(\LMod_A(\cV)) \to \Cat(\LMod_A(\cV)) \to \Cat(\cV)$ factors through $\CCat(\cV) \hookrightarrow \Cat(\cV)$. This can in fact be improved:

\begin{prop}\label{prop:vcatLMod}
Let $k\geq 0$, $\cV\in\Alg_{\E_{k+2}}(\Pr)$ and $A\in\Alg_{\E_{k+2}}(\cV)$.
The forgetful functors
\[
\CCat(\LMod_A(\cV))\longrightarrow\CCat(\cV)
\longleftarrow\CCat(\RMod_A(\cV))
\]
are monadic and induce $\E_k$-monoidal equivalences
\[
\begin{aligned}
\CCat(\LMod_A(\cV))&\simeq\RMod_{\widehat{B}A}(\CCat(\cV)),\\
\CCat(\RMod_A(\cV))&\simeq\LMod_{\widehat{B}A}(\CCat(\cV)).
\end{aligned}
\]
Here, both sides are equipped with the $\E_k$-monoidal Cauchy-completed tensor product constructed in \cref{defin:internalcompletedtensor}, respectively the relative tensor product over $\widehat{B}A$ therein.
\end{prop}
\begin{proof}
By \cref{prop:PShCCatmonoidal}, $\PShV\colon\CCat(\cV)\to\PrV$ is
$\E_{k+1}$-monoidal and preserves colimits, with
$\PShV(\widehat{B}A)\simeq\PShV(BA)\simeq\LMod_A(\cV)$ as $\E_{k+1}$-algebras in $\PrV$.
It thus induces an $\E_k$-monoidal subcategory inclusion
\[
\RMod_{\widehat{B}A}(\CCat(\cV))
\xhookrightarrow{\PShV}\RMod_{\LMod_A(\cV)}(\PrV)\simeq\Pr_{\LMod_A(\cV)}.
\]
By definition, this is the subcategory of $\Pr_{\LMod_A(\cV)}$ on the $\cV$-atomically generated $\cM$ for which the action map $\cM \otimes_{\cV} \LMod_A(\cV) \to \cM$ is a $\cV$-internal left adjoint  and on the functors preserving $\cV$-atomic objects. By \cref{lem:atomicmodules}, $\cV$-atomic and $\LMod_A(\cV)$-atomic objects coincide. Since free modules generate $\LMod_A(\cV)$ under colimits, atomic generation over $\cV$ and $\LMod_A(\cV)$
also agrees. Moreover, the action functor $\cM \otimes_{\cV} \LMod_A(\cV) \to \cM$ is an internal left adjoint since it preserves $\cV$-atomics. Hence, this is the subcategory of $\LMod_A(\cV)$-atomically generated $\LMod_A(\cV)$-modules and $\LMod_A(\cV)$-internal left adjoints, hence identifies $\E_k$-monoidally with $\CCat(\LMod_A(\cV))$ by \cref{cor:cauchyag,prop:PShCCatmonoidal}.

The second equivalence follows from reversing the monoidal structure on $\cV$. 
\end{proof}


\begin{warning}
Rigidity without conservativity of the right adjoint does not suffice for \cref{cor:modulescauchy}.
For example, for any group $G$ in spaces, considered as a monoidal category, the Day convolution monoidal category $\Fun(G, \cV)$ is rigid over $\cV$. However, as explained in \cref{ex:Daycc}, for  $C\in \Cat(\Fun(G, \Spaces))$ to be Cauchy complete, it does not suffice for its underlying category to be idempotent complete, hence Cauchy complete over $\Spaces$, $C$ also needs grading shifts. 
\end{warning}

\subsection{The Cauchy-completed tensor product}
\label{subsec:cauchyfunctorial}

Recall from \cite[\markedthm{Cor.}{7.27} and \markedthm{Cor.}{7.29}]{marked}  the functor $\Cat(-): \Alg(\Pr) \to \lCat$ mapping $\cV \mapsto \Cat(\cV)$, which unstraightens into a coCartesian fibration $\Enr \to \Alg(\Pr)$.

\begin{cor}\label{cor:basechangeadjoint}
	Denote by $\Enrp \subseteq \Enr$ the full reflective subcategory on Cauchy-complete enriched categories. The induced functor $ \Enrp \to \Alg(\Pr)$ is a Cartesian and coCartesian fibration preserving limits and colimits. Cartesian transport along $f: \cV \to \cW$ is inherited from $\Enr$ and given by $f^\rR_!$, while coCartesian transport is given by applying $f_!$ and then univalizing and Cauchy-completing.
\end{cor}

\begin{proof}
		A full subcategory of a Cartesian fibration closed under Cartesian transports is still a Cartesian fibration with the same transports by \marked{Lemma}{A.15}{lem:coCartrefl}, which is the case for us by \cref{prop:contrachangeunicc}. These transports $f^\rR_!$ admit left adjoints $\widehat{u f_!}$, exhibiting $ \Enrp \to \Alg(\Pr)$ as a coCartesian fibration as well.
\end{proof}


In \marked{Cor.}{8.19}{prop:univalenttensor}, we constructed a symmetric monoidal structure on $\Enr$ recovering the enriched tensor products of  \cite{haugseng}, see~\marked{Cor.}{10.14}{}. 
\begin{cor}
	\label{prop:cauchytensor}
	The external tensor product induces a unique symmetric monoidal structure $\hat{\boxtimes}$ on the full subcategory $\Enrp \subseteq \Enr$ on Cauchy-complete enriched categories for which the Cauchy completion functor $\widehat{(-)}: \Enr \to \Enrp$ is symmetric monoidal. 
\end{cor}
\begin{proof}
	As in \marked{Cor.}{8.19}{prop:univalenttensor}, it suffices to show that the external tensor product preserves Morita equivalences, which is immediate from its construction via the tensor product in $\Pr$.
\end{proof}
We refer to this symmetric monoidal structure as the \emph{external Cauchy-completed tensor product}. 

Straightening immediately yields the following corollary:
\begin{cor}\label{cor:CCatlax}
	There is a unique lax symmetric monoidal structure on \[
	\CCat(-): (\Alg(\PrL), \otimes) \to (\lCat, \times) 
	\]
	for which the Cauchy completion natural transformation $\widehat{(-)}^{-}:\Cat(-) \To \CCat(-) $ is symmetric monoidal for the symmetric monoidal structure on $\Cat(-)$ from \marked{Cor.}{8.20}{cor:catpreservescolims}.  Moreover, for $\cV, \cW \in \Alg(\Pr)$ the induced functor 
	\[ \CCat(\cV) \times \CCat(\cW) \to \CCat(\cV \otimes \cW)\]
	preserves colimits separately in both variables.
\end{cor}
\begin{proof}
	Analogous to \marked{Cor.}{8.20}{cor:catpreservescolims}.
\end{proof}

\begin{cor}
	\label{defin:internalcompletedtensor}
	\label{prop:CCatclosed}
	For $\rO$ an operad and $\cV \in \Alg_{\rO \otimes \E_1}(\Pr)$ a presentably $\rO\otimes \E_1$-monoidal category, there is a unique $\rO$-monoidal structure on $\CCat(\cV)$ such that the Cauchy completion functor $\widehat{-}^{\cV}: \Cat(\cV) \to \CCat(\cV)$ is $\rO$-monoidal. This $\rO$-monoidal structure is compatible with colimits; for any $n$-ary operation $\phi \in \Mul_{\rO}(o_1, \dots, o_n ; o)$ the induced functor
	\[
	\prod_{i=1}^n \CCat(\cV)_{o_i}  \overset{\hat{\otimes}_{\phi}}{\rightarrow} \CCat(\cV)_o
	\]
	preserves colimits in each variable separately. 
	The internal homs are computed in $\vCat(\cV)$  and are already univalent and Cauchy complete.	\end{cor}
	\begin{proof}
	The first part follows directly from \cref{cor:CCatlax}; the statement about internal homs holds in any $\rO$-monoidal localization. 
	\end{proof}
We refer to the $\rO$-monoidal structure from \cref{defin:internalcompletedtensor} as the \emph{(internal) Cauchy-completed tensor product}.

	\begin{cor}\label{prop:enrichedfunctorccat}
Let $\cV\in\Alg_{\E_2}(\Pr)$, $C\in\vCat(\cV)$, and $D\in\CCat(\cV)$.
Then the enriched functor category $\FunV(C,D)$ is univalent and Cauchy complete, and restriction along $C\to\widehat{uC}^{\cV}$ induces an equivalence
\[
\FunV(\widehat{uC}^{\cV},D)
\xrightarrow{\;\sim\;}
\FunV(C,D).
\]
Here $\FunV$ denotes either the left or the right enriched
functor category.\footnote{For merely $\E_2$-monoidal $\cV$,
the monoidal category $\Cat(\cV)$ is biclosed; the two internal homs are given by different $\cV$-enrichments of the category of enriched functors, see \cite[Rem.~9.5]{haugseng2023tensor}.}
In particular, $\CCat(\cV)$ is biclosed monoidal, with internal
Homs given by these enriched functor categories.
\end{cor}
	\begin{proof}
	All statements are immediate consequences of the fact that $\vCat(\cV) \xrightarrow{u} \Cat(\cV) \xrightarrow{\widehat{(-)}^{\cV}} \CCat(\cV)$ are $\E_1$-monoidal localizations and that $\FunV(C,D)$ is the internal hom in $\vCat(\cV)$. 
	\end{proof}

\begin{prop}\label{prop:PShCCatmonoidal}
For $\rO$ an operad and $\cV\in\Alg_{\rO\otimes\E_1}(\Pr)$, the enriched presheaf
functor $\PShV:\CCatV\to\PrV$ preserves colimits and is $\rO$-monoidal for
the Cauchy-completed internal tensor product and the relative tensor product
$\otimes_\cV$, respectively. In particular, by \cref{obs:subcategory},
it exhibits $\CCatV$ as an $\rO$-monoidal subcategory of $\PrV$.
\end{prop}
\begin{proof}
The composite $\vCatV\to\CatV\to\CCatV\xrightarrow{\PShV}\PrV$ is
$\rO$-monoidal by \marked{Obs.}{8.13}{} and preserves colimits by
\marked{Prop.}{6.40}{prop:PShVcolim}. The claim follows since the first
two functors are $\rO$-monoidal localizations.
\end{proof}

\begin{prop}
	\label{prop:internalCartesian}
	If $\cV \in \CAlg(\Pr)$ is Cartesian symmetric monoidal, then the internal tensor products on $\vCatV, \CatV$ and $\CCatV$ are Cartesian as well.
\end{prop}
\begin{proof}
	For $\vCatV$ this follows from \cite[Prop. 3.5.8]{stefanich}. Since symmetric monoidal localizations of Cartesian symmetric monoidal categories remain Cartesian, the statement follows. 
\end{proof}

\subsection{The norm criterion}
We characterize left adjoint $1$-morphisms by a norm map and apply
this criterion to atomic objects and Cauchy completion.

\begin{defin}
\label{defin:closed}
A $2$-category $\bD$ is \emph{right closed} if for every $c\in \bD$, postcomposition
with every $1$-morphism $f:a\to b$ admits a right adjoint:
\[
f\circ-\colon \Hom_{\bD}(c,a)
\rightleftarrows
\Hom_{\bD}(c,b)\colon\iNat_b(f,-)
\]
It is \emph{left closed} if for every $c\in \bD$,  precomposition with every $1$-morphism $f:a\to b$
admits a right adjoint:
 	\[
 	- \circ f \colon \Hom_{\bD}(b, c)\rightleftarrows \Hom_{\bD}(a, c)\colon {}_a \iNat(f, -)
 	\]
It is \emph{closed} if both conditions hold.
\end{defin}

For $1$-morphisms $f:a\to b$ and $z:d\to b$ in a right-closed
$2$-category, $\iNat_b(f,z):d\to a$ is sometimes called the
\emph{right Kan lifting} of $z$ through $f$.
Dually, in a left-closed $2$-category, for $y:a\to c$ the
$1$-morphism ${}_a\iNat(f,y):b\to c$ is sometimes called the
\emph{right Kan extension} of $y$ along $f$;
see \cite[\S2.2]{lack2companion}.

\begin{defin}
\label{defin:norm}
Let $\bD$ be a right-closed $2$-category, and let $f:a\to b$ and $x:c\to b$
be $1$-morphisms. We define the \emph{norm map} 
\[
\mathrm{Nm}_{f,x}\colon 
\iNat_b(f,\id_b)\circ x
\longrightarrow
\iNat_b(f,x), 
\] a $2$-morphism in $\bD$, as the evaluation at $\id_b \in \Hom_{\bD}(b,b)$ of the Beck--Chevalley transformation obtained by horizontally passing to right adjoints in the square 
\[
\begin{tikzcd}
\Hom_{\bD}(b,a)
  \ar[r,"f\circ-"] \ar[d,"-\circ x"']
&
\Hom_{\bD}(b,b)
  \ar[d,"-\circ x"]
\\
\Hom_{\bD}(c,a)
  \ar[r,"f\circ-"']
&
\Hom_{\bD}(c,b)
\end{tikzcd}.
\]
\end{defin}


For left-closed $2$-categories, a dual norm map can be obtained by passing to the $2$-category with opposite $1$-morphism direction. 

\begin{prop}
\label{thm:closedbicatiL}
For a $1$-morphism $f:a\to b$ in a right-closed $2$-category $\bD$,
the following are equivalent:
\begin{enumerate}[(1)]
\item The $1$-morphism $f:a\to b$ admits a right adjoint.

\item For every $1$-morphism $x:c\to d$, the square
\[
\begin{tikzcd}
\Hom_{\bD}(d,a) \ar[r,"f\circ-"] \ar[d,"-\circ x"']
& \Hom_{\bD}(d,b) \ar[d,"-\circ x"]\\
\Hom_{\bD}(c,a) \ar[r,"f\circ-"']
& \Hom_{\bD}(c,b)
\end{tikzcd}
\]
is horizontally right adjointable, i.e.\ for every $1$-morphism
$z:d\to b$, the Beck--Chevalley mate $\iNat_b(f,z)\circ x\longrightarrow\iNat_b(f,z\circ x)$
is an isomorphism.

\item For every $1$-morphism $x:c\to d$, the square
\[
\begin{tikzcd}
\Hom_{\bD}(b,c) \ar[r,"-\circ f"] \ar[d,"x\circ-"']
& \Hom_{\bD}(a,c) \ar[d,"x\circ-"]\\
\Hom_{\bD}(b,d) \ar[r,"-\circ f"']
& \Hom_{\bD}(a,d)
\end{tikzcd}
\]
is vertically right adjointable, i.e.\ for every $1$-morphism
$z:b\to d$, the Beck--Chevalley mate
$\iNat_d(x,z)\circ f\longrightarrow\iNat_d(x,z\circ f)
$
is an isomorphism.

\item For every $1$-morphism $x:c\to b$, the norm $2$-morphism
\[
\mathrm{Nm}_{f,x}:
\iNat_b(f,\id_b)\circ x\longrightarrow\iNat_b(f,x)
\]
is an isomorphism.

\item For every $1$-morphism $x:c\to b$, the norm $2$-morphism
\[
\mathrm{Nm}_{x,f}:
\iNat_b(x,\id_b)\circ f\longrightarrow\iNat_b(x,f)
\]
is an isomorphism.

\item The norm $2$-morphism
\[
\mathrm{Nm}_{f,f}:
\iNat_b(f,\id_b)\circ f\longrightarrow\iNat_b(f,f)
\]
is an isomorphism.

\item The following diagram in $\Hom_{\bD}(a,a)$ admits a dashed lift:
\[
\begin{tikzcd}
& \iNat_b(f,\id_b)\circ f \ar[d,"\mathrm{Nm}_{f,f}"]\\
\id_a \ar[r,"\id_f"'] \ar[ur,dashed,"\eta"]
& \iNat_b(f,f).
\end{tikzcd}
\]
\end{enumerate}
In this case $\iNat_b(f,\id_b):b\to a$ is right adjoint to $f:a\to b$.
\end{prop}

\begin{proof}
If $f:a\to b$ is left adjoint to $g:b\to a$, postcomposition
with $g$ is right adjoint to postcomposition with $f$.
Thus $\iNat_b(f,z)\simeq g\circ z$ for every $1$-morphism $z:d\to b$.
Under these identifications, the Beck--Chevalley transformation
in (2) has components the associativity isomorphisms
\[
(g\circ z)\circ x\longrightarrow g\circ(z\circ x).
\]
This proves $(1)\Rightarrow(2)$ and, on setting $z=\id_b$, identifies
the right adjoint as claimed.
The implication $(1)\Rightarrow(3)$ follows similarly by taking right adjoints in the square expressing that precomposition with $g:b\to a$ commutes with postcomposition with $x:c\to d$. 
The implications $(2)\Rightarrow(4)\Rightarrow(6)$ and 
$(3)\Rightarrow(5)\Rightarrow(6)$, and $(6)\Rightarrow(7)$
are immediate.
It thus suffices to prove $(7)\Rightarrow(1)$: we use the lifting $2$-morphism $\eta:\id_a\to \iNat_b(f,\id_b)\circ f$ as the unit and evaluation
$\epsilon:f\circ \iNat_b(f,\id_b)\to\id_b$ as the counit of an adjunction $f\dashv \iNat_b(f,\id_b)$. 
The lifting condition is the first triangle identity for $f:a\to b$. For the second triangle identity, note that $\epsilon$ induces, by definition, an isomorphism
\[
\Map_{\Hom_{\bD}(b,a)}
  \bigl(\iNat_b(f,\id_b),\iNat_b(f,\id_b)\bigr)
\xrightarrow{\;\sim\;}
\Map_{\Hom_{\bD}(b,b)}
  \bigl(f\circ\iNat_b(f,\id_b),\id_b\bigr)
\]
under which both sides of the second triangle identity map to $\epsilon$, by the first triangle identity. 
\end{proof}

\begin{obs}
\label{obs:functorialityinat}
\label{prop:functorialitynormmaps}
Let $F:\bD\to\bE$ be a $2$-functor between right-closed
$2$-categories, and let $f:a\to b$ and $z:d\to b$ be
$1$-morphisms in $\bD$. The mate, under $Ff\circ-\dashv\iNat_{Fb}(Ff,-)$, of
\[
Ff\circ F\iNat_b(f,z)
\simeq F(f\circ\iNat_b(f,z))
\longrightarrow Fz
\]
defines a comparison $2$-morphism
\[
F\iNat_b(f,z)\longrightarrow\iNat_{Fb}(Ff,Fz).
\]

For every $1$-morphism $x:c\to b$ in $\bD$, these comparisons
intertwine the norm $2$-morphisms:
\[
\begin{tikzcd}
F(\iNat_b(f,\id_b))\circ Fx
  \ar[r,"F(\mathrm{Nm}_{f,x})"] \ar[d]
&
F\iNat_b(f,x) \ar[d]
\\
\iNat_{Fb}(Ff,\id_{Fb})\circ Fx
  \ar[r,"\mathrm{Nm}_{Ff,Fx}"']
&
\iNat_{Fb}(Ff,Fx).
\end{tikzcd}
\]
Indeed, under the adjunction $Ff\circ- \dashv \iNat_{Fb}(Ff,-)$
both composites correspond to
\[
Ff\circ F(\iNat_b(f,\id_b))\circ Fx
\simeq F(f\circ\iNat_b(f,\id_b)\circ x)
\rightarrow Fx. 
\]
\end{obs}

\begin{obs}\label{obs:PrVclosed}
Let $\cV \in \Alg_{\E_2}(\Pr)$ and  $C\in \Cat(\PrV)$. Then, its underlying $2$-category (equivalently, its change of enrichment along the forgetful functor $\PrV \to \lCat$) is closed by the adjoint functor theorem: the hom-categories are presentable, and composition preserves colimits separately. 

In particular, for any $\cV \in \Alg(\Pr)$,  the $2$-category $\IPrV$ is  enriched in $\Pr$ and hence closed.
\end{obs}

\newcommand\End{\mathrm{End}}

\begin{lemma}
	\label{lem:adjointatomic}
	Let $\cV \in \Alg_{\E_2}(\Pr)$ and let $f: d\to d'$ be a $1$-morphism in a $\PrV$-enriched category $\bD \in \vCat(\PrV)$.
	If $f$ admits a right adjoint and $\id_{d} \in \End_{\bD}(d) \in \PrV$ is $\cV$-atomic, then $f$ is $\cV$-atomic as an object of $\Hom_\bD(d, d')$. If $f$ admits a left adjoint and $\id_{d'}$ is $\cV$-atomic, then $f$ is also $\cV$-atomic.
\end{lemma}
\begin{proof}
Suppose $f$ admits a right adjoint $f^\rR$. Postcomposition induces an adjunction
\[
f\circ-:\Hom_{\bD}(d,d)\rightleftarrows\Hom_{\bD}(d,d'):f^\rR\circ-
\]
in $\IPrV$. Hence $f\circ-$ preserves atomic objects and in particular sends $\id_d$ to the atomic object $f$. The dual statement follows similarly by precomposition.
\end{proof}

We now fix a presentably monoidal category $\cV \in \Alg(\Pr)$. 

Working in the $2$-category $\IPrV$ justifies the notation $\iNat$  in terms
of $\cV$-linear natural transformations: for parallel $1$-morphisms
$p,q:\cM\to\cN$, for example,
\[
\Map_{\LinFun(\cM,\cM)}
  \bigl(\id_{\cM},\iNat_{\cN}(p,q)\bigr)
\simeq
\Map_{\LinFun(\cM,\cN)}(p,q).
\]

\begin{notat}\label{notat:norm}
Via $\cM\simeq\LinFun(\cV,\cM)$, we identify an object
$m\in\cM$ with the $1$-morphism $m\otimes-:\cV\to\cM$
in $\IPrV$ and write
\[
m^\vee:=\iNat_{\cM}(m,\id_{\cM}):\cM\to\cV.
\]
For $x\in\cM$, its norm is a morphism in $\cV$:
\[
\mathrm{Nm}_{m,x}:m^\vee(x)\longrightarrow\iHom_{\cM}(m,x)
\]

For fixed $m\in\cM$, the norm maps assemble into a natural
transformation
\[
\mathrm{Nm}_{m,-}:m^\vee(-)\longrightarrow\iHom_{\cM}(m,-),
\]
adjoint under $m\otimes-\dashv\iHom_{\cM}(m,-)$ to the
$\cV$-linear evaluation natural transformation
\[
m\otimes m^\vee(-)\longrightarrow\id_{\cM},
\]
i.e.\ a morphism in $\LinFun(\cM,\cM)$.
\end{notat}

\begin{obs}
\label{obs:normbar}
\label{cor:normatomicinput}
For $\cM\in\PrV$ and $m,x\in\cM$, the norm
$\mathrm{Nm}_{m,x}:m^\vee(x)\to\iHom_{\cM}(m,x)$ is an isomorphism
if either $m$ or $x$ is atomic, by \cref{thm:closedbicatiL}.

In particular, since representables are atomic, it follows that for $C\in \Cat(\cV)$ and 
$m\in\PShV(C)$, the restriction 
$m^\vee (\yoV_{-}): \ob C \to \cV$  agrees with $\iHom_{\PShV(C)}(m, \yoV_{-}): \ob C \to \cV$.
For $x\in \PShV(C)$, applying \cref{obs:bar} to the composite
$\cV\xrightarrow{x}\PShV(C)\xrightarrow{m^\vee}\cV$ therefore yields the formula
\[
m^\vee(x)\simeq
\colim_{[n]\in\Delta^{\op}}
\colim_{c_0,\ldots,c_n\in\ob C}
\iHom_{\PShV(C)}(m,\yoV_{c_0})
\otimes\Hom_C(c_0,c_1)
\otimes\cdots\otimes
\Hom_C(c_{n-1},c_n)
\otimes x(c_n).
\]
By enriched Yoneda, the same expression can be written as
\[
\colim_{[n]\in\Delta^{\op}}
\colim_{c_0,\ldots,c_n\in\ob C}
\iHom_{\PShV(C)}(m,\yoV_{c_0})
\otimes\iHom_{\PShV(C)}(\yoV_{c_0},\yoV_{c_1})
\otimes\cdots\otimes
\iHom_{\PShV(C)}(\yoV_{c_n},x).
\]
In these terms, the norm
$\mathrm{Nm}_{m,x}:m^\vee(x)\to\iHom_{\PShV(C)}(m,x)$
is induced by composition in $\PShV(C)$.
\end{obs}

\begin{prop}
\label{thm:normmap}
Let $\cM\in\PrV$ and $m\in\cM$.
The following are equivalent:
\begin{enumerate}[(1)]
\item $m$ is atomic.
\item The norm
$\mathrm{Nm}_{m,m}:m^\vee(m)\to\iHom_{\cM}(m,m)$
is an isomorphism.
\item The identity $\id_m:1_\cV\to\iHom_{\cM}(m,m)$
factors through
$\mathrm{Nm}_{m,m}:m^\vee(m)\to\iHom_{\cM}(m,m)$.
\end{enumerate}
If $\cM=\PShV(C)$ for $C\in\Cat(\cV)$, condition (3) asks that
$\id_m:1_\cV\to\iHom_{\PShV(C)}(m,m)$ factor through the composition map
\[
\colim_{[n]\in\Delta^{\op}}
\colim_{c_0,\ldots,c_n\in\ob C}
\left(
\iHom_{\PShV(C)}(m,\yoV_{c_0})
\otimes\bigotimes_{j=1}^n\Hom_C(c_{j-1},c_j)
\otimes m(c_n)
\right)
\longrightarrow\iHom_{\PShV(C)}(m,m).
\]
\end{prop}

\begin{proof}
Apply \cref{thm:closedbicatiL} to $m:\cV\to\cM$.
The presheaf formulation follows from \cref{obs:normbar}.
\end{proof}

\begin{rem}
\label{rem:normcompare}
After identifying $\LinFun(\PShV(C), \cV)$ with the category of copresheaves on $C$ by \cref{obs:eilenberg-watts}, and given a  presheaf $m \in \PShV(C)$, the object $m^{\vee} \in \LinFun(\PShV(C), \cV)$ is classically referred to as the \emph{Isbell-dual copresheaf} of $m$.  Our terminology `norm map' stems from the fact that for an $x\in \PShV(C)$, $\mathrm{Nm}_{m,x}: m^\vee(x) \to \iHom_{\PShV(C)}(m,x)$ compares the $m^{\vee}$-weighted colimit of $x$ with the $m$-weighted limit. As such, it generalizes the norm map $X_{h G} \to X^{h G}$ between homotopy coinvariants and invariants for the action of a finite group $G$ in a semiadditive category, and more generally the norm map from higher semiadditivity \cite[Rem 4.1.12]{hopkinslurie}. 
Indeed, for $\cV \in \CAlg(\Pr)$, our norm map --- when applied to the free $\cV$-enriched category on a small space and $m=\mathrm{const}_{1_\cV}$ --- generalizes Cnossen's twisted norm map \cite[Prop.\ 3.7]{twistedambi}, which in turn generalizes the norm map defined by Hopkins--Lurie by \cite[Prop. 3.16]{twistedambi}.
\end{rem}

We now collect several applications of \cref{thm:normmap}.

\begin{lemma}
\label{lem:atomicretracts}
Let $\cV\in\Alg(\Pr)$ and $\cM\in\PrV$.
Retracts of atomic objects of $\cM$ are atomic.
\end{lemma}

\begin{proof}
Let $m\xrightarrow{i}n\xrightarrow{r}m$ exhibit $m$ as a retract
of an atomic object $n$.
By \cref{cor:normatomicinput}, the norm
$\mathrm{Nm}_{m,n}:m^\vee(n)\to\iHom_{\cM}(m,n)$
is an isomorphism, so $i:1_\cV\to\iHom_{\cM}(m,n)$ lifts to $m^\vee(n)$.
Composing with $m^\vee(r):m^\vee(n)\to m^\vee(m)$
and using naturality in the second variable gives a lift of
$\id_m:1_\cV\to\iHom_{\cM}(m,m)$ through
$\mathrm{Nm}_{m,m}:m^\vee(m)\to\iHom_{\cM}(m,m)$.
Hence $m$ is atomic by \cref{thm:normmap}.
\end{proof}

\begin{rem}
For $\cV=\Spaces$, the lemma recovers closure of completely
compact objects under retracts \HTT{Lem.}{5.1.6.4}.
More generally, for any $C\in\Cat_+(\cV)$, it follows that the underlying category of $C$ is idempotent complete. 
This also follows from  \cref{prop:contrachangeunicc}, since change of
enrichment along $\Map_\cV(1_\cV,-):\cV\to\Spaces$ preserves
Cauchy completeness.
\end{rem}

\begin{prop}
\label{prop:projatomicity}
\label{cor:1completlycpt}
Let $\cV\in\Alg(\Pr)$, $C\in\Cat(\cV)$ and $m\in\PShV(C)$.
\begin{enumerate}[(1)]
\item If the identity $\id_m:1_\cV\to\iHom_{\PShV(C)}(m,m)$
factors through
\[
\colim_{c\in\ob C}\iHom_{\PShV(C)}(m,\yoV_c)\otimes m(c)
\longrightarrow\iHom_{\PShV(C)}(m,m),
\]
then $m$ is atomic. The converse holds if
$\pi_0\Map_\cV(1_\cV,-):\cV\to\Set$ preserves $\Delta^{\op}$-indexed colimits.

\item If $\pi_0\Map_\cV(1_\cV,-):\cV\to\Set$ preserves all small
colimits, then $m$ is atomic if and only if, for some $c\in\ob C$,
the identity $\id_m:1_\cV\to\iHom_{\PShV(C)}(m,m)$ factors through
\[
\iHom_{\PShV(C)}(m,\yoV_c)\otimes m(c)
\longrightarrow\iHom_{\PShV(C)}(m,m).
\]
\end{enumerate}
The colimit-preservation hypotheses in (1) and (2) hold, respectively,
if $1_\cV$ is projective or completely compact.
\end{prop}

\begin{proof}
A factorization through a single tensor product gives one through
the colimit in (1), which in turn gives a lift through
$\mathrm{Nm}_{m,m}:m^\vee(m)\to\iHom_{\PShV(C)}(m,m)$
by \cref{obs:normbar}.
Thus both sufficient conditions imply atomicity by \cref{thm:normmap}.

For the converses, let $b_\bullet:\Delta^{\op}\to\cV$ be the bar
construction for $m^\vee(m)$ in \cref{obs:normbar}; in particular,
$
b_0=\colim_{c\in\ob C}\iHom_{\PShV(C)}(m,\yoV_c)\otimes m(c).
$
In the composite 
\[
\pi_0\Map_\cV(1_\cV,b_0)
\longrightarrow
\colim_{[n]\in\Delta^{\op}}\pi_0\Map_\cV(1_\cV,b_n)
\longrightarrow 
\pi_0\Map_\cV(1_\cV,m^\vee(m)),
\]
the first map is surjective since for any simplicial set $X: \Delta^\op \to \Set$ the map $X_0 \to \colim X$ (with the colimit computed in $\Set$) is surjective. The second map is an isomorphism by the hypothesis of (1). Therefore, an atomic $m$ admits a lift of its identity already
through $b_0$, proving (1).

Under the hypothesis of (2), moreover,
\[
\pi_0\Map_\cV(1_\cV,b_0)
\simeq
\colim_{c\in\ob C}
\pi_0\Map_\cV\left(1_\cV,
\iHom_{\PShV(C)}(m,\yoV_c)\otimes m(c)\right).
\]
Every element of this colimit of sets is represented at some
$c\in\ob C$, proving (2).
\end{proof}

\begin{prop}
\label{prop:CauchyCatretracts}
Let $\cV\in\Alg(\Pr)$ and suppose that
$\pi_0\Map_\cV(1_\cV,-):\cV\to\Set$ preserves all small colimits
and that the canonical lax monoidal structure on
$\Map_\cV(1_\cV,-):\cV\to\Spaces$ is strong monoidal.
Then, for $C\in\Cat(\cV)$, the atomic objects of $\PShV(C)$ are precisely
the retracts of representables.
Hence, $C$ is Cauchy complete if and only if its underlying
category is idempotent complete.
\end{prop}

\begin{proof}
By strong monoidality and enriched Yoneda, the criterion in
\cref{prop:projatomicity}(2) says that, for some $c\in\ob C$,
$\id_m:m\to m$ lies in the image of
\[
\Map_{\PShV(C)}(m,\yoV_c)\times\Map_{\PShV(C)}(\yoV_c,m)
\longrightarrow\Map_{\PShV(C)}(m,m), 
\]
i.e.\ $m$ is a retract of $\yoV_c$. 
\end{proof}

\begin{ex}
\label{ex:cartesianatomic}
If $\cV$ is cartesian monoidal, then
$\Map_\cV(1_\cV,-)\colon\cV\to\Spaces$ is strong monoidal. Hence \cref{prop:CauchyCatretracts} applies
whenever $\pi_0\Map_\cV(1_\cV,-)\colon\cV\to\Set$ preserves
colimits, in particular for $\Spaces$ and $\Spaces_{\leq k}$, $k\geq0$,
and for any $\infty$-topos satisfying this condition on global sections.
In particular, this includes \emph{locally local} $\infty$-topoi,
whose global sections functor has a right adjoint
\cite[Definition~3.2.1]{schreibercohesive}.
Examples are sheaves of spaces on smooth manifolds with the open-cover
topology \cite[Propositions~4.4.8--4.4.9]{schreibercohesive},
and $\kappa$-condensed spaces for an uncountable cardinal $\kappa$,
as well as light condensed spaces
\cite[Definition~2.2.1 and Lemma~2.2.6]{brinkcondensed}.
\end{ex}

\begin{ex}
\label{ex:CMonSpcncalc}
Let $\cV$ be the category $\CMon$  of commutative monoids in spaces,
or its full subcategory $\CGrp$ of grouplike commutative monoids,
equivalently connective spectra, or one of their truncated variants $\CMon(\Spaces_{\leq k}) \simeq \CMon \otimes \Spaces_{\leq k} $ and $\CGrp(\Spaces_{\leq k}) \simeq \CGrp \otimes \Spaces_{\leq k}$ for some $k\geq0$, with their usual tensor products~\cite{loop}.
For $C\in\Cat(\cV)$, the atomic objects of $\PShV(C)$ are precisely
the retracts of finite direct sums of representables.

Indeed, for $\cV = \CMon$ and $\CGrp$, the forgetful functor $\Map_{\cV}(1_{\cV}, -) : \cV \to \Spaces$ preserves sifted colimits by \HA{Cor.}{3.2.3.2} and \HA{Prop.}{1.4.3.9}; for these and their truncated variants it therefore follows that $\pi_0 \Map_{\cV}(1_{\cV}, -) : \cV \to \Set$ preserves sifted colimits,  so
\cref{prop:projatomicity}(1) applies.

Let $\cV_0$ denote $\CMon(\Set)$ or $\CGrp(\Set) = \Ab$, the category of ordinary commutative monoids or abelian groups,  respectively.
The functor $\pi_0:\cV\to\cV_0$ is a symmetric monoidal
left adjoint: it is obtained by tensoring
$\pi_0:\Spaces\to\Set$, or $\pi_0:\Spaces_{\leq k}\to\Set$
in the truncated case, with $\CMon$ or $\CGrp$ in $\Pr$.
Consequently,
\[
\pi_0\left(
\colim_{c\in\ob C}\iHom_{\PShV(C)}(m,\yoV_c)\otimes m(c)
\right)
\simeq
\sideset{}{^{\cV_0}}\colim_{c\in\ob C}
\pi_0\iHom_{\PShV(C)}(m,\yoV_c)\otimes\pi_0m(c).
\]
The colimit on the right is taken in ordinary commutative monoids
or abelian groups. Its elements are finite sums of elements from
the individual tensor products, each of which is a finite sum of
elementary tensors. Thus, by 
\cref{prop:projatomicity}(1), $m$ is atomic precisely when there are finitely many objects $c_1,\ldots,c_n\in\ob C$
(with $n=0$ allowed) and maps 
\[
i_j:m\to\yoV_{c_j},\quad r_j:\yoV_{c_j}\to m,\qquad
\id_m=\sum_{j=1}^n r_j\circ i_j,
\]
 with equality in
$\pi_0\Map_{\PShV(C)}(m,m)$. Since there is a symmetric monoidal left adjoint $\CMon \to \cV$, it follows that $\PShV(C) \in \Pr_{\CMon}$ and hence is semiadditive~\cite[Cor.~4.8]{loop}. Therefore, these maps exhibit $m$ as a
retract of $\bigoplus_{j=1}^n\yoV_{c_j}$.
Conversely, finite direct sums of atomic objects are atomic because finite products in $\cV$ are finite coproducts; their retracts are atomic by \cref{lem:atomicretracts}.
This gives an alternative proof that Cauchy-complete $\CMon$-, respectively $\CGrp$-enriched categories are idempotent-complete semiadditive, respectively additive, categories, \cref{prop:basic-examples}, and similarly for their truncated variants, \cref{rem:truncatedcmon}. 
\end{ex}

\begin{ex}
\label{ex:Daycc}
Let $I$ be a small monoidal category and equip
$\cV=\Fun(I,\Spaces)\simeq\PSh(I^{\op})$ with Day convolution.
Fix $C\in\Cat(\cV)$.
For $m,n\in\PShV(C)$ and $i\in I$, write
\[
\Map^i_{\PShV(C)}(m,n):=\iHom_{\PShV(C)}(m,n)(i)\in\Spaces
\]
for the space of maps of degree $i$; in particular,
$\Map^{1_I}_{\PShV(C)}(m,n)\simeq\Map_{\PShV(C)}(m,n)$.

The functor $\Map_{\cV}(1_{\cV}, -): \cV = \Fun(I, \Spaces) \to \Spaces$ is given by evaluation at $1_I$ and hence preserves colimits. It therefore follows from \cref{cor:1completlycpt} and the formula for the Day convolution tensor product that $m\in\PShV(C)$ is atomic precisely when, for some $c\in\ob C$,
$\id_m\in\Map_{\PShV(C)}(m,m)$ lies in the image of
\[
\colim_{(i,j,\alpha:i\otimes j\to1_I)}
\Map^i_{\PShV(C)}(m,\yoV_c)
\times\Map^j_{\PShV(C)}(\yoV_c,m)
\longrightarrow\Map_{\PShV(C)}(m,m),
\]
where the colimit is taken in $\Spaces$ and the map is induced
by enriched composition followed by $\alpha$.
Equivalently, $m$ is atomic if and only if there are $i,j\in I$, a morphism
$\alpha:i\otimes j\to1_I$, and points
$s\in\Map^i_{\PShV(C)}(m,\yoV_c)$ and
$r\in\Map^j_{\PShV(C)}(\yoV_c,m)$ whose composite maps to
$\id_m$ under $\alpha$, up to homotopy.
In particular, if $I = G$ is a group object in spaces, considered as a monoidal category, the atomic presheaves are precisely the retracts
of grading shifts of representables. Hence a category $C\in \Cat(\Fun(G, \Spaces))$ is Cauchy complete if and only if its underlying category is idempotent complete and if it has \emph{grading shifts} in the following sense: For every $c\in C$ and $g\in G$ the enriched presheaf
\[
\Hom_C(-,c)[g]\in\PSh_{\Fun(G,\Spaces)}(C)
\]
(where $-[g]\colon \Fun(G,\Spaces) \to \Fun(G,\Spaces)$ denotes grading shift, i.e.\ right tensoring with the representable associated to $g\in G$) is representable.\end{ex}

\begin{ex}
\label{ex:CauchyCatvCat}
Let $\cV_0\in\Alg_{\E_2}(\Pr)$ and equip
$\cV=\vCat(\cV_0)$ with its internal tensor product from \marked{Cor.}{8.10}{constr:internaltensor}.
Here $\Map_\cV(1_\cV,-)\simeq\ob\colon\vCat(\cV_0)\to\Spaces$ preserves colimits and is strong monoidal by
\marked{Cor.}{6.9}{prop:CatVcolimSpace}
and \marked{Cor.}{8.10}{constr:internaltensor}. 
By \cref{prop:CauchyCatretracts}, atomic $\vCat(\cV_0)$-enriched presheaves are precisely
the retracts of representables. In particular, $C\in \Cat(\vCat(\cV_0))$ is Cauchy complete (with respect to the $\vCat(\cV_0)$-enrichment) if and only if its underlying category is idempotent complete.  
\end{ex}

The same conclusion as in \cref{ex:CauchyCatvCat} holds for enrichment in univalent categories; its proof however needs a little more work since $\ob:\Cat(\cV_0)\to\Spaces$ need not preserve colimits. 

\begin{prop}
\label{prop:cauchycompleteCatV}
Let $\cV_0\in\Alg_{\E_2}(\Pr)$ and equip
$\cV=\Cat(\cV_0)$ with its univalized internal tensor product from \marked{Def.}{8.22}{defin:internalcompletedtensor}.
For $C\in \Cat(\Cat(\cV_0))$, the atomic objects of
$\PSh_{\Cat(\cV_0)}(C)$ are precisely the retracts of representables.
 In particular, $C$ is Cauchy complete (with respect to the $\Cat(\cV_0)$-enrichment) if and only if its underlying category is idempotent complete.
\end{prop}

\begin{proof} 
Write $u:\vCat(\cV_0)\to\Cat(\cV_0)$ for univalization, the left adjoint to the full inclusion, which we suppress in the notation.
For every $D\in\vCat(\cV_0)$, the canonical map
$\ob D\to\ob uD$ is surjective on connected components (where we abuse notation and write 
$\ob u D$ for the underlying space of $uD\in\Cat(\cV_0)$).
Since $\ob:\vCat(\cV_0)\to\Spaces$ preserves colimits
and is monoidal, \cref{obs:normbar,thm:normmap} imply that,
if $m\in\PShV(C)$ is atomic, its identity lifts through
\[
\begin{aligned}
&\colim_{[n]\in\Delta^{\op}}
 \colim_{c_0,\ldots,c_n\in\ob C}
 \Map_{\PShV(C)}(m,\yoV_{c_0})
 \times\Map_C(c_0,c_1)\times\cdots\times\Map_C(c_{n-1},c_n)
 \times\Map_{\PShV(C)}(\yoV_{c_n},m)
\\
&\quad\simeq
\ob\left(
 \colim_{[n]\in\Delta^{\op}}
 \colim_{c_0,\ldots,c_n\in\ob C}
 \iHom_{\PShV(C)}(m,\yoV_{c_0})
\otimes\Hom_C(c_0,c_1)\otimes\cdots\otimes\Hom_C(c_{n-1},c_n)
 \otimes m(c_n)
\right)
\\
&\quad\longrightarrow
\ob u\left(
 \colim_{[n]\in\Delta^{\op}}
 \colim_{c_0,\ldots,c_n\in\ob C}
 \iHom_{\PShV(C)}(m,\yoV_{c_0})
\otimes\Hom_C(c_0,c_1)\otimes\cdots\otimes\Hom_C(c_{n-1},c_n)
 \otimes m(c_n)
\right)
\\
&\quad\simeq
\ob\bigl(m^\vee(m)\bigr)
\longrightarrow\Map_{\PShV(C)}(m,m).
\end{aligned}
\]
Here the colimits and products in the first line are computed
in $\Spaces$, while the colimits and tensor products inside
parentheses are computed in $\vCat(\cV_0)$.
We use enriched Yoneda and the identification
$\ob\iHom_{\PShV(C)}(m,n)\simeq\Map_{\PShV(C)}(m,n)$.

Every component of the first line is represented in degree zero
at some $c\in\ob C$.
Thus the identity lift gives maps $s:m\to\yoV_c$ and
$r:\yoV_c\to m$ with $r\circ s\simeq\id_m$, exhibiting $m$
as a retract of a representable.
The converse follows from \cref{lem:atomicretracts}.
\end{proof}

\section{Cauchy-complete \texorpdfstring{$n$}{n}-categories}
\label{sec:highercauchy}

Recall from \cref{thm:vcatlax,thm:catlax} that the assignments $\cV \mapsto \vCat(\cV)$ and $\cV \mapsto \Cat(\cV)$  assemble into  lax symmetric monoidal functors $\vCat(-), \Cat(-): \Alg(\Pr) \to \Pr$ and univalization assembles into a lax symmetric monoidal transformation between these functors~\cite[Cors.~8.16 and~8.20]{marked}. Hence, for any $k\geq 0$, they induce a transformation of functors
\[
\vCat(-) \Rightarrow \Cat(-): \Alg_{\E_{k+1}}(\Pr) \to \Alg_{\E_k}(\Pr),
\]which we can compose with itself.

\begin{defin} For $ n \geq 0$ we obtain a lax symmetric monoidal natural transformation between lax symmetric monoidal functors \[\vnCat(-):= \vCat(\cdots (\vCat(-))) \xRightarrow{u \circ \cdots \circ u } \nCat(-):= \Cat(  \cdots \Cat(-)): \Alg_{\E_{n}}(\Pr) \to \Pr.\] For $\cV\in \Alg_{\E_{n}}(\Pr)$  we refer to $\vnCat(\cV)$ and $\nCat(\cV) \in \Pr$ as the categories of \emph{valent $\cV$-enriched $n$-categories} and \emph{$\cV$-enriched $n$-categories}, and to $u: \vnCat(\cV) \to \nCat(\cV)$, a morphism in $\Pr$,  as  \emph{full univalization}. 
\end{defin}
 Informally, a $\cV$-enriched $n$-category has  a space of objects, spaces of $1$-morphisms, \dots and between any pair of parallel $(n-1)$-morphisms an $n$-morphism object in $\cV$.  
This terminology is justified: it follows from \cite[Cor.~7.21]{rectification} that $\nCat(\Spaces)$ is equivalent to the category of $n$-categories as e.g. defined in terms of univalent $n$-fold Segal spaces. Similarly, $\vnCat(\Spaces)$ is equivalent to the category of \emph{flagged $n$-categories} in the sense of \cite[Def.~0.12]{flagged}, see~\cite[Cor.~III.4.37]{zettothesis}.

 To mirror this construction with Cauchy-complete categories, we rely on the following theorem of Ramzi: 
\begin{theorem}[\cite{ramzi2024dualizable}]\label{thm:CCatVpres} For any $\cV \in \Alg(\Pr)$, the category $\Cat_+(\cV)$ is presentable. The assignment $\cV \mapsto \Cat_+(\cV)$ assembles into a lax symmetric monoidal functor $\Cat_+(-): \Alg(\Pr) \to \Pr$ and Cauchy completion into a lax symmetric monoidal transformation of functors $\widehat{-}: \Cat(-) \Rightarrow \Cat_+(-): \Alg(\Pr) \to \Pr$. 
\end{theorem}
\begin{proof}
It follows from  \cref{cor:cauchyag} that $\CCatV \simeq \AgV$, which is presentable by a generalization of \cite[Cor. 3.15]{ramzi2024dualizable} from $\cV \in \CAlg(\Pr)$ to $\cV \in \Alg(\Pr)$, also see \cite[Thm.~III.4.7]{zettothesis}. Functoriality and symmetric monoidality follow from \cref{cor:basechangeadjoint}, \cref{prop:cauchytensor}, \cref{cor:CCatlax}, \cref{prop:CCatclosed}. 
\end{proof}
\begin{rem}
	In fact, one can show that if $\kappa$ is an uncountable regular cardinal such that $\cV \in \Alg(\Pr_\kappa)$, then $\CCatV \in \Prk$ as well~\cite[Thm.~III.4.7]{zettothesis}. 
\end{rem}

\begin{defin} For $n \geq 0$, we obtain lax symmetric monoidal functors  \[\nCCat(-):=\Cat_+(\Cat_+(\cdots \Cat_+(-))): \Alg_{\E_{n}}(\Pr) \to \Pr.\] For $\cV \in \Alg_{\E_{n}}(\Pr)$ we refer to  $\nCCat(\cV) \in \Pr$ as the category of \emph{fully Cauchy-complete $\cV$-enriched $n$-categories}. We refer to the lax symmetric monoidal transformation $\ICC{-}:= \widehat{-}\circ \cdots \circ \widehat{-}:  \nCat(-) \Rightarrow \nCat_+(-):\Alg_{\E_{n}}(\Pr) \to \Pr$ as \emph{full Cauchy completion}. 
\end{defin}

\begin{rem}\label{rem:fullvslocal}
The category of fully Cauchy-complete $\cV$-enriched $n$-categories differs from  $\Cat_+((n-1)\Cat(\cV))$; for  $n\geq 2$, \cref{prop:cauchycompleteCatV} implies that the latter is the category of $\cV$-enriched $n$-categories whose underlying category is idempotent complete. 
\end{rem} 

Lax symmetric monoidality of $\ICC{-}: \nCat(-) \Rightarrow \nCCat(-)$ implies that it defines, for any $\infty \geq k \geq 0$, a natural transformation between functors $\nCat(-) \Rightarrow  \nCCat(-): \Alg_{\E_{n+k}}(\Pr) \to \Alg_{\E_k}(\Pr)$. Hence,  for $\cV \in \Alg_{\E_{n+k}}(\Pr)$, the functor $\ICC{(-)}: \nCat(\cV) \to \nCCat(\cV)$ is a morphism in $\Alg_{\E_k}(\Pr)$, i.e. a $\E_k$-monoidal left adjoint. Consequently, for $k\geq 1$ we refer to the tensor product in $\nCCat(\cV)$ as the \emph{fully Cauchy-completed tensor product} and denote it by $C \ICC{\otimes} D$.

\begin{lemma} Both full univalization and full Cauchy completion $\vnCat(\cV) \to \nCat(\cV) \to \nCCat(\cV)$ are localizations, i.e.\ have fully faithful right adjoints. 
\end{lemma}
\begin{proof}
Both statements follow since $\Cat(-): \Alg(\Pr) \to \Pr$ preserves localizations. 
\end{proof}
Hence, it is a property for a $\cV$-enriched $n$-category to be fully Cauchy complete; all its hom-$1$-categories are Cauchy complete as $\cV$-enriched categories, its hom-$2$-categories are Cauchy complete as $\Cat_+(\cV)$-enriched categories and so on. 

\begin{obs}\label{obs:highercat} Lax symmetric monoidality of $ \nCat(-), \nCCat(-) : \Alg_{\E_n}(\Pr) \to \Pr$ implies that for $\cV \in \Alg_{\E_n}(\Pr)$, the category $\nCat(\cV)$ is in $\Pr_{\nCat(\Spaces)}$, i.e. in particular defines an $(n+1)$-category and $\nCCat(\cV) \in \Pr_{\nCCat(\Spaces)}$, i.e. in particular defines a homwise fully Cauchy-complete $(n+1)$-category. For $\cV \in \Alg_{\E_{n+k}}(\Pr)$ with $k\geq 1$, these categories are (bi)closed monoidal and hence self-enriched.
\end{obs}

\begin{cor}\label{cor:fullyccfunctor}
Let $n\geq 1$, $\cV\in\Alg_{\E_{n+1}}(\Pr)$,
$C\in\vnCat(\cV)$ and $D\in\nCCat(\cV)$.
Then the enriched functor $n$-category $\FunV(C,D)$
is univalent and fully Cauchy complete, and restriction
along $C\to\ICC{uC}$ induces an equivalence
\[
\FunV(\ICC{uC},D)
\xrightarrow{\;\sim\;}
\FunV(C,D).
\]
Here $\FunV$ denotes either the left or the right
internal hom in $\vnCat(\cV)$.
In particular, $\nCCat(\cV)$ is biclosed monoidal,
with internal Homs given by these enriched functor
$n$-categories.
\end{cor}
\begin{proof}
As in \cref{prop:enrichedfunctorccat}, this follows
immediately from the fact that
$\vnCat(\cV) \xrightarrow{u} \nCat(\cV)
\xrightarrow{\ICC{(-)}} \nCCat(\cV)$
are $\E_1$-monoidal localizations.
\end{proof}

\begin{lemma}\label{lem:ICCisff} If $C,D \in \nCat(\cV)$ and $F:C\to D$ is fully faithful, then so is $\ICC{F}: \ICC{C} \to \ICC{D}$. 
\end{lemma}
\begin{proof}
	First, the induced functor between the local Cauchy completions in $\vCat(\nmCCat(\cV))$ evidently still induces equivalences on hom-$\cV$-$(n-1)$-categories, and is thus fully faithful. Also, global Cauchy completion preserves full faithfulness by \cref{obs:cauchypresff}.
\end{proof}

\begin{warning}\label{warn:notsub}
For $n\geq 2$, the canonical functor from a $\cV$-enriched $n$-category $C$ to its full Cauchy completion $\ICC{C}$ need not be a sub-$n$-category inclusion. In fact, it need not even be conservative, since homwise Cauchy completion may create new isomorphisms. See \cref{warn:retractiso} for an example.
\end{warning}

\begin{notat} For $n\geq 0$, $\cV \in \Alg_{\E_{n}}(\Pr)$ and $A\in \Alg_{\E_n}(\cV)$ we write $\ICC{B}\! {}^n A \in \nCCat(\cV)$ for the  full Cauchy completion of the $n$-fold delooping $B^n A\in \vnCat(\cV)$ and refer to it as the \emph{$n$-fold completed delooping}. When emphasizing the enrichment, we write $\ICC{B}^{n,\cV}A$. 
\end{notat}
In particular, the unit of $\nCCat(\cV)$ is $\ICC{B} \!{}^n 1_{\cV}$.  

Iterating \cref{ex:LModACauchy},  for $\cV \in \Alg_{\E_{n+1}}(\Pr)$ and $A\in \Alg_{\E_{n+1}}(\cV)$, the forgetful functor \[\nCCat(\LMod_A(\cV)) \to \nCat(\LMod_A(\cV)) \to \nCat(\cV)\] factors through the full subcategory $\nCCat(\cV) \hookrightarrow \nCat(\cV)$. 
\begin{prop}\label{prop:completedmodules}
For $n\geq 0$, $\cV\in\Alg_{\E_{n+1}}(\Pr)$ and $A\in\Alg_{\E_{n+1}}(\cV)$,
the  forgetful functor  \[\nCCat(\LMod_A(\cV)) \to \nCCat(\cV)\] induces an equivalence
\[
\nCCat(\LMod_A(\cV))\simeq
\begin{cases}
\LMod_{\ICC{B}^n A}(\nCCat(\cV)) & \text{if $n$ is even},\\
\RMod_{\ICC{B}^n A}(\nCCat(\cV)) & \text{if $n$ is odd}.
\end{cases}
\]
\end{prop}
\begin{proof}
The case $n=0$ is tautological. Now iterate \cref{prop:vcatLMod},
alternating between the two equivalences.
\end{proof}
This induces a commuting diagram
	\[
	\begin{tikzcd}
		\nCat(\LMod_A(\cV)) \arrow[r] \arrow[d, "\ICC{(-)}"] & \nCat(\cV) \arrow[d, "\ICC{(-)}"] \\
		\nCCat(\LMod_A(\cV)) \arrow[r] & \nCCat(\cV)
	\end{tikzcd}
	\]
	and in particular
	\[
	\ICC{B}^{n,\cV} A \simeq \ICC{B}^{n,\LMod_A(\cV)} 1_{\LMod_A(\cV)},
	\]
	where we regard the right-hand side as a $\cV$-enriched $n$-category via the forgetful functor. Hence, we may always assume that $A= 1_{\cV}$ is the unit in $\cV$.

\begin{ex}
	By definition, the unit $\widehat{B}^1 1_\cV$ of $\CCat(\cV)$ agrees with
	\[
	\widehat{B}^1 1_{\cV}:=  \PShV(B 1_\cV)^{\mathrm{at}} \simeq \cV^{\mathrm{at}} \simeq \cV^{\mathrm{dbl}} \; ,
	\]
	the full subcategory of $\cV$ on the dualizable objects. Also see \cite[Lem.~3.22]{marked}.
\end{ex}
\begin{prop}
	\label{prop:Bhatnasdualizable}
	For any $n\geq 1$ and $\cV\in\CAlg(\Pr)$, recall that $\xCCat{(n-1)}(\cV)$ is in $\CAlg(\widehat{\nCat}(\cV))$ via its self-enrichment (\cref{obs:highercat}).  The symmetric monoidal functor $B^n1_{\cV} \to \xCCat{(n-1)}(\cV)$ induces an equivalence in $\CAlg(\nCat(\cV))$ 
	\[
	\ICC{B}^n 1_{\cV} \simeq \xCCat{(n-1)}(\cV)^{\mathrm{dbl}} \subseteq \xCCat{(n-1)}(\cV) \in \CAlg(\widehat{\nCat}(\cV))
	\]
	with the full subcategory on the ($1$-)dualizable objects. \end{prop}

\begin{proof}
For $n=1$, the functor $B1_{\cV} \to \cV$ induces an equivalence $\PShV(B1_{\cV}) = \LMod_{1_{\cV}}(\cV) = \cV$ in $\CAlg(\lCat(\cV))$. Restricting to symmetric monoidal $\cV$-enriched full subcategories therefore gives an equivalence 
\[ \widehat{B}^1 1_{\cV} = \PShV(B1_{\cV})^{\at} \simeq \cV^{\at} \simeq \cV^{\mathrm{dbl}}, 
\]
in $\CAlg(\Cat(\cV))$, see \cite[Lem.~3.22]{marked}. 
For general $n$, apply this to $\nmCCat(\cV)$ and use that its unit is $\ICC{B}^{n-1} 1_{\cV}$. 
\end{proof}

\begin{ex}\label{exm:separablealgebras}
Let $\Ab$ be the ordinary presentable symmetric monoidal category of abelian groups and  $R \in \CAlg(\Ab) $ be a commutative ring. Then, \[\widehat{B}^{\Ab}R \overset{\ref{prop:completedmodules}}{=} \widehat{B}^{\Mod_R(\Ab)} 1_{\Mod_R(\Ab)} \overset{\ref{prop:Bhatnasdualizable}}{\simeq}  (\Mod_R(\Ab))^{\mathrm{dbl}} \simeq \Mod_R^{\mathrm{fgp}}\] is the category of finitely generated projective $R$-modules. It follows from \cref{rem:truncatedcmon,ex:LModACauchy} that \[\ICC{B}^{2, \Ab} R \overset{\ref{prop:Bhatnasdualizable}}{=} \Cat_+(\Mod_R(\Ab))^{\mathrm{dbl}} \] is the category of dualizable objects in the $(2,2)$-category of $R$-linear additive and idempotent-complete categories, and hence by \cite{tillmann, coolappendix}  equivalent to  the Morita $(2,2)$-category $\mathrm{Mor}^{\mathrm{sep}}(R)$ of separable\footnote{An $R$-algebra $A$ is separable if the multiplication $A \otimes_R A \to A$ splits as an $A$-$A$ bimodule map. Over a perfect field $R=k$, separability is equivalent to semisimplicity~\cite[\S2.5.1]{dsps}.} $R$-algebras, whose underlying $R$-module is finitely generated projective, and bimodules whose underlying $R$-module is finitely generated projective. 

On the other hand, if we only  complete  with respect to spaces-enrichment, we still obtain\footnote{Applying \cref{prop:contrachangeunicc}(2) to $\Cat_+\to\Cat_+(\Mod_R(\Ab))$ gives a fully faithful comparison $\ICC{B}^{\Spaces}\Mod_R^{\mathrm{fgp}}\longrightarrow\ICC{B}^{2,\Ab}R\simeq\mathrm{Mor}^{\mathrm{sep}}(R)$. It is essentially surjective by \cref{prop:closedretract} since every $A$ is a $2$-retract of $R$ via the regular bimodules, as multiplication $A\otimes_R A\to A$ splits as an $A$-$A$-bimodule map. See also~\cite[Thm.~3.3.3]{gaiotto}.}  \[\ICC{B}^{\Spaces} \Mod^{\mathrm{fgp}}_R = \Mod_{\Mod^{\mathrm{fgp}}_R}(\Cat_+) ^{\mathrm{dbl}}  \simeq \mathrm{Mor}^{\mathrm{sep}}(R).\]

In \cite{higherfusion}, we will prove that $\ICC{B}^{n+2, \Ab} R = \ICC{B}^{n+1, \Spaces} \Mod^{\mathrm{fgp}}_R$ is equivalent to a Morita category of separable multifusion $n$-categories over $R$.

\end{ex}

\begin{rem}
	Let $\cV \in \CAlg(\Pr)$. Since $B ({\ICC{B}}^{n-1} 1_\cV) \subseteq {\ICC{B}}^n 1_\cV$ is a full subcategory, we can calculate
	\[
	\Endo_{{\ICC{B}}^n 1_\cV}(1) \simeq \Endo_{B ({\ICC{B}}^{n-1} 1_\cV)}(1) \simeq {\ICC{B}}^{n-1} 1_\cV \; .
	\]
	So ${\ICC{B}}^\infty 1_\cV := \{{\ICC{B}}^n 1_\cV\}_{n \in \N}$ is a sequence of pointed $\cV$-enriched $n$-categories each of which is identified with the endomorphism object of the next, i.e.\ a \emph{$\cV$-enriched categorical spectrum} in the sense of \cite{stefanich}, \cite{narukismash} or \cite{heinespectra}. In fact the full subcategory inclusion on degreewise fully Cauchy-complete categorical spectra admits a left adjoint (given by degreewise full Cauchy completion), and applying this left adjoint to the \emph{infinite delooping spectrum} $B^{\infty} 1_\cV := \{B^n 1_\cV\}$ yields ${\ICC{B}}^\infty 1_\cV$.
\end{rem}

\section{Higher retracts and higher idempotents }
\label{sec:nretracts}
In this section, we characterize the full subcategory $\nCCat(\Spaces) \subseteq \nCat(\Spaces)$ on the fully Cauchy-complete $n$-categories. For $n=1$, it follows from \cref{prop:basic-examples}\ref{item:basic-spaces} (also see \cref{ex:cartesianatomic}) that $\CCat(\Spaces) \subseteq \Cat(\Spaces) \simeq \Cat$ consists of the \emph{idempotent-complete} categories --- those for which any functor $\Idem \to \rC$ from the walking idempotent can be extended to a map $\Retr \to \rC$ from the walking section--retraction datum. By \cite[\HTTthm{Prop.}{4.4.5.12}, \HTTthm{Rem.}{4.4.5.13} and \HTTthm{Cor.}{4.4.5.16}]{HTT} such a lift is always unique, and satisfies the universal property of both a left and a right Kan extension along the full inclusion $\Idem \subseteq \Retr$. We will subsequently generalize these statements to the $n$-categorical case.%

\subsection{\texorpdfstring{$n$}{n}-categorical foundations}
We begin with recalling a few foundational definitions and notations surrounding $n$-categories.

\begin{notat}
	Denote the category of (univalent) $\Spaces$-enriched $n$-categories by \[\nCat := \Cat(\Cat(\dots \Cat(\Spaces) \dots)) \; .\] 
	By \cite[Cor.~7.21]{rectification} this is equivalent to the category of complete $n$-fold Segal spaces. \end{notat}


\begin{constr}
	\label{constr:adjointtriplencatuniv}
	The full inclusion $\Spaces \hookrightarrow \Cat$ admits a left adjoint $\lambda_0$ sending a category $\rC$ to its localization $|\rC|$ at all morphisms, and a right adjoint $\iota_{0}$ sending $\rC$ to its maximal subgroupoid. All of these functors are symmetric monoidal with respect to the Cartesian product. Iteratively applying $\Cat(-): \CAlg(\Pr) \to \CAlg(\Pr)$, they induce adjoint triples 
	\begin{center}
		\begin{tikzcd}
			\nCat:= \Cat(\nminusCat) \arrow[rr, hook] & & \Cat(\nCat)=:\nplusCat \arrow[ll, "\iota_{n}:= (\iota_{n-1})_!", shift left=4] \arrow[ll, " \lambda_{n}:= u(\lambda_{n-1})_!"' , shift right=4]
		\end{tikzcd}
	\end{center}and these compose to give adjunctions between univalent $n$- and $m$-categories for all $n < m$. We refer to $\lambda_n C$ as the \emph{$n$-localization} of $C$.	The equivalence $(-)^{\op} : \CatV \to \Cat(\cV^{\mathrm{rev}})$ taking opposite enriched categories  induces equivalences $(-)^{m\text{-op}} : \nCat \to \nCat$  for all $1\leq m \leq n$ taking opposites on the level of $m$-morphisms. 
	\end{constr}

	\newcommand\StrCat{\mathrm{StrCat}}
	\begin{notat} \label{notat:adj} Let $\Adj$ denote the gaunt strict $2$-category\footnote{\label{footn:gaunt}A \emph{strict $0$-category} is a set, $0\StrCat:=\Set$, a \emph{strict $n$-category} is a category strictly enriched (i.e. in the ordinary $(1,1)$-categorical sense)  in strict $(n-1)$-categories, i.e. $n\StrCat \subseteq \vCat((n-1)\StrCat)$ is the full subcategory on those valent $(n-1)\StrCat$-enriched categories whose space of objects is a set. Equivalently, a strict $n$-category is a $0$-truncated object of $\vnCat:= \vCat(\ldots \vCat(\Spaces))$. A \emph{gaunt strict $n$-category} is a strict $n$-category which is univalent~\cite[Def.~3.1 and Lem.~10.2]{BSP}. Equivalently, a gaunt strict $n$-category is a $0$-truncated object of $\nCat$.} on a walking adjunction: it has a pair of objects $x,y$, and $1$- and $2$-morphisms are generated by $1$-morphisms $l: x \to y$, $r: y \to x$ and $2$-morphisms $\eta: \id_{x} \to r \circ l$, $\epsilon : l \circ r \to \id_{y}$ (called \emph{unit} and \emph{counit}) such that the compositions
	\begin{align*}
		&r \to r \circ l \circ r \to r \\
		&l \to l \circ r \circ l \to l
	\end{align*}
	are identities. It follows from  \cite{riehlverity} that $\Adj$ has the correct universal property even in the context of $(\infty,2)$-categories: The functor $i_l: \bD^1\to \Adj$ picking out the generating $1$-morphism $l$ is an epimorphism in $\2Cat$ and restricting along it 
	\[\Map(\Adj, C) \to \Map([1], C)
	\]
	identifies, for each $C\in \2Cat$ the left hand side as the full subspace of $\Map([1], C)$ on the left adjoint $1$-morphisms, and similarly for $i_r: \bD^1 \to \Adj$. 
	
	For any $k \geq 1$ we say that a  $k$-morphism $\alpha: f \to g$, represented by  $\bD^k \to C$ in an $n$-category $C \in \nCat$ is a \emph{left (right) adjoint} if $\bD^k = \Sigma^{k-1} \bD^1 \to C$ factors through the epimorphism $\Sigma^{k-1}\bD^1 \to \Sigma^{k-1} \Adj$, equivalently if it is a left (right) adjoint as a $1$-morphism in the corresponding iterated hom-category. Note that for $k\geq n$, a $k$-morphism is a left adjoint if and only if it is invertible. 
	\end{notat}

	\begin{rem}

	Note that while the middle and bottom functors in \cref{constr:adjointtriplencatuniv} are computed homwise, the homwise localization functor $(\lambda_{n-1})_!$ does not preserve univalent categories, and hence $\lambda_n = u (\lambda_{n-1})_!$. For example, $\lambda_1 \Adj$ is contractible while its image under $(\lambda_0)_!: \vCat(\Cat) \to \vCat$ is the walking isomorphism valent category. 
	
\end{rem}

\begin{notat} For the remainder of this section, we will omit explicit reference to the $\Spaces$-enrichment and write $\nCat_+  := \nCat_+(\Spaces)$ and refer to these as \emph{fully Cauchy-complete $n$-categories}. 
\end{notat}

\begin{lemma}\label{lem:underlyingCC}
For $0\leq n \leq m$, the underlying $n$-category of a fully Cauchy-complete $m$-category is a fully Cauchy-complete $n$-category. Thus, the underlying $n$-category functor $\iota_n: m\Cat \to n\Cat$ restricts to a functor $\iota_n: m\Cat_+ \to n\Cat_+$ between  full subcategories. 
\end{lemma}
\begin{proof}It suffices to prove the case $m=n+1$.  Iteratively applying $\Cat_+(-):\CAlg(\Pr)\to\CAlg(\Pr)$ to the inclusion $\Spaces\hookrightarrow\Cat_+$ yields symmetric monoidal left adjoints $\nCat_+\to\nplusCat_+$. By \cref{cor:basechangeadjoint}, their right adjoints are computed by right adjoint change of enrichment and hence agree with the restrictions of the underlying $n$-category functors $\iota_n$ of \cref{constr:adjointtriplencatuniv}.
\end{proof}

\subsection{Higher retracts}

In this section, we define  higher retracts and establish their basic properties. They were originally introduced in \cite{gaiotto} under the name \emph{condensations}, and are closely related to \emph{orbifold data} in the sense of \cite{orbifOld}, \cite{orbifold1}, \cite{orbifold2}.

\begin{defin}\label{def:retrn}
We inductively define an $n$-category $\Retr_n$ equipped with two objects $0,1 \in \Retr_n$, called the \emph{walking $n$-section--retraction datum exhibiting $0$ as an $n$-retract of $1$}:
For $n=0$, set $\Retr_0 := \bD^0$ so $0 = 1$. For $n>0$, define
\begin{equation}\label{eq:Retn}
\Retr_n:=
\colim\left(\{0<1<2\} \leftarrow \{0<2\} = \Sigma \bD^0
\stackrel{\Sigma 1}{\to} \Sigma \Retr_{n-1}
\stackrel{\Sigma 0}{\leftarrow}\bD^1 \rightarrow \bD^0 \right)
\end{equation}
with $0,1 \in \Retr_n$ defined as the objects of that name in $[2] = \{0<1<2\}$. 

For $k,n\geq 0$, an \emph{$n$-section--retraction datum exhibiting an object $x$ as an $n$-retract of an object $y$ in a $k$-category $C$} is a functor $\Retr_n \to C$ sending $0$ and $1\in \Retr_n$ to $x$ and $y$, respectively.  
\end{defin}
Unpacked,  a $0$-section--retraction datum is an isomorphism and for $n>0$, an $n$-section--retraction datum in a $k$-category $C$ is a morphism $r:y \to x$ (called the $n$-retraction) and a morphism $s:x\to y$ (called the $n$-section) together with an $(n-1)$-section--retraction datum exhibiting $\id_x$ as an $(n-1)$-retract of $r\circ s$  inside the $(k-1)$-category  $\Endo_C(x)$. If $k=0$, i.e.\ $C$ is a space, $\Endo_C(x):= \Omega_x C$.
Hence, an $n$-section--retraction datum consists of $1$-morphisms $r_1: y \to x, s_1: x \to y$, together with a pair of $2$-morphisms $r_2: r_1 s_1 \to \id_x, s_2 : \id_x \to r_1 s_1$, a pair of $3$-morphisms and so on, and finally an isomorphism $r_n \circ s_n \to \id_{\dots_{\id_x}}$.

Note that $\Retr_1 = [2] \sqcup_{\bD^1} \bD^0$ agrees with the $1$-categorical walking section--retraction pair \kerodon{03Z4}.
\begin{ex} \label{exm:trivialretr}An $(n+1)$-retract in the $n$-fold delooping $B^n C$ of an $E_n$-monoidal category $C$ is a pair of objects $c,d \in C$ together with the data exhibiting $1_C$ as a retract of $c\otimes d$. In particular, any object $c\in C$ with $1_C$ as a retract induces an $(n+1)$-retract in $B^n C$ (with $d=1_C$). 
\end{ex}

\newcommand\Fn{{\mathrm{Free}_{E_n}(*)}}
\begin{warning}
Recall from \kerodon{03Z6} that $\Retr_1$ is  (the nerve of) a gaunt strict $1$-category (see \cref{footn:gaunt}). This is not the case for higher $n$: We now show that $\Retr_3$ is not gaunt and that for each $n\geq 4$, $\Retr_n$ is a genuine $(\infty,n)$-category which is not $k$-truncated for any $k$. 
Let $\Fn$ be the free $E_n$-monoidal category on a point; its underlying category is the groupoid $\sqcup_{k\geq 0} \mathrm{Conf}_k(\mathbb{R}^n)/\Sigma_k$ and we let $g\in \Fn $ denote the generating object. Let $\cA:= \Fun(\Fn^{\op}, \cS_*)$ with $E_n$-monoidal structure induced by Day convolution from the $E_n$-monoidal structure on $\Fn$ and the smash product on $\cS_*$. (In other words, as a category, $\cA$ is the free category with small colimits and zero object on $\Fn$.) By the enriched Yoneda lemma, the $E_n$-monoidal functor  $\yo_+: \Fn \to \Fun(\Fn^{\op}, \cS_*), f \mapsto \Map(-, f)_+$ induces an isomorphism $\Map_{\Fn}(-,-)_+  \to \Map_{\cA}(\yo_+(-), \yo_+(-))$. 
The maps \[1\to (1 \sqcup \yo_+(g))=:z\xrightarrow{(\id_1,0)} 1\] define a $1$-retract in $\cA$, where the latter map uses the zero morphism,  and hence by Example~\ref{exm:trivialretr} induce an $(n+1)$-retract in the $n$-fold delooping $ \Retr_{n+1} \to B^n \cA$. Taking $n$-fold endomorphisms of the object $0\in \Retr_{n+1}$ yields an $E_n$-monoidal functor 
$\vec{\Omega}^n_0 \Retr_{n+1} \to \cA$  sending $r_n s_n \in \vec{\Omega}^n_0\Retr_{n+1}$ to $z$. By definition, $z$ has $\yo_+(g)$ as a retract. Using that $\Fun^{E_n\mathrm{-}\otimes}(\Fn, \cA) \simeq \cA$, it thus follows that $\yo_+: \Fn \to \cA$, i.e.\ the  unique $E_n$-monoidal functor $\Fn \to \cA$ sending the generator to $\yo_+(g)$ is a retract of an $E_n$-monoidal functor which factors through $\vec{\Omega}^n_0 \Retr_{n+1}$. It follows that the induced map on mapping spaces \[ \Omega(\mathrm{Conf}_k(\mathbb{R}^n)/\Sigma_k) \simeq \End_{\Fn}(g^{\otimes k}) \to \End_{\cA}(\yo_+(g^{\otimes k})) \simeq \Omega(\mathrm{Conf}_k(\mathbb{R}^n)/\Sigma_k)_+\] 
factors through the mapping space $\End_{\vec{\Omega}^n_0 \Retr_{n+1}}( (r_n s_n)^{\circ k})$ and thus that the latter retracts to $\Omega(\mathrm{Conf}_k(\mathbb{R}^n)/\Sigma_k)$. In particular, $\mathrm{Aut}_{\vec{\Omega}^n_0 \Retr_{n+1}}(r_ns_nr_ns_n)$ has  $\Omega( \mathbb{R} \mathbb{P}^{n-1})$ as a retract and hence is non-trivial for $n=2$ and has homotopy in arbitrarily high degree  for $n\geq 3$.  
\end{warning}

\begin{constr}\label{cons:localizeretract}
For $n \geq 1$, we inductively define functors $l_{n}:\Retr_n \to \Retr_{n-1}$, preserving the objects $0$ and $1$, exhibiting an $(n-1)$-section--retraction datum as degenerate $n$-section--retraction datum: For $n=1$, there is a unique such map, for $n>1$, use $\Sigma l_{n-1}$ in the colimit presentation~\eqref{eq:Retn}. 
\end{constr}

\begin{lemma}\label{lem:localizeRetr}
For $n\geq 1$, the functors $\Retr_n \to \Retr_{n-1}$ from Construction~\ref{cons:localizeretract} exhibit $\Retr_{n-1}$ as the $(n-1)$-localization of $\Retr_n$. 
In particular, for all $n \leq m$, the composite $\Retr_m \to \Retr_n$ exhibits the latter as the $n$-localization of the former. 
\end{lemma}
\begin{proof}
Immediate by inducting over $n$ applying $\lambda_{n-1}$ to~\eqref{eq:Retn} and using that it  preserves colimits and that $\lambda_n \Sigma \simeq \Sigma \lambda_{n-1}$.
\end{proof}

\begin{obs}\label{obs:retractdimension}
It follows from Lemma~\ref{lem:localizeRetr} that for $n\geq k$, an $n$-section--retraction datum in a $k$-category $D$ is equivalent to a $k$-section--retraction datum.  For $n\leq k$, an $n$-section--retraction datum is equivalent to an $n$-section--retraction datum in the underlying $n$-category $\iota_n D$. Hence, in the following we mostly restrict attention to $n$-section--retractions in $n$-categories.
\end{obs}

\newcommand\LaxRetr{\mathrm{LaxRetr}}
\begin{rem}\label{rem:laxretract}
One can define a `lax' version $\LaxRetr_n$ of $\Retr_n$ by repeating the induction from Definition~\ref{def:retrn} with a different starting point: 
Set $\LaxRetr_0:=\{1\to 0\}$ and for $n\geq1$ set
\[
\LaxRetr_n:=
\colim\left(\{0<1<2\} \leftarrow \{0<2\} = \Sigma \bD^0
\stackrel{\Sigma 1}{\to} \Sigma \LaxRetr_{n-1}
\stackrel{\Sigma 0}{\leftarrow}\bD^1 \rightarrow \bD^0 \right)
\]
Hence,  $\LaxRetr_n$ corepresents a pair of $1$-morphisms $r_1: y \to x, s_1: x \to y$, together with a pair of $2$-morphisms $r_2: r_1 s_1 \to \id_x, s_2 : \id_x \to r_1 s_1$, a pair of $3$-morphisms and so on, and finally a single $(n+1)$-morphism   $r_n \circ s_n \to \id_{\dots_{\id_x}}$ (which is not necessarily invertible).	A variant of Lemma~\ref{lem:localizeRetr} then shows that for all $m\geq n$
\begin{equation}\label{eq:laxretr}
\Retr_n = \lambda_n \LaxRetr_m.
\end{equation}
In fact, working in the category $\infty\Cat$ of  $(\infty, \infty)$-categories\footnote{Here, defined as  the limit $\inftyCat:= \lim(  \ldots \to (n+1)\Cat \stackrel{\iota_n}{\to} n\Cat \to \ldots)$ in $\widehat{\Cat}$ over the maximal sub-$n$-category functors.}, we may define $\Retr_{\infty}$ as the filtered colimit over the canonical maps $ \LaxRetr_0 \to \LaxRetr_1 \to \LaxRetr_2\to \ldots $  in $\inftyCat$. This category therefore corepresents $\infty$-section--retraction data i.e.\ a pair of $1$-morphisms $r_1: y \to x, s_1: x \to y$, together with a pair of $2$-morphisms $r_2: r_1 s_1 \to \id_x, s_2 : \id_x \to r_1 s_1$, a pair of $3$-morphisms and so on, ad infinitum. It then follows from~\eqref{eq:laxretr} that 
\[\Retr_n = \lambda_n \Retr_{\infty}.
\]
In other words, $n$-section--retraction data in an $n$-category $C$ may always be understood as $\infty$-section--retraction data in $C$. 
\end{rem}

Finally, we give a few immediate consequences: 

\begin{obs}\label{obs:retractionproperties}
Let $n,k \geq 1$.
\begin{enumerate}
    \item Functors between $n$-categories preserve
    $k$-section--retraction data.

    \item\label{obs:retractioncomp}
    The composite of $k$-retractions (i.e.\ $1$-morphisms
    which extend to $k$-section--retraction data) in an
    $n$-category is again a $k$-retraction. Similarly, the
    composite of $k$-sections is again a $k$-section.

    \item\label{obs:retractionopp}
    For any $1 \leq m \leq n$, there is an equivalence
    $(\Retr_n)^{m\text{-op}} \simeq \Retr_n$ switching the
    roles of the generating $m$-morphisms $r_m$ and $s_m$.
    For instance, a $k$-retraction $r: x \to y$ in an
    $n$-category $C$ is equivalently a $k$-section
    $r^{\op}: y \to x$ in $C^{1\text{-op}}$.
    Note that $y$ is still a $k$-retract of $x$ in
    $C^{m\text{-op}}$, their roles are not switched.
\end{enumerate}
\end{obs}

\begin{lemma}\label{lem:nretractlocally}
Let $n,k\geq 1$, let $C,D$ be $n$-categories and let $F:C\to D$ be a $k$-retract of $G:C\to D$ in $\Fun_{\nCat}(C,D)$ with $k$-section $s:F \to G$ and $k$-retraction $r:G\to F$. Then, for any $c,c'\in C$, the $(n-1)$-functor
\[
F_{\Hom}\colon\Hom_C(c,c') \longrightarrow \Hom_D(Fc,Fc')
\]
induced by $F$ is a $(k-1)$-retract in
$
\Fun_{\nminusCat}(\Hom_C(c,c'),\Hom_D(Fc,Fc'))
$
of the functor \[f\mapsto  r_{c'} s_{c'} F(f) \simeq r_{c'}G(f)s_c.\]

In particular, if $C$ is a $(k+1)$-retract of $D$ in $\nCat$ with $(k+1)$-section $s$, then $\Hom_C(c,c')$ is a $k$-retract in $\nminusCat$ of $\Hom_D(sc,sc')$.
\end{lemma}
\begin{proof}
By definition, $\id_F$ is a $(k-1)$-retract of $rs$ in $\Endo_{\Fun_{\nCat}(C,D)}(F)$. Applying the composite
\begin{align*}
\Endo_{\Fun_{\nCat}(C,D)}(F)
&\xrightarrow{\mathrm{ev}_{c'}} \Endo_D(Fc')
\xrightarrow{\alpha\mapsto\alpha\circ -} \Endo_{\nminusCat}(\Hom_D(Fc,Fc')) \\
&\xrightarrow{-\circ F_{\Hom}} \Fun_{\nminusCat}(\Hom_C(c,c'),\Hom_D(Fc,Fc')),
\end{align*}
 exhibits $F_{\Hom}$ as a $(k-1)$-retract of the functor
$
f\longmapsto r_{c'}s_{c'}F(f) \simeq r_{c'}G(f)s_c,
$
where the isomorphism follows from naturality of $s$. For the second claim, let $r:D\to C$ be the corresponding $(k+1)$-retraction with $k$-section $\sigma:\id_C\to rs$  and $k$-retraction $\rho:rs\to\id_C$. Apply the first claim to the $k$-retract  $\rho\colon rs\to \id_C$ in $\Fun(C,C)$. For any $c,c'\in C$, this exhibits the identity on $\Hom_C(c,c')$ as a $(k-1)$-retract of the composite
\[
\Hom_C(c,c') \xrightarrow{s_{\Hom}} \Hom_D(sc,sc')
\xrightarrow{g\mapsto \rho_{c'}\circ r(g)\circ \sigma_c} \Hom_C(c,c').
\]
Hence, these functors define a $k$-section--retraction datum. 
\end{proof}

\begin{cor}\label{cor:retractinvertstop}
Let $n\geq 1$, $k\geq 0$ and let $C,D$ be $n$-categories. Suppose that $F$ is a $k$-retract of $G$ in $\Fun_{\nCat}(C,D)$. Then, for any $n$-morphism $\alpha$ in $C$, if $G(\alpha)$ is invertible, so is $F(\alpha)$. Thus, if $F$ is conservative on $n$-morphisms, then so is $G$.
\end{cor}
\begin{proof}
By \cref{obs:retractdimension} and precomposing with $\Retr_n\to\Retr_k$ from \cref{cons:localizeretract} for $k<n$, we  may assume $k=n$.
For $n=1$, evaluating at $\alpha$ exhibits $F(\alpha)$ as an ordinary retract of $G(\alpha)$ in $\Arr(D)$, hence $F(\alpha)$ is invertible.

For $n>1$, let $s$ and $r$ be the $n$-section and $n$-retraction and regard $\alpha$ as an $(n-1)$-morphism in $\Hom_C(c,c')$. By \cref{lem:nretractlocally}, the functor
\[
F_{\Hom}\colon\Hom_C(c,c')\longrightarrow\Hom_D(Fc,Fc')
\]
is an $(n-1)$-retract of the functor $f\mapsto r_{c'}G(f)s_c$. Since $r_{c'}G(\alpha)s_c$ is invertible, so is $F(\alpha)$ by the induction hypothesis.
\end{proof}

Ordinary retracts of isomorphisms are isomorphisms. For higher retracts this can fail, but the statement continues to hold under a local Cauchy completeness assumption.

\begin{prop}[Retracts of isomorphisms and adjoints]\label{prop:retractisosandadjoints}
Let $n\geq 0$ and $A \in \Cat(\nCat_+)$, i.e.\ an $(n+1)$-category all of whose hom-$n$-categories are fully Cauchy complete.
\begin{enumerate}[(1)]
	\item An $(n+1)$-retract in $\Arr(A)$ of an iso-$1$-morphism in $A$ is an iso-$1$-morphism.
	\item For $n\geq 1$, an $(n+1)$-retract in $\Arr(A)$ of a left (resp.\ right) adjoint $1$-morphism in $A$ is a left (resp.\ right) adjoint $1$-morphism.
\end{enumerate}
\end{prop}
\begin{proof}
We proceed by induction on $n$, the case $n=0$ being the statement that ordinary retracts of isomorphisms are isomorphisms. Let $n\geq 1$ and let $f:c\to d$ be an $(n+1)$-retract of $g:c'\to d'$ in $\Arr(A)$.

We first prove the left adjoint statement, the right adjoint statement following by passing to $A^{1\mathrm{-op}}$. Suppose that $g$ admits a right adjoint. Let $A':=\PSh_{\nminusCat_+,!}A \in \Cat(\Pr_{\nminusCat_+})$ denote the homwise presheaf category. We will first show that $f$ has a right adjoint in $A'$.
By \cref{obs:PrVclosed,thm:closedbicatiL}, we must show that for an arbitrary $1$-morphism $h:x\to y$ in $A'$ the commutative diagram
	\begin{equation}\label{eq:retractfsquare}
	\begin{tikzcd}
		\Hom_{A'}(y,c) \ar[d, "- \circ h"] \ar[r, "f \circ -"] & \Hom_{A'}(y,d) \ar[d, "- \circ h"] \\
		\Hom_{A'}(x,c) \ar[r, "f \circ -"] & \Hom_{A'}(x,d)
	\end{tikzcd}
	\end{equation}
is horizontally right adjointable. By \cref{lem:presheafenriched}, the functors
	\[
	\Hom_{A'}(z,-)|_A = \PSh_{\nminusCat_+}\Hom_A(z,-)\colon A \to \Pr_{\nminusCat_+}
	\]
for $z=x,y$ are $(n+1)$-functors, and precomposition with $h$ defines a natural transformation between them. Hence, this diagram is an $(n+1)$-retract in $\Fun([1]\times[1],\Pr_{\nminusCat_+})$ of the diagram
	\begin{equation}\label{eq:retractgsquare}
	\begin{tikzcd}
		\Hom_{A'}(y,c') \ar[d, "- \circ h"] \ar[r, "g \circ -"] & \Hom_{A'}(y,d') \ar[d, "- \circ h"] \\
		\Hom_{A'}(x,c') \ar[r, "g \circ -"] & \Hom_{A'}(x,d')
	\end{tikzcd}
	\end{equation}
which is horizontally right adjointable. Since the horizontal morphisms are internal left adjoints, we deduce from \cref{cor:retractsofmates,obs:retractsofmatesfinite} that the Beck--Chevalley map of the square~\eqref{eq:retractfsquare} is an $n$-retract in
	\[
	\Arr\left(\Fun^{\rL}_{\nminusCat_+}(\Hom_{A'}(y,d),\Hom_{A'}(x,c))\right)
	\]
of a whiskering of the invertible Beck--Chevalley map of the square~\eqref{eq:retractgsquare}. Since the category of $\nminusCat_+$-linear functors above lies in $\Pr_{\nminusCat_+}$ and hence in $\widehat{\Cat}(\nminusCat_+)$, we conclude by induction that the Beck--Chevalley map of the square~\eqref{eq:retractfsquare} is also invertible. Here we may restrict to the full subcategory on the sources and targets of the two maps.
Hence, $f$ admits a right adjoint $f^\rR$ in $A'$. But by \cref{lem:adjointatomic}, $f^\rR \in \Hom_{A'}(d,c) = \PSh_{\nminusCat_+}(\Hom_A(d,c))$ is atomic and is therefore in $\Hom_A(d,c)$ since that category is by assumption in $\nCat_+ = \Cat_+(\nminusCat_+)$.

Now suppose that $g$ is an isomorphism. By what we have just proved, $f$ admits a right adjoint $f^\rR$ in $A$. The commutative squares
	\[
	\begin{tikzcd}
		c \ar[r, Rightarrow, no head] \ar[d, Rightarrow, no head] & c \ar[d, "f"] \\
		c \ar[r, "f"] & d
	\end{tikzcd}
	\qquad\qquad
	\begin{tikzcd}
		c \ar[d, "f"] \ar[r, "f"] & d \ar[d, Rightarrow, no head] \\
		d \ar[r, Rightarrow, no head] & d
	\end{tikzcd}
	\]
in $\Fun([1]\times[1],A)$ are $(n+1)$-retracts of the corresponding squares involving $g$. Since the vertical morphisms in these squares admit right adjoints, we deduce from \cref{cor:retractsofmates,obs:retractsofmatesfinite} that the Beck--Chevalley maps of these squares, $\id_c \to f^\rR f$ (the unit of $f\dashv f^\rR$) and $f f^\rR \to \id_d$ (the counit of $f\dashv f^\rR$), are $n$-retracts in $\Arr(\Hom_A(c,c))$ and $\Arr(\Hom_A(d,d))$, respectively, of whiskerings of the unit and counit of $g\dashv g^\rR$. But since the latter are isomorphisms, it follows by induction that the unit and counit of $f\dashv f^\rR$ are isomorphisms and hence that $f$ is an isomorphism.
\end{proof}

\begin{warning}\label{warn:retractiso} \cref{prop:retractisosandadjoints}(1) fails without requiring some degree of local Cauchy completeness: Here is an example of a $2$-retract in $\Arr(\Cat)$ of an isomorphism which is not an isomorphism. Let $C$ be a $1$-category with a functor $F\in \End(C)$ which has $\id_C$ as a $1$-retract but which is not surjective and let $\Im F \subseteq C$ denote its full image. (An example is $C=\cS$ with $F=-\times X$ for any space $X$ which is neither $\emptyset$ nor $*$. In fact, in this case $\Im F$ and $C$ are not even abstractly equivalent as categories: the former has no terminal object.) Then, in the following diagram, \[
\begin{tikzcd}
\Im F \arrow[d, hook] \arrow[r, hook] &C \arrow[d, "\id_C"] \arrow[r, "F"] & \Im F \arrow[d, hook] \\ C \arrow[r, equal] & C \arrow[r, "F"]& C
\end{tikzcd},
\]
the top row exhibits $\Im F$ as a $2$-retract of $C$, the bottom row exhibits $C$ as a $2$-retract of $C$ and the vertical morphisms exhibit the non-invertible $\Im F \hookrightarrow C$ as a $2$-retract in $\Arr(\Cat)$ of the equivalence $\id_C$. 

On the other hand,  \cref{prop:retractisosandadjoints}(1) implies that $\Im F \to C$ becomes invertible in the homwise Cauchy completion (i.e.\ homwise idempotent completion by \cref{prop:basic-examples}\ref{item:basic-spaces}) of $\Cat$, showing that the functor from $\Cat$ to its homwise Cauchy completion is not a subcategory inclusion, see \cref{warn:notsub}.
\end{warning}

\begin{cor}\label{cor:retractconservative} Let $n\geq 1$ and $A \in \Cat(\nminusCat_+)$. Then, evaluating at the `larger object' $1\in \Retr_n$ defines a conservative functor $\Fun(\Retr_{n}, A) \to A$.
\end{cor}
\begin{proof} Under $\Fun([1], \Fun(\Retr_n, A)) = \Fun(\Retr_n, \Fun([1], A))$, morphisms that are sent to isomorphisms by  $\Fun(\Retr_n, A) \to A$ become $n$-retracts of isomorphisms in $\Arr(A)$. Hence, the statement is equivalent to \cref{prop:retractisosandadjoints}(1).
\end{proof}

\subsection{Higher Cauchy completeness via higher idempotent completeness}
In this section we characterize fully Cauchy-complete $\Spaces$-enriched $n$-categories, i.e.\ the full subcategory $\nCat_+(\Spaces) \subseteq \nCat$ in terms of higher idempotent completeness.

Recall from \cref{prop:CauchyCatretracts,ex:cartesianatomic} that the
atomic objects of a space-valued presheaf category are precisely the
retracts of representables. We now establish a higher-categorical
analogue of this characterization.

\begin{cor}\label{cor:retractofatoms} For $n\geq 0$ and $\cM \in  \Pr_{\nCat_+}$, $(n+1)$-retracts of $\nCat_+$-atomic objects in $\cM$ are atomic. 
\end{cor}
\begin{proof}
Let $m\in\cM$ be an $(n+1)$-retract of an atomic object $x\in\cM$.
By \cref{notat:norm}, the norm
$\mathrm{Nm}_{m,-}:m^\vee(-)\to\iHom_{\cM}(m,-)$
is adjoint to an $\nCat_+$-linear natural transformation,
hence is $\nCat_+$-enriched
\cite[Cor.~4.19]{ben2024naturality} and defines an
$(n+1)$-functor
\[
\mathrm{Nm}_{m,-}:\cM\longrightarrow\Arr(\nCat_+).
\]
Hence $\mathrm{Nm}_{m,m}$ is an $(n+1)$-retract of
$\mathrm{Nm}_{m,x}$, which is an isomorphism by
\cref{cor:normatomicinput}. By \cref{prop:retractisosandadjoints}(1),
$\mathrm{Nm}_{m,m}$ is therefore an isomorphism, so $m$ is atomic
by \cref{thm:normmap}.
\end{proof}

\begin{prop}\label{prop:atomicsarenrectracts} Let $n\geq 0$ and $C\in \Cat(\nCat_+)$. Then, a  $W\in \PSh_{\nCat_+}(C)$  is $\nCat_+$-atomic if and only if it is an $(n+1)$-retract of a representable. \end{prop}
\begin{proof}
By \cref{cor:retractofatoms}, $(n+1)$-retracts of atomics, and in particular of representables, are atomics. 
Conversely, suppose $W$ is atomic and proceed by induction in $n$. The case $n=0$ follows from \cref{prop:basic-examples}\ref{item:basic-spaces}. Since the full inclusions $ \nCCat \subseteq \Cat(\nmCCat) \subseteq \ldots \subseteq \nCat$ have symmetric monoidal left adjoints --- Cauchy completion at the various levels ---, $1_{\nCCat}$ is the full Cauchy completion of the terminal category and hence the underlying space functor $U_{\nCCat} = \Map_{\nCCat}(1_{\nCCat}, -) : \nCCat \to \Spaces$ is given by the functor $\ob: \nCCat \to \nCat \to \Spaces$ sending an $n$-category to its space of objects. Therefore,  \cref{thm:normmap} implies that $W$ is atomic if and only if $\id_W$ is in the image of the $n$-functor between fully Cauchy-complete $n$-categories
	\[
	\colim_{[k] \in \Delta^{\op}} \colim_{c_0, \dots, c_k \in \ob C} \iNat(W, \yo_{c_0}) \mathbin{\hat{\otimes}} \Hom_{C}(c_0, c_1) \mathbin{\hat{\otimes}} \dots \mathbin{\hat{\otimes}} W(c_k)  \to \Hom_{\PSh_{\nCCat}(C)}(W,W)
	\]
	where the colimit is computed in $\nCCat$ and  $\hat{\otimes}$ denotes the monoidal structure on $\nCCat$, i.e.\ the Cauchy-completed tensor product of $\nmCCat$-enriched categories.
	Since Cauchy completion is a symmetric monoidal left adjoint (\cref{prop:CCatclosed}), it follows from \cref{lem:imageCC} that $\id_W$ must be in the level $n$ Cauchy completion of the  full image of
	\[
	 \colim_{[k] \in \Delta^{\op}} \colim_{c_0, \dots, c_k \in \ob C} \iNat(W, \yo_{c_0}) \otimes \Hom_{C}(c_0, c_1) \otimes \dots \otimes W(c_k) \to \Hom_{\PSh_{\nCCat}(C)}(W,W)
	\]
	where the colimits and tensor product are now in $\Cat(\nmCCat)$. 
	By the induction hypothesis, this implies that $\id_W$ must be an $n$-retract of an object in that image. Since the left hand expression is the univalization of the corresponding colimit of tensors in $\vCat(\nmCCat)$ and since $\ob: \vCat(\nmCCat) \to \Spaces$ is symmetric monoidal and preserves colimits~\cite[Cors.~6.9 and~8.10]{marked}, this means that $\id_W$ is an $n$-retract of an object in the image of 
	\[\colim_{[k] \in \Delta^{\op}} \colim_{c_0, \dots, c_k \in \ob C} \Map(W, \yo_{c_0}) \times \Map(\yo_{c_0}, \yo_{c_1}) \times \dots \times \Map(\yo_{c_k}, W) \to \Map_{\PSh_{\nCCat}(C)}(W,W) 
	\]
	where the colimit is computed in $\Spaces$ and the map is given by composition. Any $\Delta^{\op}$-indexed colimit in $\Spaces$ admits a surjective map from its $0$-component, hence $\id_W$ is an $n$-retract of an object in the image of the composition map 
	\[\colim_{c \in \ob C} \Map(W, \yo_c) \times \Map(\yo_c, W) \to \Map(W, W)\]
	which precisely means that $W$ is an $(n+1)$-retract of a representable. 
\end{proof}

This immediately characterizes the fully Cauchy-complete higher categories: 
\begin{cor}\label{cor:nCCat}Let $n\geq 1$ and $C \in \Cat((n-1)\Cat_+)$, then $C$ is fully Cauchy complete, i.e.\ in $ n\Cat_+$ if and only if  the inclusion $C\subseteq \PSh_{(n-1)\Cat_+}(C)= \Fun(C^{1\text{-op}}, (n-1)\Cat_+)$ is closed under $n$-retracts. \qedhere
\end{cor}

We can thus unwind \cref{cor:nCCat} and characterize $\nCat_+$ as the full subcategory on the $n$-idempotent-complete $n$-categories, defined as follows: 

\begin{defin}\label{def:higheric}  For $n\geq 0$, an $n$-category $C$ is \emph{$n$-idempotent complete} if either $n=0$, or if $n>0$ and the following inductive conditions hold: 
\begin{enumerate}
\item for all $c,c' \in C$, the hom-$(n-1)$-category $\Hom_C(c,c')$ is $(n-1)$-idempotent complete;
\item the full subcategory $C \subseteq \Fun(C^{1\text{-op}}, (n-1)\Cat^{\mathrm{i.c.}})$ is closed under $n$-retracts. 
\end{enumerate}
Here, $n\Cat^{\mathrm{i.c.}} \subseteq n\Cat$ denotes the full subcategory on the $n$-idempotent-complete categories. 
\end{defin}

\begin{theorem}\label{thm:fullCauchyIdempotent}
An $n$-category is fully ($\Spaces$-enriched) Cauchy complete if and only if it is $n$-idempotent complete, i.e.\ the full subcategories $\nCat_+(\Spaces)$ and $n\Cat^{\mathrm{i.c.}}$ of $\nCat$ agree. 
\end{theorem}
\begin{proof}
Inductively apply \cref{cor:nCCat}.
\end{proof}

In fact, an $n$-idempotent-complete $n$-category is closed under $n$-retracts in any locally fully Cauchy-complete $n$-category in which it is fully faithfully embedded. 

\begin{prop}\label{prop:closedretract} If $i: C \hookrightarrow D$ is a fully faithful $n$-functor, $C\in n\CCat$ and $D\in \Cat(\nmCCat)$, then $C$ is closed under $n$-retracts in $D$, i.e.\ if $d \in D$ is an $n$-retract of $ic$ for some $c\in C$, then also $d$ is in the image of $i$. 
\end{prop}
\begin{proof} 
Let $i_!: \PSh_{\nmCCat}(C) \to \PSh_{\nmCCat}(D)$ denote the fully faithful \cite[Prop.~6.43]{marked} enriched left Kan extension of $i$ with right adjoint $i^*$. Then, given a diagram $R:\Retr_n \to D$ with $R1 \in C$, consider the counit $\epsilon: i_! i^* \yo_D R \to \yo_D R $ in $\Fun(\Retr_n, \PSh_{\nmCCat}(D))$. Since $R1\in C$, it follows that the restriction of $\epsilon$ to $1$ is an isomorphism. It thus follows from  \cref{cor:retractconservative} that $\epsilon$ itself is an isomorphism and hence that $\yo_D R$ factors through $i_!: \PSh_{\nmCCat}(C)\hookrightarrow \PSh_{\nmCCat}(D)$. But since $R1 \in C$ and $C \subseteq \PSh_{\nmCCat}(C)$ is closed under $n$-retracts, $\yo_D R$ further factors through $i_! \yo_C = \yo_D i$ and hence $R$ factors through $i$. 
\end{proof}

\subsection{Higher idempotents}
\label{subsec:nidem}


In this section we show that higher idempotent completeness in the sense of \cref{def:higheric} can be expressed in terms of splitting higher idempotents.

\begin{defin}
	\label{defin:nidem}
	For $n\geq 0$, the \emph{walking $n$-idempotent} $\operatorname{Idem}_n$ is the full sub-$n$-category of $\Retr_n$ spanned by the object $1 \in \Retr_n$ (i.e.\ the `larger object', the source of the $n$-retraction). 
	
	An \emph{$n$-idempotent in a $k$-category $C$}, for $k,n\geq 0$, is a functor $I: \Idem_n \to C$. A \emph{splitting} of this $n$-idempotent is a dashed filler of the diagram
	\begin{center}
		\begin{tikzcd}
			\Idem_n \arrow[d, hook] \arrow[rr, "I"] & & C \\
			\Retr_n \arrow[rru, dashed, "R"'] & &
		\end{tikzcd}.
	\end{center}
	If such a filler exists, we say that $I$ \emph{splits}.
\end{defin}

\begin{rem}
As defined above, $\Idem_n$ has no apparent cellular description/mapping-out property. Gaiotto--Johnson-Freyd sketch such a description in Definition~2.2.1\footnote{In fact, the original arXiv version of \cite{gaiotto} uses the above definition of the walking higher idempotent (therein called `condensation monad'), only later versions of the paper use a cellular definition.} of \cite{gaiotto} and conjecture it to agree with our \cref{defin:nidem} (Conjecture~2.2.2 of \cite{gaiotto}). In the remainder of this paper, we will not need such a cellular description. \end{rem}

\begin{notat}\label{notat:localCauchy}For the remainder of this section, we will write $\ICC{(-)}: \nCat \to \nCCat$ for the full Cauchy completion functor, i.e.\ the left adjoint of the full inclusion $\nCCat \subseteq \nCat$.
\end{notat}

\begin{lemma}
	\label{lem:fullcauchyidem}
	The full inclusion $\Idem_n \subseteq \Retr_n$ induces an equivalence $\ICC{\Idem_n} \simeq \ICC{\Retr_n}$ after applying the full Cauchy completion functor $\ICC{(-)} : \nCat \to \nCCat$.
\end{lemma}
\begin{proof}
By \cref{lem:ICCisff}, $\ICC{\Idem}_n \subseteq \ICC{\Retr}_n$ is a full subcategory inclusion. By \cref{prop:atomicsarenrectracts}, any object in $\ICC{\Retr}_n$ is an $n$-retract of an object in the homwise full Cauchy completion of $\Retr_n$ and hence of an object in the image of the canonical map $\Retr_n \to \ICC{\Retr}_n$. But since $n$-retracts compose, it thus is an  $n$-retract of $1\in \Retr_n$, and hence any object is an $n$-retract of an object in the image of $\Idem_n \to \Retr_n \to \ICC{\Retr}_n$, thus is an $n$-retract of an object in the image of $\ICC{\Idem}_n \to \ICC{\Retr}_n$. But by \cref{prop:closedretract}, $\ICC{\Idem}_n \subseteq \ICC{\Retr}_n$ is closed under $n$-retracts.
\end{proof}
\begin{conj} \label{conj:RetrIC}
	The $n$-category $\Retr_n$ is already $n$-idempotent complete, and hence $\ICC{\Idem}_n \simeq \Retr_n$.
	In particular, $\Retr_n$ and hence $\Idem_n$ are homwise $(n-1)$-idempotent complete. 
\end{conj}

Even without \cref{conj:RetrIC}, \cref{lem:fullcauchyidem} suffices to
establish uniqueness of splittings. In fact, we obtain the following
stronger statement.

\begin{prop}\label{prop:FunRetrFF} Let $n\geq 1$ and  $C \in \Cat(\nmCCat)$. Then, the restriction functor 
\[\Fun(\Retr_n, C) \to \Fun(\Idem_n, C)
\]
is fully faithful. If $C$ is fully Cauchy complete, it is an equivalence. (For the converse, see Obs.~\ref{obs:FunRetrEquivalence}.) 
\end{prop}
\begin{proof}
We embed $C \subseteq \hat{C}$ into its Cauchy completion, obtaining a commutative diagram
	\[
	\begin{tikzcd}
		\Fun(\Retr_n, C) \ar[r, hook] \ar[d] & \Fun(\Retr_n, \hat{C}) \ar[d] \\
		\Fun(\Idem_n, C) \ar[r, hook] & \Fun(\Idem_n, \hat{C})
	\end{tikzcd}
	\]
	of $n$-categories where the horizontal maps are fully
faithful $n$-functors. The right vertical map is an
equivalence by \cref{cor:fullyccfunctor,lem:fullcauchyidem}.
By cancellation we deduce that the left vertical
$n$-functor is fully faithful.
\end{proof}

\begin{cor}\label{cor:uniquesplitting}
If $C\in \Cat(\nmCCat)$ and $\Idem_n\to C$ is an $n$-idempotent in $C$, then the space of splittings, i.e.\ of dashed lifts
\begin{center}
		\begin{tikzcd}
			\Idem_n \arrow[d, hook] \arrow[rr] & & C \\
			\Retr_n \arrow[rru, dashed] & &
		\end{tikzcd}.
	\end{center}
is either empty or contractible; i.e.\ if a splitting exists it is contractibly unique. 
\end{cor}
\begin{proof}\cref{prop:FunRetrFF} implies that $\Map(\Retr_n, C) \to \Map(\Idem_n, C)$ is a monomorphism of spaces hence has empty or contractible fiber. 
\end{proof}
In other words, the homwise full Cauchy completion (see \cref{conj:RetrIC}) of $\Idem_n \to \Retr_n$ is an epimorphism in $\Cat(\nmCCat)$. 

\begin{warning}\label{warn:nonuniquesplitting}\cref{cor:uniquesplitting} is not true without assuming local Cauchy completeness. For example, \cref{warn:retractiso} gives two inequivalent splittings (namely, $\Im F$ and $C$) of the same $2$-idempotent (namely $F\in \End(C)$) in $\Cat$. Hence, for $n \geq 2$, $\Idem_n \to \Retr_n$ is not an epimorphism in $\nCat$. \end{warning}

For any $n$-idempotent $\Idem_n \to C$ for $C\in \Cat(\nmCCat)$, enriched left Kan extending to $\Retr_n$ defines a splitting in $\PSh_{\nmCCat}(C)$: 
\begin{lemma}\label{lem:anysplits} Let $C\in \Cat(\nmCCat)$. Then, any $n$-idempotent in $C$ splits in $\PSh_{\nmCCat}(C)$. 
\end{lemma} 
\begin{proof}
Let $\widetilde{(-)}: \nCat \to \Cat(\nmCCat)$ denote the homwise full Cauchy completion, i.e.\ the left adjoint to the full inclusion $\Cat(\nmCCat) \to \nCat$. Since $\iota: \Idem_n \to \Retr_n$ is fully faithful and $\widetilde{(-)}$ is applied homwise, the induced functor $\iota: \widetilde{\Idem}_n \to \widetilde{\Retr}_n$ remains fully faithful (in fact, we expect it to just agree with the original $\iota$, see \cref{conj:RetrIC}). Given an $n$-idempotent in $C$, classified by a map $I: \widetilde{\Idem}_n \to C$, denote its enriched left Kan extension by $I_!: \PSh_{\nmCCat}(\widetilde{\Idem}_n) \to \PSh_{\nmCCat}(C)$. Since $\iota$ is fully faithful,  the functor $I_! \iota^* \yo_{\widetilde{\Retr}_n} : \widetilde{\Retr}_n \to \PSh_{\nmCCat}(C)$ defines a splitting of $I$: \[I_! \iota^* \yo_{\widetilde{\Retr}_n} \iota = I_! \iota^* \iota_! \yo_{\widetilde{\Idem}_n} = I_! \yo_{\widetilde{\Idem}_n} = \yo_C I.\qedhere\] 
\end{proof}
\begin{cor}\label{cor:nIdempotentSplitting} An $n$-category $C\in \Cat(\nmCCat)$ is $n$-idempotent complete if and only if every $n$-idempotent  splits in the sense of \cref{defin:nidem}.
\end{cor} 
\begin{proof}
By \cref{lem:anysplits}, any $n$-idempotent splits in $\PSh_{\nmCCat}(C)$. But if $C$ is $n$-idempotent complete, the splitting factors by definition through $C$. Conversely, if every $n$-idempotent splits in $C$, any $n$-retract in $\PSh_{\nmCCat}(C)$ of an object in $C$ restricts to an $n$-idempotent in $C$ which splits to an $n$-retract in $C$; by uniqueness of splittings (\cref{cor:uniquesplitting}) this agrees with the original $n$-retract. 
	\end{proof}

\begin{obs}\label{obs:FunRetrEquivalence}
Let $n\geq 1$ and $C\in\Cat(\nmCCat)$. Combining \cref{prop:FunRetrFF} with \cref{thm:fullCauchyIdempotent,cor:nIdempotentSplitting}, $C$ is fully Cauchy complete if and only if the fully faithful functor
\[
\Fun(\Retr_n, C) \to \Fun(\Idem_n, C)
\]
is an equivalence.
\end{obs}

\begin{obs}
Inductively, an arbitrary $n$-category $C$ is fully Cauchy complete if and only if it is local with respect to the morphisms
\[
\Sigma^k\Idem_{n-k} \to \Sigma^k\Retr_{n-k}
\qquad (0\leq k\leq n-1).
\]
Equivalently, every functor $\Sigma^k\Idem_{n-k}\to C$ extends to a functor $\Sigma^k\Retr_{n-k}\to C$ for all $0\leq k\leq n-1$.
\end{obs}

We next compare the walking $n$-idempotents for different $n$
under localization.

\begin{prop}
	\label{prop:Idemncompat}
	For $m\geq n \geq 0$ , the localization functor $\Retr_m \to \Retr_n$ from Construction~\ref{cons:localizeretract}  restricts to  a functor $\Idem_m \to \Idem_n$ which exhibits $\Idem_n$ as the $n$-localization of $\Idem_m$. Moreover, the induced factorization square is a pushout:  
	\[\begin{tikzcd}
	\Idem_m  \po  \arrow[r, hook] \arrow[d] & \Retr_m\arrow[d] \\ \Idem_n \arrow[r, hook]& \Retr_n
	\end{tikzcd}
	\]
\end{prop}
\begin{proof}
It suffices to prove this for $m=n+1$. We first show that the square
\[
	\begin{tikzcd}
			\Idem_{n+1} \po \arrow[r, hook] \arrow[d] & \Retr_{n+1} \arrow[d] \\
			\lambda_n \Idem_{n+1} \arrow[r] & \Retr_n
		\end{tikzcd}
\]
is a pushout. Since both vertical maps are localizations (\cref{lem:localizeRetr}), it suffices to show that a functor $F:\Retr_{n+1}\to C$ to an $(n+1)$-category factors through $\Retr_n$ if its restriction to $\Idem_{n+1}$ sends all $(n+1)$-morphisms to isomorphisms. For $n=0$, this follows since $r_1s_1\simeq\id_0$ and $F(s_1r_1)$ is invertible.

For $n\geq 1$, consider the commutative diagram
\[
\begin{tikzcd}[column sep=large,row sep=large]
\Endo_{\Retr_{n+1}}(0) \arrow[r, "s_1\circ -\circ r_1"] \arrow[d, "F_{\Hom}"'] &
\Endo_{\Idem_{n+1}}(1) \arrow[d, "F_{\Hom}"] & \\
\Endo_C(F0) \arrow[r, "F(s_1)\circ -\circ F(r_1)"'] &
\Endo_C(F1) \arrow[r, "F(r_1)\circ -\circ F(s_1)"'] &
\Endo_C(F0).
\end{tikzcd}
\]
The right vertical functor sends all $n$-morphisms to isomorphisms by assumption. By whiskering on both sides, the $n$-retraction $F(r_1 s_1) \to \id_{F0}$ exhibits $\id_{\Endo_C(F0)}$ as an $n$-retract of  the bottom composite in $\Fun_{\nCat}(\Endo_C(F0),\allowbreak \Endo_C(F0))$.  By \cref{cor:retractinvertstop}, the bottom composite is therefore conservative on $n$-morphisms. Hence the left vertical functor sends all $n$-morphisms to isomorphisms.

By \cref{lem:localizeRetr}, we thus obtain the dashed factorization
\[
\begin{tikzcd}
\Retr_n \arrow[r] \arrow[d, "l_n"'] &
\Endo_{\Retr_{n+1}}(0) \arrow[r, "F_{\Hom}"] & \Endo_C(F0) \\
\Retr_{n-1} \arrow[urr, dashed] & &
\end{tikzcd}
\]
where the first horizontal functor is given by the defining colimit~\eqref{eq:Retn}. Thus $F$ factors through $\Retr_n$ by \cref{cons:localizeretract}.

By \cref{prop:pushoutff}, the bottom horizontal functor is fully faithful and factors surjectively through the full subcategory $\Idem_n \hookrightarrow \Retr_n$, hence exhibits $\Idem_n$ as the $n$-localization of $\Idem_{n+1}$.
\end{proof}

\begin{obs} It follows from \cref{prop:Idemncompat} that for all $n\geq 0$, $\lambda_0 \Idem_n \simeq \Idem_0 =*$, i.e.\ all $\Idem_n$ are weakly contractible. 
\end{obs}

\begin{rem}Following \cref{rem:laxretract} in defining the walking $\infty$-section--retraction $\infty$-category $\Retr_{\infty}$, define $\Idem_{\infty}$ as the full subcategory spanned by $1\in \Retr_{\infty}$. Then $\lambda_n\Idem_\infty = \Idem_n$. Indeed, since
$n$-localization preserves fully faithful functors for $n\geq 1$,
it follows that
\[
\lambda_n\Idem_\infty \to \lambda_n\Retr_\infty
\overset{\text{\cref{rem:laxretract}}}{=}
\Retr_n
\]
is fully faithful, identifying $\lambda_n\Idem_\infty$
with $\Idem_n$. The case $n=0$ follows from the case $n=1$
and \cref{prop:Idemncompat}. Hence, an $n$-idempotent in  an $n$-category $C$ may always be understood as an $\infty$-idempotent in $C$.
\end{rem}

\section{Cauchy completion and rigidity}
\label{sec:rigid}

In this final section, we investigate the relation between higher Cauchy completion and adjunctibility.  First, we show that if a $\cV$-enriched $n$-category $C$ has adjoints for $1$-morphisms, the same is true for its full Cauchy completion. Combined with \cref{prop:retractisosandadjoints}(2), we show that for $\cV= \Spaces$ the category of $\infty$-groupoids, this is in fact true for adjoints at all levels.

\subsection{Adjoints and rigidity}
\label{subsec:adjunctions}

\newcommand\Un{\mathrm{Un}}

Throughout this section, let $\cV \in \Alg_{\E_2}(\Pr)$,  so we can define the category $2\Cat(\cV)$ of $\cV$-enriched $2$-categories. The unique morphism $\Spaces \to \cV$ in $\Alg_{\E_2}(\Pr)$ induces free and forgetful functors
\[\FreeV: 2\Cat(\Spaces) \rightleftarrows 2\Cat(\cV): \Un.\] 
(Unpacked, $\Un$ is given by applying $\Map(1_{\cV}, -): \cV \to \Spaces$ to all $2$-morphism objects, while $\FreeV$ is given by applying $ \Spaces \to \cV, X \mapsto \colim_X 1_{\cV}$ to all $2$-morphism spaces and then univalizing.)

\begin{defin} An  \emph{adjunction} in a $\cV$-enriched $2$-category $C\in 2\Cat(\cV)$ is defined as an adjunction in the underlying $2$-category $\Un C$, as in \cref{notat:adj}, i.e.\ a functor $\Adj \to \Un C$ or equivalently $\FreeV \Adj \to C$. \end{defin}

\begin{defin}\label{def:ridigenr} A $2$-category $C\in 2\Cat$ is \emph{rigid} if every $1$-morphism in $C$ has both a left and a right adjoint. Write $\twoCat^{\rig} \subseteq \twoCat$ for the full subcategory on the rigid $2$-categories.
A $\cV$-enriched $2$-category $C \in \twoCat(\cV)$ is \emph{rigid} if its underlying $2$-category $\Un C \in \twoCat$ is rigid.	Write  $\twoCat(\cV)^{\rig} \subseteq \twoCat(\cV)$ for the full subcategory on the rigid $\cV$-enriched $2$-categories.

\end{defin}


\begin{ex}
If $A\in \Alg(\Cat(\cV))$, write $BA \in \twoCat(\cV)$ for the univalization of its delooping~(cf.~\cref{ex:delooping}). Then, $BA$ is rigid if and only if every object in the underlying monoidal category $\Un A \in \Alg(\Cat)$ admits right and left duals. 
\end{ex}

\begin{obs}
	\label{obs:rigidlocal}
	Being a left adjoint, the functor $\FreeV$ preserves epimorphisms. So $C \in \twoCat(\cV)$ is rigid if and only if it is local with respect to the epimorphisms $\FreeV i_l, \FreeV i_r : \FreeV \bD^1 \to \FreeV \Adj$.
\end{obs}

\begin{defin}\label{def:iteratedadjoints}
	A $1$-morphism $f$ in an enriched $2$-category $C \in \twoCat(\cV)$ \emph{admits iterated adjoints} if it admits a left and a right adjoint, which themselves admit left and right adjoints and so on. In other words, it fits into a tower of adjoints: \[\dots \dashv f^{\rL\rL} \dashv f^\rL \dashv f \dashv f^{\rR} \dashv f^{\rR \rR} \dashv \dots\]
\end{defin}

\begin{prop}
	\label{prop:adjlradjoint}
	The full inclusion $\RigCat(\cV) \subseteq 2\CatV$ admits a left adjoint $L_{\mathrm{rig}}$, as well as a right adjoint $\iota_{\rig}$ sending $C$ to its sub-$2$-category on $1$-morphisms admitting iterated adjoints. In particular if $\kappa$ is an uncountable regular cardinal and $\cV \in \Alg_{\E_2}(\Pr_\kappa)$, then $\RigCat(\cV)$ is $\kappa$-compactly generated as well, and closed under limits and colimits in $\twoCat(\cV)$. Hence, $\RigCat(\cV)$ is presentable. 
\end{prop}
\begin{proof}
	Existence of a left adjoint follows from \cref{obs:rigidlocal} combined with \HTT{Prop.}{5.5.4.15}. For the right adjoint, note that any $2$-functor preserves adjunctions, so if $C,D$ are $2$-categories and $C$ is rigid then any $2$-functor $F : C \to D$ will factor through $\iota_{\rig} D$. But the latter is rigid by construction. Since the inclusion preserves colimits, $\RigCat(\cV)$ is an $\aleph_0$-accessible localization of $\twoCat(\cV)$, which is $\kappa$-compactly generated by \cite[Props.~III.A.13 and~III.A.22]{zettothesis}.
\end{proof}

\begin{lemma} The category $\twoCat^{\rig}$ is cartesian presentably symmetric monoidal and the full inclusion $\twoCat^{\rig} \to \twoCat$ is a morphism in $\CAlg(\Pr)$. 
\end{lemma}
\begin{proof}
Since the inclusion $\twoCat^{\rig} \to \twoCat$ admits a left adjoint, the former is closed under products. Moreover, $\iota_{\rig}\Fun(-,-)$ defines an internal hom. 
\end{proof}

\begin{warning}
	\label{warning:rigid}
	Note that $L_{\rig}: \twoCat \to \twoCat^{\rig}$ does not preserve finite products and hence is not symmetric monoidal for the cartesian tensor product: 
	For example, $L_{\mathrm{rig}}([1] \times [1]) \simeq L_{\mathrm{rig}}([2] \sqcup_{[1]} [2])$
	classifies commutative squares where any morphism admits iterated adjoint, whereas any square classified by $L_{\rig}([1]) \times L_{\rig}([1])$
	is additionally both horizontally and vertically right adjointable.
	
	Further, the adjunctions $L_{\rig} : \twoCat \rightleftarrows \RigCat$ and $\RigCat \rightleftarrows \twoCat : \iota_{\rig}$ do \emph{not} enhance to $2$-categorical adjunctions, since the full subcategory $\RigCat \subseteq \twoCat$ is not closed under $\Cat$-tensors or -cotensors:\footnote{Alternatively, $L_{\rig}$ does not preserve $\Cat$-tensors by the previous example.}
	\begin{itemize}
		\item If $C$ is a $2$-category with adjoints, then $\Fun([1], C)$ admits adjoints iff every commutative square in $C$ is both horizontally and vertically right adjointable, which is rare.
		\item If $K$ is a $1$-category that is not a space, then $K \times * = K$ is not rigid, even though $*$ is a rigid $2$-category.
	\end{itemize}
\end{warning}

Next, we discuss adjunctions in higher categories. For this purpose, let $\cV \in \CAlg(\Pr)$.

\begin{defin}
	\label{def:rigidncat}
For any $n>2$, an $n$-category $C\in \nCat$ is \emph{rigid} if its underlying $2$-category $\iota_2 C \in \twoCat$ is rigid and if all its hom-$(n-1)$-categories $\Hom_C(c,c')\in \nminusCat$ are rigid for all $c,c' \in \ob C$. 
Equivalently, every $k$-morphism in $C$ for $1 \leq k \leq n-1$ admits a left and a right adjoint. 
	A $\cV$-enriched $n$-category  $C\in \nCat(\cV)$ is \emph{rigid} if its underlying $n$-category is rigid. Denote by $\RignCat \subseteq \nCat$ and $\RignCat(\cV) \subseteq \nCat(\cV)$ the full subcategories on ($\cV$-enriched) rigid $n$-categories.
	For $1 \leq k \leq \infty$, we call an $A\in \Alg_{\E_k}(\nCat(\cV))$ \emph{rigid} if its delooped $\cV$-enriched $(n+1)$-category $BA \in \nplusCat(\cV)$ is rigid. This is equivalent to requiring $B^r A \in (n+r) \Cat(\cV)$ to be rigid for any finite $1 \leq r \leq k$.
	\end{defin}
Together with \cref{def:ridigenr}, this defines rigid $n$-categories for all $n \geq 2$. By convention, we will call any $1$-category rigid.

\begin{obs}
	\label{obs:hasadjlocal}
		A $\cV$-enriched $n$-category $C$ admits adjoints iff it is local with respect to the morphisms $\FreeV \Sigma^k i_l, \FreeV \Sigma^k i_r : \FreeV \Sigma^k \bD^1 \to \FreeV \Sigma^k \mathrm{Adj}$ for all $0 \leq k \leq n-2$.
	\end{obs}

	\begin{defin}
	Let $n\geq 2$. A $1$-morphism $f:a \to b$ in an $n$-category $C\in \nCat$ is called \emph{fully adjunctible} if the following conditions hold up to dimension $n-1$:
	\begin{itemize}
	\item  it admits all iterated adjoints in the sense of \cref{def:iteratedadjoints}:
	 \[\dots \dashv f^{\rL\rL} \dashv f^\rL \dashv f \dashv f^{\rR} \dashv f^{\rR \rR} \dashv \dots; \]

\item the units $\ldots, \id_b \to ff^\rL, \id_a \to f^\rR f, \ldots$ and counits $\ldots, f^\rL f \to \id_a, ff^\rR\to \id_b, \ldots$ admit all iterated adjoints in their respective hom-$(n-1)$-categories; 
\item the unit and counit $3$-morphisms of these adjunctions admit all iterated adjoints; 
\item and so on, terminating at all the unit and counit $(n-1)$-morphisms admitting iterated adjoints. 
\end{itemize}
Compare \cite{araujo} and \cite{scheimbauerstempfhuber} for related adjunctibility conditions. 

More generally, for $k, r\geq 1$ with $k+r \leq n$, we say that a $k$-morphism $\alpha: f \to g $ between parallel $(k-1)$-morphisms $f,g: s\to t$ in an $n$-category is\emph{ $r$-adjunctible} if it is fully adjunctible in the $(r+1)$-category $\iota_{r+1} \Hom(s,t)$. 
For $\cV \in \CAlg(\Pr)$, a $k$-morphism in a $\cV$-enriched $n$-category $C\in \nCat(\cV)$ is \emph{$r$-adjunctible} if it is $r$-adjunctible in the underlying $n$-category $\Un C \in \nCat$. 
An object in a monoidal $\cV$-enriched $n$-category $A \in \Alg(\nCat(\cV))$ is \emph{fully dualizable} if it is fully adjunctible as a $1$-morphism in $BA \in \nplusCat(\cV)$.  
\end{defin}

\begin{obs} \label{obs:rigidfd}
An $n$-category $C\in \nCat$ is rigid in the sense of \cref{def:ridigenr,def:rigidncat} if and only if all its $k$-morphisms are fully adjunctible for all $1\leq k \leq n-1$. 
\end{obs}

	\begin{prop}
		\label{prop:rigidlradjoint}
		The full inclusion $\RignCat(\cV) \subseteq \nCat(\cV)$ admits a left adjoint $L_{\mathrm{rig}}$, as well as a right adjoint $\iota_{\rig}$. The latter sends a $\cV$-enriched $n$-category $C$ to its sub-$\cV$-$n$-category $\iota_{\rig} C$ obtained inductively by changing enrichment along $\iota_{\rig} : \nminusCat(\cV) \to \RignmCat(\cV)$, and then applying $\iota_{\rig}$ to $C$ regarded as a $\xCat{(n-2)}(\cV)$-enriched $2$-category. Equivalently, $\iota_{\rig}C$ contains precisely the fully adjunctible higher morphisms of $C$. 		
		In particular if $\kappa$ is an uncountable regular cardinal and $\cV \in \CAlg(\Pr_\kappa)$, then $\RignCat(\cV)$ is $\kappa$-compactly generated, and closed under limits and colimits in $\nCat(\cV)$. Hence, $\RignCat(\cV)$ is presentable.
	\end{prop}
	\begin{proof}
		Same argument as \cref{prop:adjlradjoint}.
	\end{proof}

	\begingroup
	\subsection{Higher presheaf categories}
	\label{subsec:higherpresheaves}

	The goal of this subsection is to iterate the presheaf functor $\PShV: \vCat(\cV) \to \PrV$ to obtain a functor on $2\vCat(\cV)$ which first takes presheaves on hom-categories resulting in a $\PrV$-enriched category and then takes $\PrV$-enriched presheaves globally. This \emph{full presheaf category} will be valued in Stefanich's category $\twoPrV$ of $\cV$-linear presentable $2$-categories \cite{presentablen}. The main technical obstacles with this construction are set-theoretic since $\PrV$ is in general not itself presentable (it is not even locally small), and hence it takes some work to construct a $\PrV$-enriched presheaf functor on $\vCat(\PrV)$. 

	\begin{lemma}
		\label{lem:presheafcompactness}
		If $\cV \in \Alg(\Prk)$ for some regular uncountable cardinal $\kappa$, then the enriched presheaf category functor $\PShV: \vCatV \to \PrV$ factors through $\RMod_\cV(\Prk) \hookrightarrow \PrV$.

		If $C \in \vCatV$ has $\kappa$-small space of objects and $\kappa$-compact hom objects, then a presheaf $W \in \PShV(C)$ is $\kappa$-compact iff $W(c) \in \cV^{\kappa}$ for any $c \in C$.
	\end{lemma}
	\begin{proof}
		We know by \cref{prop:markedmodulesrem} and \marked{Prop.}{6.40}{prop:PShVcolim} that it factors through the atomically generated categories and internally left adjoint morphisms. But any atomic object is $\kappa$-compact by \marked{Prop.}{3.25}{}, and any internal left adjoint preserves $\kappa$-compact objects since its right adjoint preserves colimits.

		Note that $\PShV(C)$ is generated under colimits by $\yo_c \otimes v$ for $c \in C$ and $v \in \cV^{\kappa}$. These objects are $\kappa$-compact since
		\[
		\Map_{\PShV(C)}(\yo_c \otimes v, -) \simeq \Map_\cV(v, \mathrm{ev}_c (-)) : \PShV(C) \to \Spaces
		\]
		preserves $\kappa$-filtered colimits. Since $\cV^\kappa$ is closed under tensor products, the action of $\cV$ preserves $\kappa$-compact objects in both variables simultaneously. By \cref{obs:eilenberg-watts}, any presheaf $W$ can be written as a weighted colimit of representables
		\[
		\begin{aligned}
		W \simeq \colim_{[n] \in \Delta^{\op}}
		\colim_{(c_0, \dots, c_n) \in (\ob C)^{\times (n+1)}}
		\yo_{c_0} \otimes \bigotimes_{j=0}^{n-1} \Hom_C(c_j,c_{j+1}) \otimes W(c_n)
		\end{aligned}
		\]
		using the formula in \cref{obs:bar}. If $W(c) \in \cV^{\kappa}$ for any $c \in C$, then by $\kappa$-smallness of $C$ this is a $\kappa$-small colimit over tensorings of representables with $\kappa$-compact objects in $\cV$, so it is generated by the above $\yo_c \otimes v$ under $\kappa$-small colimits and thereby $\kappa$-compact.

		Conversely, we need to prove that the class of presheaves taking $\kappa$-compact values is closed under $\kappa$-small colimits. But the evaluation functors $\mathrm{ev}_c: \PShV(C) \to \cV$ for $c\in C$ preserve colimits, and $\cV^\kappa \subseteq \cV$ is closed under $\kappa$-small colimits.
	\end{proof}

	Recall that $\tav$ denotes the cardinality of the small universe, i.e.\ the smallest large cardinal.
	Write $\lInd$ for the free completion under $\tav$-filtered colimits~\HTT{Prop.}{5.3.5.10}.

	Let $\Catcolim$ denote the category of large categories admitting small colimits and small-colimit-preserving functors.
	The large-presentable category $\Catcolim$ is $\tav$-compactly generated, and by \cite[Prop.~5.1.4]{presentablen} an object is $\tav$-compact if and only if it is a presentable category. Similarly for $\cV \in \Alg(\Pr)$, the category $\RMod_\cV(\Catcolim)$ is $\tav$-compactly generated and $\RMod_\cV(\Catcolim)^\tav \simeq \PrV$ (hence $\RMod_\cV(\Catcolim) \simeq \lInd(\PrV)$), see \cite[Prop.~5.1.7 and Rem.~5.1.9, cf.~the proof of Prop.~5.1.14 and Cor.~5.1.15]{presentablen}. Indeed, both subcategories are generated under small colimits by the free right $\cV$-modules on presentable categories.
		
	\begin{defin}[{cf.~\cite[Defs.~5.1.8 and~5.2.2]{presentablen}}]
		\label{reminder:presentabletwo}
		For $\cV\in \Alg_{\E_2}(\Pr)$, we define the category of \emph{presentably $\cV$-linear $2$-categories} as
			\[
			\twoPrV := \RMod_{\PrV}(\Catcolim)^\tav.
		\]
		We denote its enhancement to a $3$-category by $\ItwoPrV$, constructed as in \cite[\S5.3]{presentablen}.
	\end{defin}

	Since the equivalence $\lInd: \Catcolim \simeq \lPr_{\tav}$ is symmetric monoidal by \HA{Lemma}{5.3.2.11} $(3)$, this exhibits $\twoPrV$ as a subcategory
	\[
		\twoPrV \subseteq \RMod_{\PrV}(\Catcolim)
		\simeq \RMod_{\RMod_\cV(\Catcolim)}(\lPr_{\tav})
		\hookrightarrow \RMod_{\RMod_\cV(\Catcolim)}(\lPr).
	\]

	\begin{lemma}
		\label{lem:globalpresheafcompact}
		The composition
		\[
		\vCat(\PrV) \subseteq \lvCat(\RMod_\cV(\Catcolim))
		\xrightarrow{\lPSh_{\RMod_\cV(\Catcolim)}}
		\RMod_{\RMod_\cV(\Catcolim)}(\lPr)
		\]
		factors through $\twoPrV$.
	\end{lemma}
	\begin{proof}
		\emergencystretch=3em
		By \cref{lem:presheafcompactness}, the above composition factors through
		\[
			\RMod_{\RMod_\cV(\Catcolim)}(\lPr_{\tav})
			\simeq \RMod_{\PrV}(\Catcolim).
		\]
		It remains to show that its values are $\tav$-compact.

		The monoidal unit $\Spaces \in \Catcolim$ corepresents the forgetful functor $\Catcolim \to \lCat$ and is therefore $\tav$-compact by \cite[Prop.~5.1.4]{presentablen}. This implies that any dualizable right $\PrV$-module in $\Catcolim$ is $\tav$-compact~\cite[proof of Prop.~5.1.10]{presentablen}.

		To show that the $\PrV$-enriched presheaf category functor factors through the dualizables, note that for any $D \in \vCat(\PrV)$, $\lPSh_{\RMod_\cV(\Catcolim)}(D)$ is dualizable as a right $\RMod_\cV(\Catcolim)$-module in $\lPr$ by \cite[Thm.~1.7 and its proof]{berman}. Hence it suffices to show its unit and counit preserve $\tav$-compact objects, which using their explicit expressions in loc.\ cit.\ unwinds to noting that
		\begin{itemize}
			\item For any $d, d' \in D$, the hom-object $\Hom_D(d,d')$ is presentable, and hence $\tav$-compact as recalled before \cref{reminder:presentabletwo},
			\item The identity functor
			\[
				\id_{\lPSh_{\RMod_\cV(\Catcolim)}(D)}
				\in \Endo^\rL_{\RMod_\cV(\Catcolim)}(\lPSh_{\RMod_\cV(\Catcolim)}(D))
			\]
			is $\tav$-compact by \cref{obs:eilenberg-watts} and the proof of \cref{lem:presheafcompactness} applied on both sides as $D$ has a $\tav$-small space of objects and the entries of the matrix $\Hom_D$ are presentable and hence $\tav$-compact.\qedhere
		\end{itemize}
	\end{proof}

	\begin{defin}
		\label{def:higherpresheaves}
		Define the \emph{$\PrV$-enriched presheaf category functor}
		as the functor
		\[
			\PSh_{\PrV} : \vCat(\PrV) \to \twoPrV
		\]
		of \cref{lem:globalpresheafcompact}.

		We define the \emph{local presheaf category functor} as the change-of-enrichment functor
		\[
			\PSh_{\cV, !} : 2\vCat(\cV) \to \vCat(\PrV)
		\]
		along the monoidal functor $\PShV : \vCatV \to \PrV$.

		The \emph{full presheaf category functor} $\IPShV: 2\vCat(\cV) \to \twoPrV$ is the composition
		\[
			\IPShV : 2\vCatV \overset{\PSh_{\cV, !}}{\longrightarrow} \vCat(\PrV) \overset{\PSh_{\PrV}}{\longrightarrow} \twoPrV
		\]
		of the local presheaf category functor and the $\PrV$-enriched presheaf category functor.
	\end{defin}

	\begin{obs}
		\label{lem:fullpresheaffunctors}
		For any $\cV \in \Alg_{\E_2}(\Pr)$ and $C \in 2\vCat(\cV)$, the underlying $2$-category of the full presheaf category $\IPShV(C) \in \twoPrV \subseteq \RMod_{\PrV}(\Catcolim)$ agrees with the $\cV$-enriched $2$-functor category $\Fun_{\cV}(C^{1\text{-op}},\IPrV)$ since
		\begin{align*}
			\Hom_{\ItwoPrV}(\PrV,\IPShV(C))
			&\simeq \lPSh_{\RMod_\cV(\Catcolim)}(\PSh_{\cV,!} C)^\tav \\
			&\simeq \Fun^{\RMod_\cV(\Catcolim)^{\rev}}\bigl((\PSh_{\cV,!} C)^{1\text{-op}},\RMod_\cV(\ICatcolim)\bigr)^\tav \\
			&\simeq \Fun^{\lInd(\vCatV)^{\rev}}\bigl(C^{1\text{-op}},\RMod_\cV(\ICatcolim)\bigr)^\tav \\
			&\simeq \Fun_{\cV}(C^{1\text{-op}},\IPrV).
		\end{align*}
		Here the second equivalence follows from \cref{obs:eilenberg-watts} and \cite[Prop.~6.33(2)]{marked}, the third is change of enrichment along $\lInd(\PShV)^{\rev}$ and the last uses \cref{lem:presheafcompactness}. All equivalences respect the pointwise right $\PrV$-action and hence are equivalences of $2$-categories.
	\end{obs}

	\begin{obs}
		\label{obs:higherpresheafscalars}
		Let $\cV \in \CAlg(\Pr)$ and let $\PShV' : \lInd(\vCatV) \to \RMod_{\cV}(\Catcolim)$
		denote the unique extension of the enriched presheaf category functor $\PShV : \vCatV \to \PrV \subseteq \RMod_{\cV}(\Catcolim)$ under $\tav$-filtered colimits, which is hence a map in $\CAlg(\lPr)$. (Identifying $\lInd(\vCatV)$ with the category of large valent $\lInd(\cV)$-enriched categories via \cite[Ex.~III.A.20]{zettothesis}, $\PShV'$ is the free cocompletion under small $\cV$-weighted colimits functor.)
		Recall from \cref{subsec:markedbg} that on presheaf categories, left adjoint change-of-enrichment acts by extension of scalars. Hence, $\IPShV: 2\vCat(\cV) \to \twoPrV$ can be defined by taking the $\lInd(\vCatV)$-enriched presheaf category then extending scalars along $\PShV'$
		and passing to $\tav$-compact objects:
		\begin{align*}
			&\vCat(\vCatV) \subseteq \lvCat(\lInd(\vCatV))
			\xrightarrow{\lPSh_{\lInd(\vCatV)}} \RMod_{\lInd(\vCatV)}(\lPr_{\tav}) \\
			&\quad \xrightarrow{(\PShV')_{\mathrm{ext}}}
			\RMod_{\RMod_\cV(\Catcolim)}(\lPr_{\tav})
			\xrightarrow[\simeq]{(-)^\tav} \RMod_{\PrV}(\Catcolim).
		\end{align*}
		Unwinding, the total composition sends $C$ to $\IPShV(C) \simeq \PSh_{\vCatV}(C) \otimes_{\vCatV} \PrV$. In other words, we may first take presheaves globally and then locally.
	\end{obs}

	\begin{obs}
		\label{constr:presgraph}
		For a small space $X$, the free right $\PrV$-module $\PSh(X) \otimes \PrV \simeq \Fun(X,\PrV) \in \RMod_{\PrV}(\Catcolim)$ lies in $\twoPrV$ by \cite[Prop.~5.1.7]{presentablen}. Restriction along $X \to \PSh(X) \otimes \PrV$ induces an equivalence of $2$-categories
		\[
			\Endo_{\ItwoPrV}(\Fun(X,\PrV)) \simeq \Fun(X \times X,\IPrV).
		\]
		Since the full inclusion $\PrV \subseteq \RMod_\cV(\Catcolim)$ is monoidal and preserves small colimits, \cref{defin:valentenriched} applied in the larger universe identifies algebras in this monoidal $2$-category with $\RMod_\cV(\Catcolim)$-enriched categories with space of objects $X$ and hom-objects in $\PrV$, i.e.\ with $\PrV$-enriched categories with space of objects $X$ by \marked{Cor.}{9.6}{}.

		Following \marked{Def.}{2.33}{def:valentVcat}, regarding $C \in 2\vCat(\cV)$ as an algebra
		\[
			\Hom_C \in \Endo^\rL_{\vCatV} (\Fun(\ob C, \vCatV)) \simeq \Fun(\ob C \times \ob C, \vCatV),
		\]
		the local presheaf category construction amounts to postcomposing with $\PShV : \vCatV \to \PrV$ to obtain the algebra
		\begin{equation}\label{eq:localpresheafmonad}
			\PShV \Hom_C \in \Endo^\rL_{\PrV} (\Fun(\ob C, \PrV)) \simeq \Fun(\ob C \times \ob C, \PrV),
		\end{equation}
		equivalently, the $\PrV$-enriched category $\PShV_!C$.
	\end{obs}

	\endgroup

\subsection{Rigid monads}
\label{subsec:rigidalgebras}

In order to prove that the full Cauchy completion functor preserves $2$-categories with adjoints, we will need an extrinsic criterion for the existence of adjoints which generalizes the notion of rigidity in $\CAlg(\PrV)$ introduced by Gaitsgory and Rozenblyum, see \cite{gr} and also \cite{ramzi2024locally}.

\begin{defin}[{compare \cite[Def. 2.2.1]{stefanichtannaka}}]
	\label{defin:rigidmonad}
	Let $T \in \Alg(\Endo_\bD(d))$ be a monad on an object $d$ in a $3$-category $\bD$. It is called \emph{almost rigid} if the multiplication map $\mu: T \circ T \to T$ in the $2$-category $\Endo_{\bD}(d)$ admits a right adjoint whose induced lax $T$-$T$-bimodule structure via \HA{Ex.}{7.3.2.8} is strong, i.e.\ the associativity square
	\[
	\begin{tikzcd}
		T \circ T \circ T \ar[r, "T \circ \mu"] \ar[d, "\mu \circ T"] & T \circ T \ar[d, "\mu"] \\
		T \circ T \ar[r, "\mu"] & T
	\end{tikzcd}
	\]
	is both vertically and horizontally right adjointable. It is called \emph{rigid} if additionally, the unit $u: \id_d \to T$ admits a right adjoint.
\end{defin}


\begin{prop}
	\label{prop:rigidmodules}
	Let $d', d, d'' \in \bD$ be objects of a $3$-category $\bD$, so the endomorphism algebra $\Endo_\bD(d)$ is a monoidal $2$-category, while $\Hom_\bD(d, d'')$ is a right $\Endo_\bD(d)$-module $2$-category and $\Hom_\bD(d', d)$ is a left $\Endo_\bD(d)$-module $2$-category.
	Also let $T \in \Alg(\Endo_\bD(d))$ be an almost rigid monad in $\bD$, $N \in \RMod_T(\Hom_\bD(d, d''))$ a right $T$-module with action $\alpha: N \circ T \to N$ and $M \in \LMod_T(\Hom_\bD(d', d))$ a left $T$-module with action $\beta: T \circ M \to M$. Then, the commutative diagrams
	\[
	\begin{tikzcd}
		N \circ T \circ T \ar[r, "N \circ \mu"] \ar[d, "\alpha \circ T"] & N \circ T \ar[d, "\alpha"] \\
		N \circ T \ar[r, "\alpha"] & N
	\end{tikzcd}\quad
	\begin{tikzcd}
		T \circ T \circ M \ar[r, "\mu \circ M"] \ar[d, "T \circ \beta"] & T \circ M \ar[d, "\beta"] \\
		T \circ M \ar[r, "\beta"] & M
	\end{tikzcd}
	\] 
	are vertically and horizontally right adjointable. In particular $\alpha, \beta$ admit right adjoints as module maps.
\end{prop}
\begin{proof}
		Horizontal right adjointability follows by applying
		\cite[Cor.~2.2.6]{stefanichtannaka} and its right
		module version to the canonical $T$-module maps
		$\alpha:N\circ T\to N$ and $\beta:T\circ M\to M$.
		In particular, both admit underlying right adjoints,
		so vertical right adjointability follows from
		\cite[Thm.~2.2.5~(2)]{stefanichtannaka}.
\end{proof}

\begin{defin}[{\cite{heinemonads}, \cite{stefanich}, \cite{stockall2025large}}]
	\label{reminder:EM}
	Given a monad $T \in \Alg(\Endo_\bD(d))$ in a $\cV$-enriched $2$-category $\bD \in \twoCat(\cV)$, an \emph{Eilenberg--Moore object} $\LMod_T(d)$ of $T$ is a representing object for the enriched presheaf
	\[
	\LMod_T ( \Hom_{\bD}(-, d)) : \bD^{1\text{-op}} \to \CatV \; .
	\]
	If such a representing object exists, then the free--forgetful adjunction $\Hom_{\bD}(-, d) \rightleftarrows \LMod_T ( \Hom_{\bD}(-, d))$ induces an adjunction $d \rightleftarrows \LMod_T(d)$ in $\bD$, called the \emph{Eilenberg--Moore adjunction} of $T$. 
\end{defin}

\begin{prop}
	\label{prop:rigidmonadchar}
	Let $\bD$ be a $3$-category and $T \in \Alg(\End_{\bD}(d))$ be a monad on an object $d\in \bD$ which admits an Eilenberg--Moore adjunction $F: d \rightleftarrows \LMod_T(d) : F^\rR$. 
	\begin{enumerate}[(1)]
	\item The counit $F \circ F^\rR \to \id_{\LMod_T(d)}$ admits a right adjoint in $\End_\bD(\LMod_T(d))$ if and only if $T$ is almost rigid.
	\item Assuming $T$ is almost rigid, $T$ is rigid if and only if also the unit $\id_d \to F^\rR \circ F$ admits a right adjoint in $\End_{\bD}(d)$.	\end{enumerate}
\end{prop}
\begin{proof}
	The unit of the Eilenberg--Moore adjunction $\id_d \to F^\rR\circ F$ agrees with the unit of the monad $\id_d \to T$, proving (2).
	
	If the counit $\epsilon$ of the Eilenberg--Moore adjunction admits a right adjoint $\epsilon^\rR$, note that $\mu = F^\rR \circ \epsilon \circ F$ so by functoriality of whiskering $\mu^\rR \simeq F^\rR \circ \epsilon^\rR \circ F$. The horizontal mate`` of the associativity square of $T$ can thus be written as the composite
	\[
	\begin{tikzcd}
		T \circ T \ar[r, "T \circ \mu^\rR"] \ar[d, "\mu"] & T \circ T \circ T \ar[d, "\mu \circ T"] \\
		T \ar[r, "\mu^\rR"] & T \circ T
	\end{tikzcd}
	=
	\begin{tikzcd}
		F^\rR \circ F \circ F^\rR \ar[r, Rightarrow, no head] \ar[d, "F^\rR \circ \epsilon"] & F^\rR \circ F  \circ F^\rR \ar[d, "F^\rR \circ \epsilon"] \\
		F^\rR \ar[r, Rightarrow, no head] & F^\rR
	\end{tikzcd} \circ
	\begin{tikzcd}
		F \ar[r, "\epsilon^\rR \circ F"] \ar[d, Rightarrow, no head] & F \circ F^\rR \circ F \ar[d, Rightarrow, no head] \\
		F \ar[r, "\epsilon^\rR \circ F"] & F \circ F^\rR \circ F
	\end{tikzcd}
	\]
	since the associativity square factors in a similar way, making it commutative.
	The same argument applies to the vertical mate, so $T$ is almost rigid.
	
		Conversely, suppose that $T$ is almost rigid. By \cref{reminder:EM} with $\cV = \Cat$, postcomposition with $F^\rR$ induces an equivalence of $2$-categories
	\[
	\End_\bD(\LMod_T(d))
	\simeq
	\LMod_T(\Hom_\bD(\LMod_T(d),d))
	\]
	under which the counit $\epsilon$ corresponds to the action map
	\[
	F^\rR\circ\epsilon:T\circ F^\rR\to F^\rR.
	\]
	The latter admits a right adjoint as a morphism of left $T$-modules by \cref{prop:rigidmodules}, proving (1).
\end{proof}
	


We next use the theory of rigid monads to characterize when the local Cauchy completion of a given enriched $2$-category admits all adjoints.

\begin{obs}
	\label{obs:iLingraphs}
	Let $\bD \in \twoCat$ and let $X$ be a space. A morphism $F: A \to B$ in the functor $2$-category $\Fun(X, \bD)$ is a left adjoint if and only if for every $x \in X$ the component $F_x: A(x) \to B(x)$ is a left adjoint in $\bD$.
	
	Indeed, by \cite[Cor.~4.2.12~(2)]{fernandomate}, we would additionally need that for every path $\alpha: x \to x'$ in $X$ the Beck--Chevalley transformation
	\[
	A(\alpha) \circ F_x^\rR
	\longrightarrow
	F_{x'}^\rR \circ B(\alpha)
	\]
	is an isomorphism. However, this is automatic since both $A(\alpha)$ and $B(\alpha)$ are equivalences.
	%
\end{obs}

\begin{obs}
	\label{obs:fullpresheafadjunction}
	For $C \in 2\vCat(\cV)$, the free--forgetful adjunction
	\[
	\Fun(\ob C,\RMod_\cV(\Catcolim)) \rightleftarrows \LMod_{\PSh_{\cV,!} C}\bigl(\Fun(\ob C,\RMod_\cV(\Catcolim))\bigr)
	\]
	restricts, upon passing to $\tav$-compact objects, to an adjunction
	\[
	\Fun(\ob C,\PrV) \rightleftarrows \IPShV(C)
	\]
	in $\ItwoPrV$ by \cref{lem:presheafcompactness}. This is the analogue for enrichment in $\PrV$ of the marked module description of enriched categories from \S\ref{subsec:markedbg}.
	
	Moreover, this is the Eilenberg--Moore adjunction for the monad $\PSh_{\cV,!} C$ in $\ItwoPrV$ from~\eqref{eq:localpresheafmonad}. Indeed, this follows from the enriched Barr--Beck theorem~\cite[Thm.~7.4.10 and Prop.~7.5.9]{stefanich}, since postcomposition with the forgetful functor is conservative and preserves conical $\Delta^{\op}$-indexed colimits (see \cite[Constr.~5.3.2 and proof of Thm.~5.4.6]{presentablen}).
\end{obs}

\begin{theorem}
	\label{thm:rigidchar}
	Let $\cV \in \Alg_{\E_2}(\Pr)$ and $C \in \vCat(\CatV)$ be a $\cV$-enriched $2$-category. Then, the following are equivalent:
	\begin{enumerate}[(1)]
		\item The local Cauchy completion $\widehat{(-)}_! C \in \vCat(\CCat(\cV))$ admits all adjoints in the sense of \cref{def:ridigenr};
		\item In the local presheaf category $(\PShV)_! C \in \vCat(\PrV)$, regarded as a large $2$-category via the forgetful functor $\PrV \to \lCat$, every morphism which is $\cV$-atomic in its respective hom-category admits adjoints;
		\item The local presheaf category $\PSh_{\cV, !} C \in \vCat_{\ob C}(\PrV) \simeq \Alg(\Endo_{\ItwoPrV}(\Fun(\ob C, \PrV)))$ (see \cref{constr:presgraph}) is a rigid monad in the $3$-category $\ItwoPrV$ from \cref{reminder:presentabletwo};
		\item The unit and counit of the adjunction
		\[
		\Fun(\ob C,\PrV) \rightleftarrows \IPShV(C)
		\]
		in $\ItwoPrV$ of \cref{obs:fullpresheafadjunction} admit right adjoints.
	\end{enumerate}
	All of these conditions are implied by
	\begin{enumerate}[(5)]
		\item $C$ admits all adjoints.
	\end{enumerate}
\end{theorem}
\begin{proof}
	The equivalence $(3) \Leftrightarrow (4)$ is \cref{prop:rigidmonadchar} and $(1) \Leftrightarrow (2)$ follows from \cref{lem:adjointatomic}. Also the local presheaf categories of $C$ and of $\widehat{(-)}_! C$ agree, so it suffices to prove $(5) \Rightarrow (3) \Rightarrow (1)$. Let us denote $X := \ob C$ and $\bD := (\PShV)_! C$.
	
	The algebra in $\Fun(X \times X, \IPrV)$ associated to $\bD$ is obtained by postcomposing the algebra in $\Fun(X \times X, \CatV)$ describing $C$ with the presheaf functor $\PShV: \CatV \to \PrViL$. In particular, its unit and multiplication are morphisms in $\Fun(X \times X, \IPrV)$ that are internally left adjoint after evaluating at a pair $(x, x') \in X \times X$, so they are left adjoints by virtue of \cref{obs:iLingraphs}. By \cref{defin:rigidmonad} it remains to consider the associativity square
	\[
	\begin{tikzcd}
		\Hom_\bD \odot \Hom_\bD \odot \Hom_\bD \ar[r, "\id\odot\mu"] \ar[d, "\mu\odot\id"] & \Hom_\bD \odot \Hom_\bD \ar[d, "\mu"] \\
		\Hom_\bD \odot \Hom_\bD \ar[r, "\mu"] & \Hom_\bD \; .
	\end{tikzcd}
	\]
	We show that it is horizontally (respectively vertically) right adjointable if every morphism in $C$ admits a right (respectively left) adjoint, and that this in turn implies that every morphism in $\widehat{(-)}_!C$ admits a right (respectively left) adjoint.
	
	We only prove the statement about right adjoints, the left adjoint case is analogous. Denote by
	\[
	\beta:
	(\mu\odot\id)(\id\odot\mu^\rR)
	\longrightarrow
	\mu^\rR\mu
	\]
	the horizontal Beck--Chevalley transformation of the above square (noting that $\odot$ is $2$-functorial in both variables and thus preserves adjoints). The component $\beta_{x,y'}$ at $(x,y')$ is a $2$-morphism in $\IPrV$ between endomorphisms of
	\[
	(\Hom_\bD\odot\Hom_\bD)(x,y')
	\simeq \colim_{d\in X}
	\Hom_\bD(x,d)\otimes_\cV\Hom_\bD(d,y').
	\]
	
	If a morphism admits a right adjoint in $C$, the same holds in $\bD$ after applying the local Yoneda embedding. By \cref{lem:adjointatomic}, a morphism $f:x'\to y'$ in $\widehat{(-)}_!C$ admits a right adjoint if and only if it does so in $\bD$, since any such adjoint is again atomic. But $\bD$ is a closed $2$-category, so by \cref{thm:closedbicatiL}~(2) this is equivalent to requiring that for any $x,y\in X$ and any $h\in\Hom_\bD(x,y)$ the square
	\[
	\begin{tikzcd}[column sep=large]
		\Hom_\bD(y,x') \ar[r,"f\circ-"] \ar[d,"-\circ h"']
		& \Hom_\bD(y,y') \ar[d,"-\circ h"]\\
		\Hom_\bD(x,x') \ar[r,"f\circ-"'] & \Hom_\bD(x,y')
	\end{tikzcd}
	\]
	be horizontally right adjointable.
	
	In order to relate the two squares, we factor composition with $h$ and $f$ as insertion followed by multiplication. Write $\yo^y$ and $\yo_{x'}$ for the $y$-th row and the $x'$-th column of the unit matrix for $\odot$. By Yoneda, $h$ and $f$ correspond to the maps
	\[
	\begin{aligned}
		y_h:\yo^y &\xrightarrow{u(y,-)} \Hom_\bD(y,-)
		\xrightarrow{-\circ h} \Hom_\bD(x,-),\\
		y_f:\yo_{x'} &\xrightarrow{u(-,x')} \Hom_\bD(-,x')
		\xrightarrow{f\circ-} \Hom_\bD(-,y')
	\end{aligned}
	\]
	where $u$ denotes the unit of the monad associated to $\bD$. Indeed, the representables corresponding to the identity paths at $y$ and $x'$ are sent to $h$ and $f$, respectively. For $d\in X$ the component
	\[
	y_f(d):\yo_{x'}(d)\simeq\PSh(\Map_X(d,x'))\otimes\cV
	\longrightarrow\Hom_\bD(d,y')
	\]
	sends the representable associated to a path $d\to x'$ to the transport of $f$ along this path. Since $f$ is atomic, so are all its transports. Thus $y_f(d)$ is internally left adjoint by \marked{Prop.}{3.32}{prop:iLpreserve}, implying $y_f$ is a left adjoint by \cref{obs:iLingraphs}.
	
	We obtain the following commutative diagram, in which we suppress identity factors on the arrows:
	\[
	\begin{tikzcd}[column sep=large,row sep=large]
		\Hom_\bD(y,x')
		\ar[r,"y_f"] \ar[d,"y_h"']
		& (\Hom_\bD^{\odot 2})(y,y')
		\ar[r,"\mu"] \ar[d,"y_h"']
		& \Hom_\bD(y,y') \ar[d,"y_h"]\\
		(\Hom_\bD^{\odot 2})(x,x')
		\ar[r,"y_f"] \ar[d,"\mu"']
		& (\Hom_\bD^{\odot 3})(x,y')
		\ar[r,"\id\odot\mu"] \ar[d,"\mu\odot\id"']
		& (\Hom_\bD^{\odot 2})(x,y') \ar[d,"\mu"]\\
		\Hom_\bD(x,x')
		\ar[r,"y_f"']
		& (\Hom_\bD^{\odot 2})(x,y') \ar[r,"\mu"']
		& \Hom_\bD(x,y')
	\end{tikzcd}
	\]
	For this, we have for instance identified the top left entry with $\yo^y\odot\Hom_\bD\odot\yo_{x'}\simeq\Hom_\bD(y,x')$. By the unit laws, the top and bottom composites are $f\circ-$ and the left and right composites are $-\circ h$. Thus the outer square is precisely the square for $f$ and $h$ above, while the bottom right square is the associativity square evaluated at $(x,y')$.
	
	The other three squares are horizontally right adjointable, since they can be written as matrix products of squares that are constant in one direction. Hence by pasting, the horizontal Beck--Chevalley transformation of the outer square identifies with the whiskering
	\[
	\bigl(\Hom_\bD(x,-)\odot y_f^\rR\bigr)
	\circ\beta_{x,y'}\circ
	\bigl(y_h\odot\Hom_\bD(-,y')\bigr)
	\]
	and thus it is invertible if $\beta$ is invertible.
	
	Conversely, suppose every morphism in $C$ admits a right adjoint. Then the displayed whiskering is invertible whenever $f$ and $h$ are representable. Fix $x,y'$ and denote by $\iota_d$ the colimit structure map
	\[
	\Hom_\bD(x,d)\otimes_\cV\Hom_\bD(d,y')
	\longrightarrow(\Hom_\bD\odot\Hom_\bD)(x,y').
	\]
	Then $y_h\odot\Hom_\bD(-,y'): \Hom_\bD(y,y') \to (\Hom_\bD^{\odot 2})(x,y')$ sends $g$ to $\iota_y(h\otimes g)$, and $\Hom_\bD(x,-)\odot y_f : \Hom_\bD(x, x') \to (\Hom_\bD^{\odot 2})(x,y')$ sends $g$ to $\iota_{x'}(g\otimes f)$. Both of these classes generate the matrix product on the right when varying over $y$ and representable $h, g$, or $x'$ and representable $f, g$ respectively. In particular the right adjoints $\Hom_\bD(x,-)\odot y_f^\rR$ are jointly conservative, letting us conclude that $\beta_{x,y'}$ becomes an isomorphism after precomposition with $y_h\odot\Hom_\bD(-,y')$ for every representable $h$. In particular, it is an isomorphism on a set of generators, hence everywhere since it is a $\cV$-linear natural transformation between colimit-preserving functors.
\end{proof}

We recover the following generalization of Gaitsgory and Rozenblyum's characterization of rigidity for presentably monoidal stable categories in \cite{gr}, which can also be found in \cite{ramzi2024locally}:

\begin{cor}[{\cite[Ex. 4.6]{ramzi2024locally}, \cite[Lem.I.1.9.1.5]{gr} for $\cV = \Sp$}]
	\label{cor:gaitsrigid}
	Let $A \in \Alg(\CCatV)$ be a monoidal Cauchy-complete $\cV$-category. Then every object in $A$ is left and right dualizable iff $\PShV(A) \in \Alg(\PrV)$ is a rigid algebra.
\end{cor}

\subsection{Preservation of rigidity for \texorpdfstring{$2$}{2}-categories}
\label{subsec:rigidpres}

In this subsection, we prove that for $C \in \twoCat(\cV)$ a rigid $\cV$-enriched $2$-category, the full Cauchy completion $\ICC{C}$ is still rigid.

\begin{theorem}
	\label{thm:topleveladjoints}
	Let $\cV \in \Alg_{\E_2}(\Pr)$ and $C \in \twoCat(\cV)$ be a $\cV$-enriched $2$-category that admits all adjoints. Then its full Cauchy completion $\ICC{C}$ also admits all adjoints.
\end{theorem}

\begin{proof}
	By \cref{thm:rigidchar} $(5) \Rightarrow (1)$, we may assume that $C$ is locally Cauchy complete. Let $f:d \to d'$ be a $1$-morphism in $\ICC{C}$ and write $\bD := (\PShV)_! \ICC{C}$ for its local presheaf category, which is closed by \cref{obs:PrVclosed}.
	
	We claim that the commutative diagram
	\[
	\begin{tikzcd}
		\Hom_{\bD}(d',d)
		\ar[d,"-\circ f"']
		\ar[r,"f\circ-"]
		& \Hom_{\bD}(d',d')
		\ar[d,"-\circ f"] \\
		\Hom_{\bD}(d,d)
		\ar[r,"f\circ-"']
		& \Hom_{\bD}(d,d')
	\end{tikzcd}
	\]
	is both horizontally and vertically right adjointable. To see that this suffices, evaluate the horizontal Beck--Chevalley transformation at $\id_{d'}$. This shows that the norm map
	\[
	\mathrm{Nm}_{f,f}:
	\iNat_{d'}(f,\id_{d'}) \circ f
	\longrightarrow
	\iNat_{d'}(f,f)
	\]
	is an isomorphism. Hence $f$ admits a right adjoint in $\bD$ by \cref{thm:closedbicatiL} $(6) \Rightarrow (1)$. Analogously, vertical right adjointability implies that $f$ admits a left adjoint. Since the identities in $\bD$ are representable, both adjoints are automatically atomic by \cref{lem:adjointatomic} and hence morphisms in $\ICC{C} \simeq (\at)_! \bD$.
	
	To prove the claim, recall that for any $e,e' \in \ICC{C}$, since $e$ is $\CCatV$-atomic, the norm map criterion \cref{obs:normbar,thm:normmap} yields
	\[
	\Hom_{\ICC{C}}(e,e')
	\simeq \iHom_{\PSh_{\CCatV}(C)}(e,e')
	\simeq \iNat_C(e,\yo) \otimes_C e'
	=: e^\vee \otimes_C e'.
	\]
	Under this equivalence, precomposition with $f$ and postcomposition with $f$ correspond to $f^\vee \otimes_C \id$ and $\id \otimes_C f$, respectively, where $f^\vee := \iNat_C(f,\yo)$.
	
	Further, since $\PShV:\CCatV \to \PrV$ is monoidal and preserves colimits by \cref{prop:PShCCatmonoidal}, it preserves relative tensor products by \cref{obs:bar}. Thus, writing $\bD_0 := (\PShV)_! C$, we obtain
	\[
	\Hom_{\bD}(e,e')
	\simeq \PShV(e^\vee \otimes_C e')
	\simeq \PShV(e^\vee) \otimes_{\bD_0} \PShV(e'),
	\]
	where we apply $\PShV$ pointwise to the corresponding right and left modules. We are therefore left with the following commutative diagram, in which we suppress identity factors on the arrows:
	\[
	\begin{tikzcd}[column sep=large,row sep=large]
		\PShV(d'^\vee) \otimes_{\bD_0} \PShV(d)
		\ar[d,"\PShV(f^\vee)"']
		\ar[r,"\PShV(f)"]
		& \PShV(d'^\vee) \otimes_{\bD_0} \PShV(d')
		\ar[d,"\PShV(f^\vee)"] \\
		\PShV(d^\vee) \otimes_{\bD_0} \PShV(d)
		\ar[r,"\PShV(f)"']
		& \PShV(d^\vee) \otimes_{\bD_0} \PShV(d').
	\end{tikzcd}
	\]
	
	Write $X := \ob C$. Note that $\PShV(f)$ and $\PShV(f^\vee)$ admit right adjoints in $\Fun(X^{\op},\IPrV)$ and $\Fun(X,\IPrV)$, respectively. By \cref{obs:iLingraphs} this can be checked pointwise, where it follows from \cref{thm:PShVatomic}.
	
	Since $\Hom_{\bD_0}$ is a rigid algebra by \cref{thm:rigidchar} $(5) \Rightarrow (3)$, applying \cite[Thm.~2.2.5~(2)]{stefanichtannaka} and its right module version to $\PShV(f)$ and $\PShV(f^\vee)$, respectively, implies that the canonical lax module structures on their right adjoints are strong. Thus both admit right adjoints as module maps.
	
	Consequently, the horizontal right adjoints in the above diagram are given by $\id \otimes_{\bD_0} \PShV(f)^\rR$, so the horizontal Beck--Chevalley transformation is the interchange isomorphism for $\PShV(f^\vee)$ and $\PShV(f)^\rR$. Analogously, the vertical Beck--Chevalley transformation is the interchange isomorphism for $\PShV(f^\vee)^\rR$ and $\PShV(f)$, proving the claim.
\end{proof}

For the subsequent statements, let $\cV \in \CAlg(\Pr)$.

\begin{cor}
	\label{cor:topleveladjoints}
	Let $n\geq 2$ and $C \in \nCat(\cV)$ be an $n$-category such that any $1$-morphism admits a left and a right adjoint. Then, any $1$-morphism in the full Cauchy completion $\ICC{C} \in \nCCat(\cV)$ admits a left and a right adjoint.
\end{cor}
\begin{proof}
	We can factor the full Cauchy completion functor as
	\[ \nCat(\cV) \overset{L_1}{\longrightarrow} \twoCat(\xCCat{(n-2)}(\cV)) \overset{L_2}{\longrightarrow} \nCCat(\cV) \; , \]
	where the first functor is local full Cauchy-completion (followed by univalization) and the latter is full Cauchy-completion as an enriched $2$-category.
	
	The canonical comparison map $C \to L_1 C$ is an $n$-functor, meaning it preserves left and right adjoints. Every $1$-morphism in $L_1 C$ is in its image up to equivalence and hence admits both adjoints. Further, $L_2$ preserves the property of admitting adjoints for $1$-morphisms by \cref{thm:topleveladjoints}.
\end{proof}

\begin{cor}\label{cor:monoidalCCduals}
	If $A\in \Alg_{\E_k}(\nCat(\cV))$ is an $\E_k$-monoidal $\cV$-enriched $n$-category for $1 \leq k \leq \infty$ such that every object admits left and right duals, then the same is true in its full Cauchy completion $\ICC{A} \in \Alg_{\E_k}(\nCCat(\cV))$. 
\end{cor}
\begin{proof}
	It suffices to consider the $\E_1$-monoidal case. The full Cauchy completion of the $\cV$-enriched $(n+1)$-category $B A$ admits adjoints for $1$-morphisms by \cref{cor:topleveladjoints}, and it contains $B \ICC{A}$ as the full subcategory on the single object in $BA$.
\end{proof}

\subsection{Rigidity and higher idempotent completion}
In the case $\cV=\Spaces$, where full Cauchy completeness agrees with higher idempotent completeness by \cref{thm:fullCauchyIdempotent}, we extend \cref{cor:topleveladjoints} to higher morphisms using the mate-calculus-combinatorics developed in \cref{sec:gray,prop:retractisosandadjoints}:


\begin{theorem}
	\label{thm:nretractrigid}
	Let $n\geq 1$ and $C \in \nCat$ be an $n$-category such that for any $c, c' \in C$, the $(n-1)$-category $\Hom_C(c, c')$ is fully idempotent complete, equivalently fully Cauchy complete. Assume $C$ is an $(n+1)$-retract in $\nCat$ of a rigid $n$-category $D$. Then $C$ is rigid as well.
\end{theorem}
\begin{proof}
	We proceed by induction on $n$, the case $n=1$ being vacuous. Let $s: C \to D$ and $r: D \to C$ exhibit $C$ as an $(n+1)$-retract of $D$. By definition, $\id_C$ is an $n$-retract of $rs$ in $\Fun(C, C)$.
	
	For $c,c'\in C$, it follows from \cref{lem:nretractlocally} that $\Hom_C(c,c')$ is an $n$-retract of $\Hom_D(sc,sc')$ and hence rigid by induction.
	
	Hence, it suffices to prove that any $1$-morphism $f: c \to c'$ in $C$ admits a left and a right adjoint. Consider the evaluation $\Fun(C, C) \times C \to C$ and precompose with the functor $[1] \to C$ marking $f$ and the functor $\Retr_n \to \Fun(C, C)$ exhibiting this $n$-retract datum. After currying we obtain a functor $\Retr_n \to \Arr(C)$ exhibiting $f$ as an $n$-retract of $rs(f)$. But $s(f)$ admits a left and a right adjoint since $D$ is rigid, so because $r$ is an $n$-functor the same is true for $rs(f)$. We conclude using \cref{prop:retractisosandadjoints}(2), since $C$ satisfies its requirements.
\end{proof}

\begin{cor}
	\label{cor:nicrigid}
	If $C$ is a rigid $n$-category, then its full Cauchy completion is also a rigid $n$-category. 
\end{cor}
\begin{proof}
	By induction on hom-categories, it suffices to prove this on the top level, i.e.\ for $\nmCCat$-enriched Cauchy completion.
	From \cref{cor:topleveladjoints}, we know that every $1$-morphism in this Cauchy completion admits left and right adjoints. It remains to show that for $W, W' \in \ICC{C}$, the hom-$(n-1)$-category $\Hom_{\ICC{C}}(W, W')$ is rigid.
	
	But if $W, W'$ are $n$-retracts of representables $\yo_c, \yo_{c'}$ respectively, then $\Hom_{\ICC{C}}(W, W')$ is an $n$-retract of $\Hom_{C}(c, c')$ by $n$-functoriality of the Yoneda functor, combined with \cref{obs:retractionproperties}, and thus rigid by \cref{thm:nretractrigid}. 
\end{proof}

Recall from the discussion after \cref{rem:fullvslocal} that the full Cauchy completion functor $\ICC{(-)}$ is symmetric monoidal, so it sends (commutative) algebras to (commutative) algebras. 
Recall also from \cref{def:rigidncat} that for $n\geq 1$ and $1\leq k\leq\infty$, an $\E_k$-monoidal $n$-category is \emph{rigid} if every object admits both a left and a right dual and every $j$-morphism with $1\leq j\leq n-1$ admits both a left and a right adjoint.

\begin{cor}\label{cor:monoidalCCrigid}
	Let $n\geq 1$ and $1\leq k\leq\infty$. If $A\in \Alg_{\E_k}(\nCat)$ is a rigid $\E_k$-monoidal $n$-category, then its full Cauchy completion $\ICC{A} \in \Alg_{\E_k}(\nCCat)$ is a rigid $\E_k$-monoidal $n$-category as well.
\end{cor}
\begin{proof}
	This follows from \cref{cor:monoidalCCduals,cor:nicrigid}.
\end{proof}

\begin{ex}
	\label{ex:Bhatrigid}
	For $A \in \CAlg(\Cat)$ a rigid symmetric monoidal category, the $(n-1)$-fold delooping $B^{n-1} A$ is a rigid monoidal $n$-category as it does not contain any non-invertible $k$-morphisms for $k < n-1$, and its $(n-1)$-morphisms admit adjoints by assumption. Hence,
	its full Cauchy completion $\ICC{B}^{n-1} A$ is a rigid symmetric monoidal $n$-category as well. In particular all its objects are fully dualizable.
	
	For instance, the category of $n$-vector spaces  $n\mathrm{Vec}_k^{\mathrm{f.d.}}$ introduced in \hyperlink{ex:intro-nvec}{the introduction} is a rigid symmetric monoidal $n$-category.
\end{ex}

\appendix

\section{Localizations of the Gray tensor products and higher retracts of mates}
\label{sec:gray}

The goal of this section is to prove \cref{cor:retractsofmates}; the Beck--Chevalley transformation of a higher retract of a square is a higher retract of a whiskering of the Beck--Chevalley transformation of the square. This is the key technical ingredient of the proof of \cref{prop:retractisosandadjoints}(2) that higher retracts of adjoints are adjoints. 

To achieve this, we first  develop sufficient functorial control over the mate calculus, and a certain strictified form of this mate calculus in which only $1$-cells are allowed to laxly commute while higher cells commute strongly.

\subsection{Localizations of the Gray tensor product}

Given an $n$-category $C$, we define a $1$-lax arrow category fitting between its strong and lax arrow categories:
\[
\Arr(C) \hookrightarrow \Arronelax(C) \hookrightarrow \Arrlax(C)
\]
Informally, its $1$-morphisms are lax commuting squares, but $k$-morphisms for $k\geq 2$ are strongly commuting. It is convenient to work in the generality of $\infty$-categories:

\begin{notat}
	Denote by $\inftyCat$ the category of \emph{$\infty$-categories}, defined as the limit $\lim_{n \in \N} \nCat$ along the maximal sub-$n$-category functors $\nplusCat \to \nCat$. 
	The category $\nCat$ of $n$-categories embeds as the full subcategory of $\inftyCat$ on those sequences $(C_0, C_1, \ldots)$ which stabilize at level $n$. 
\end{notat}

\begin{reminder}[{\cite{campion2023gray}, \cite{narukismash}, \cite{gepnerheine}}]
There is a unique closed (in both arguments) monoidal structure on $\inftyCat$ whose restriction to the full subcategory of \emph{lax cubes} $\{\square^n := (\bD^1) ^{\boxtimes n}\} \subseteq \inftyCat$ agrees with the Gray tensor product for strict $\infty$-categories. We refer to it as the \emph{Gray tensor product} of $\infty$-categories. 
	Denote its left internal hom by $\Funoplax$ and its right internal hom by $\Funlax$, i.e.\
	\[
	\Map_{\inftyCat}(A \boxtimes B, C) \simeq \Map_{\inftyCat}(A, \Funoplax(B, C)) \simeq \Map_{\inftyCat}(B, \Funlax(A, C)) \; .
	\]
\end{reminder}
Here, we follow the conventions from \cite[\S 2]{hopf} and refer to it for more details; in particular, diagrams $\bD^1 \boxtimes \bD^1 \to C$ are laxly commuting squares
\[\begin{tikzcd}
	0 \boxtimes 0 & 1 \boxtimes 0  \\
0 \boxtimes 1 & 1 \boxtimes 1
	\arrow["< \boxtimes 0", from=1-1, to=1-2]
	\arrow["0 \boxtimes <"', from=1-1, to=2-1]
	\arrow["1 \boxtimes <", from=1-2, to=2-2]
	\arrow["< \boxtimes <" description, Rightarrow, from=2-1, to=1-2]
	\arrow["< \boxtimes 1"', from=2-1, to=2-2]
\end{tikzcd}.\]
Hence, e.g.\ an arrow in $\Funoplax([1], C)$ with source $f:a\to b$ and target $g:c\to d$ is a square as above with $0 \boxtimes \mathop{<} = f $ and $ 1 \boxtimes \mathop{<} = g$.

\begin{notat}
	Given an $\infty$-category $C$, we write $\Arroplax(C) := \Funoplax(\bD^1, C)$ for its \emph{oplax arrow category}, $\Arrlax(C) := \Funlax(\bD^1, C)$ for its \emph{lax arrow category} and $\Arr(C):= \Fun(\bD^1, C)$ for its \emph{strong arrow category}. 
\end{notat}


\begin{reminder}[{\cite[Thm. 4.1.9, 4.1.10]{gepnerheine}}]
	\label{prop:Funlaxmono}
	Given $\infty$-categories $C, D$, the canonical map
	\[
	C \boxtimes D \to C \times D
	\]
	induced by the projections $C \boxtimes D \to C \boxtimes * \simeq C$ and $C \boxtimes D \to * \boxtimes D \simeq D$ is an epimorphism in $\inftyCat$. Dually, the functors
	\[
	\Fun(C, D) \to \Funoplax(C, D),
	\qquad
	\Fun(C, D) \to \Funlax(C, D)
	\]
	are monomorphisms in $\inftyCat$, i.e.\ (not necessarily full) subcategory inclusions.
\end{reminder}

We can explicitly describe this epimorphism as a localization.

\begin{defin}
    Given an $\infty$-category $C$ and a set
$
        S=\{\alpha:\bD^{k_\alpha}\to C\}, k_\alpha\geq 1,
$
    of positive-dimensional cells in $C$, we write
    $C\to C[S^{-1}]$ for the epimorphism in $\inftyCat$
    obtained as the pushout
    \[
        \begin{tikzcd}
            \displaystyle\coprod_{\alpha\in S}\bD^{k_\alpha}
                \po \ar[r, "{\coprod_{\alpha\in S}\alpha}"]
                \ar[d]
            & C \ar[d] \\
            \displaystyle\coprod_{\alpha\in S}\bD^{k_\alpha-1}
                \ar[r]
            & C[S^{-1}].
        \end{tikzcd}
    \]
We refer to $C\to C[S^{-1}]$ as the
    \emph{localization of $C$ at $S$}.
\end{defin}

\begin{notat}
    The Gray product
    $\bD^{p_1}\boxtimes\cdots\boxtimes\bD^{p_n}$
    of $n$ disks admits a canonical top-dimensional cell
    \[
        \bD^{p_1+\cdots+p_n}
        \longrightarrow
        \bD^{p_1}\boxtimes\cdots\boxtimes\bD^{p_n}.
    \]
    Given cells $\alpha_i:\bD^{p_i}\to C_i$ in
    $\infty$-categories $C_i$, denote by
    \[
        \chi_{\alpha_1,\ldots,\alpha_n}:
        \bD^{p_1+\cdots+p_n}
        \longrightarrow
        \bD^{p_1}\boxtimes\cdots\boxtimes\bD^{p_n}
        \xrightarrow{\alpha_1\boxtimes\cdots\boxtimes\alpha_n}
        C_1\boxtimes\cdots\boxtimes C_n
    \]
    the induced top-dimensional cell, which we call
    the \emph{interchanger} of the $\alpha_i$.
\end{notat}

\begin{lemma}
\label{lem:graylocalization}
Let $A,B,C\in\inftyCat$ and let $S$ be a set of positive-dimensional cells in $B$.
The canonical map
\[
    A\boxtimes B\boxtimes C\longrightarrow A\boxtimes B[S^{-1}]\boxtimes C
\]
is the localization at the interchangers $\chi_{\alpha,\beta,\gamma}$
for $\beta\in S$ and arbitrary (possibly zero-dimensional) cells $\alpha$ in $A$ and $\gamma$ in $C$.
\end{lemma}
\begin{proof}
For cells $\alpha,\beta,\gamma$ of dimensions $p,k,q$, respectively, with $\beta\in S$,
the image of $\chi_{\alpha,\beta,\gamma}$ factors through
$\bD^p\boxtimes\bD^{k-1}\boxtimes\bD^q$ and is thus invertible.
We show that inverting these cells suffices.

We first treat the case $A=*$, $B=\bD^k$, $S=\{\id_{\bD^k}\}$ and $C=\bD^1$.
We claim that the following square is a pushout:
\[
\begin{tikzcd}[column sep=large]
(\bD^k\times\partial\bD^1)\sqcup\bD^{k+1}
  \po \ar[r, two heads] \ar[d]
& (\bD^{k-1}\times\partial\bD^1)\sqcup\bD^k \ar[d] \\
\bD^k\boxtimes\bD^1 \ar[r, two heads]
& \bD^{k-1}\boxtimes\bD^1.
\end{tikzcd}
\]
Mapping into an arbitrary $\infty$-category $D$, we have to show that a $k$-cell
in $\Arroplax(D)$ is invertible if and only if its two components and its $(k+1)$-cell filler
are invertible. For $k=1$, this follows from \cite[Cor.~4.2.14]{gepnerheine} and pointwise detection of equivalences in $\Arr(D)$: a laxly commuting square defines an invertible morphism in $\Arroplax(D)$ if and only if its filler and its sides are invertible.

For $k\geq 2$, regard our cell as a $(k-1)$-cell in
$\Hom_{\Arroplax(D)}(f,g)$, where $f:x\to y$ and $g:x'\to y'$.
By the pullback description of this hom-category \cite[Cor.~4.1.7]{gepnerheine},
it remains to check that its image in $\Arroplax(\Hom_D(x,y'))$ is invertible.
If the original components are $u$ and $v$, the new components are $vf$ and $gu$,
and the filler is the original filler viewed in $\Hom_D(x,y')$. 
The claim follows by induction on $k$.

For general $C$, it suffices by density of lax cubes \cite[Cor.~2.6]{campion2022cubes}
to take $C=\square^r$. By adjunction, a functor $\bD^k\boxtimes\square^r\to D$
corresponds to a $k$-cell in $(\Arroplax)^r(D)$. Applying the above criterion $r$ times,
it suffices to invert the $\chi_{\id_{\bD^k},\gamma}$ for generating cells $\gamma$
of $\square^r$, including objects.

For arbitrary $B$ and $S$, a functor $B\boxtimes C\to D$ factors through
$B[S^{-1}]\boxtimes C$ iff its adjoint $B\to\Funoplax(C,D)$ inverts every $\beta\in S$.
By the disk case, this amounts to inverting the $\chi_{\beta,\gamma}$ for $\beta\in S$
and all cells $\gamma$ of $C$. This proves the case $A=*$.

The case $C=*$ follows by applying $(-)^{\co}$, which reverses the order of the
Gray factors \cite[Prop.~3.1.7]{gepnerheine}.

Finally, apply the case $C=*$ to the localization
$B\boxtimes C\to B[S^{-1}]\boxtimes C$ at the $\chi_{\beta,\gamma}$.
The claim follows since $\chi_{\alpha,\chi_{\beta,\gamma}}=\chi_{\alpha,\beta,\gamma}$.
\end{proof}

\begin{lemma}
    \label{lem:upoplaxarrows}
    Let $C_1,C_2,D$ be $\infty$-categories.
    A functor
$C_1\boxtimes C_2\longrightarrow D
$
    factors through $C_1\boxtimes C_2 \to C_1\times C_2$ if and only if, for every
    pair of positive-dimensional cells
$
        \alpha:\bD^a\to C_1,
        \beta:\bD^b\to C_2$ with $a,b\geq 1,
$
    the image of their interchanger
    \[
        \bD^{a+b}
        \longrightarrow \bD^a\boxtimes\bD^b
        \xrightarrow{\alpha\boxtimes\beta} C_1\boxtimes C_2
 \to  D
    \]
    is invertible, i.e.\ factors through the epimorphism
    $\bD^{a+b}\to\bD^{a+b-1}$. 
\end{lemma}
In other words, $C_1\times C_2$ is the localization of $C_1\boxtimes C_2$ at the morphisms $\chi_{\alpha, \beta}: \bD^{a+b} \to C_1 \boxtimes C_2$ ranging over all positive-dimensional cells $\alpha:\bD^a \to C_1$ and $\beta: \bD^b \to C_2$. 

\begin{proof}
    If $C_1\boxtimes C_2\to D$ factors through
    $C_1\boxtimes C_2\to C_1\times C_2$, then the images of
    all interchanger cells factor through
    $\bD^a\boxtimes\bD^b\to\bD^a\times\bD^b$ and hence are
    invertible for $a,b\geq 1$, since the latter is a
    $\max\{a,b\}$-category and $a+b>\max\{a,b\}$.

    Since both $-\boxtimes-$ and $-\times-$ preserve colimits
    in each variable, and disks generate $\inftyCat$ under
    colimits, it suffices to prove the converse for disks
    $C_1=\bD^a$ and $C_2=\bD^b$.
    The cases $a=0$ or $b=0$ are immediate, so assume
    $a,b\geq 1$.
    By \cite[Cor.~4.2.14]{gepnerheine}, the map $
        \bD^a\boxtimes\bD^b
        \longrightarrow
        \bD^a\times\bD^b$
    is a pushout of the map
    \[
        \Sigma\left(
            (\bD^{a-1}\times\partial\bD^1\times\bD^{b-1})
            \sqcup_{
                \bD^{a-1}\boxtimes\partial\bD^1
                \boxtimes\bD^{b-1}
            }
            (\bD^{a-1}\boxtimes\bD^1\boxtimes\bD^{b-1})
        \right)
        \longrightarrow
        \Sigma(\bD^{a-1}\times\bD^{b-1}).
    \]
    
    Applying \cref{lem:graylocalization} to $\bD^1\to *$, we see that
    $\bD^{a-1}\boxtimes\bD^1\boxtimes\bD^{b-1}\to\bD^{a-1}\boxtimes\bD^{b-1}$
    is the localization at the cells $\chi_{\alpha,\id_{\bD^1},\beta}$
    for $\alpha:\bD^p\to\bD^{a-1}$ and $\beta:\bD^q\to\bD^{b-1}$ with $p,q\geq 0$.
    Consequently, localizing
    \[
        (\bD^{a-1}\times\partial\bD^1\times\bD^{b-1})
        \sqcup_{
            \bD^{a-1}\boxtimes\partial\bD^1\boxtimes\bD^{b-1}
        }
        (\bD^{a-1}\boxtimes\bD^1\boxtimes\bD^{b-1})
    \]
    at the images of these cells gives
    \[
        \begin{aligned}
            &(\bD^{a-1}\times\partial\bD^1\times\bD^{b-1})
            \sqcup_{
                \bD^{a-1}\boxtimes\partial\bD^1
                \boxtimes\bD^{b-1}
            }
            (\bD^{a-1}\boxtimes\bD^{b-1})
            \\
            &\qquad\simeq
            (\bD^{a-1}\times\bD^{b-1})
            \sqcup_{\bD^{a-1}\boxtimes\bD^{b-1}}
            (\bD^{a-1}\times\bD^{b-1})
            \\
            &\qquad\simeq \bD^{a-1}\times\bD^{b-1}.
        \end{aligned}
    \]
    The last equivalence follows from
    \cref{prop:Funlaxmono}, since
    $\bD^{a-1}\boxtimes\bD^{b-1}
    \to\bD^{a-1}\times\bD^{b-1}$ is an epimorphism.
    Suspending and applying the preceding pushout square
    therefore shows that
    $\bD^a\boxtimes\bD^b\to\bD^a\times\bD^b$
    is localization at the cells
    \[
        \bD^{p+q+2}
        \simeq \Sigma\bD^{p+q+1}
        \xrightarrow{\Sigma\chi_{\alpha,\id_{\bD^1},\beta}}
        \Sigma(
            \bD^{a-1}\boxtimes\bD^1\boxtimes\bD^{b-1}
        )
        \longrightarrow
        \bD^a\boxtimes\bD^b.
    \]

    By naturality, this cell factors through $\Sigma\alpha\boxtimes\Sigma\beta$.
    Every $(p+q+2)$-cell of
    $\bD^{p+1}\boxtimes\bD^{q+1}$ is a composite of whiskerings of the unique
    generating $(p+q+2)$-cell and identities. Thus it suffices to invert
    $\chi_{\Sigma\alpha,\Sigma\beta}$, as desired.
\end{proof}

\begin{defin}\label{def:boxtimesm}
For $m\geq 0$ and  $C, D\in \inftyCat$ define
\[C\boxtimes_m D := C\boxtimes D [ \chi_{\alpha, \beta}^{-1}~|~\alpha: \bD^a \to C, \beta: \bD^b \to D, a, b \geq 1, a+b\geq m+2 ].
\]
\end{defin}
It follows from \cref{lem:upoplaxarrows} that $C\boxtimes_0 D \simeq C \times D$. Hence, the above categories form a  sequence of localizations interpolating between the Gray and the Cartesian product: 
\[
C\boxtimes D \to \ldots \to C \boxtimes_2 D \to C \boxtimes_1 D \to C \boxtimes_0 D = C\times D.
\]

\begin{prop}\label{prop:mlaxadjoints}
For $m\geq 0$ the assignments $C, D \mapsto C \boxtimes_m D$ define a functor  $-\boxtimes_m - : \inftyCat \times \inftyCat \to \inftyCat$. For $C\in \inftyCat$, both $C\boxtimes_m- $ and $-\boxtimes_m C$ admit right adjoints, denoted $\Funmlax(C,-)$ and $\Funmoplax(C,-)$, respectively.  
\end{prop}
\begin{proof}
Since $C\boxtimes D \to C \boxtimes_m D$ are epimorphisms in $\inftyCat$, to show that $-\boxtimes_m-$ defines a `quotient' functor of $-\boxtimes -$, it suffices to show that for functors $C\to C', D\to D'$ the functor $C\boxtimes D \to C' \boxtimes D' \to C' \boxtimes_m D'$ factors (necessarily uniquely) through $C\boxtimes_m D$. This is immediate from the definition. 
We now prove that $-\boxtimes_m C$ has a right adjoint, the proof for $C\boxtimes_m -$ is analogous.

Let $\Theta$ be Joyal's category of pasting diagrams \cite[Def.~1.8]{berger2002cellular}, regarded as a full dense subcategory of $\inftyCat$ \cite[Lem.~2.5]{campion2022cubes}. For $\theta \in \Theta$, define $\Funmoplax(C,D)_{\theta}$ as the full subspace of
$
  \Map_{\inftyCat}(\theta,\Funoplax(C,D))
  \simeq
  \Map_{\inftyCat}(\theta\boxtimes C,D)
$
on those functors for which, for every $a,b\geq 1$ with $a+b>m+1$, every elementary disk $\bD^a\to\theta$ (i.e.\ an inert morphism from a disk), and every functor $\bD^b\to C$, the induced filler
\[
  \bD^{a+b}\longrightarrow
  \bD^a\boxtimes\bD^b\longrightarrow
  \theta\boxtimes C\longrightarrow D
\]
is invertible.  Morphisms in $\Theta$ preserve these subspaces, since composites and whiskerings of invertible cells remain invertible. By its local definition,  $\Funmoplax(C,D)$ remains Segal. Moreover, since the Rezk completeness maps admit sections
\cite[Def.~1.27]{campion2023gray}, any sub-Segal space of a univalent Segal space remains univalent.  Hence $\Funmoplax(C,D)$ defines a
sub-$\infty$-category of $\Funoplax(C,D)$.

Finally, note that a functor $A\to \Funoplax(C,D)$ factors through the subcategory $\Funmoplax(C,D)$ if and only if each of its cells $\bD^a \to A$ does; this unwinds to the condition that the map $A\boxtimes C \to D$ factors through $A\boxtimes_m C$, and hence that $\Funmoplax(C,-)$ is right adjoint to $-\boxtimes_m C$. 
\end{proof}

\begin{conj} We expect a similar analysis can be used to extend $-\boxtimes_m-$ to a closed monoidal structure on $\inftyCat$, interpolating between $\boxtimes$ and $\times$.
\end{conj}

\begin{notat} For an $\infty$-category $C$ and $m \geq 0$, we write $\Arr^{m\oplax}(C):= \Funmoplax(\bD^1, C) $ and $\Arr^{m\lax}(C):= \Funmlax(\bD^1, C)$. 
\end{notat}

For example, objects $s$, $1$-morphisms $s\to t$ and $2$-morphisms in $\Arroneoplax(C)$ are given by diagrams in $C$ of the following shapes:
$$
\begin{tikzcd}[sep=3em]
\bullet \arrow[d, "s"'] \\
\bullet 
\end{tikzcd}
\qquad\qquad
\begin{tikzcd}[sep=3em]
\bullet \arrow[r] \arrow[d, "s"'] &\arrow[d, "t"] \bullet \\
\bullet \arrow[r] \arrow[Rightarrow, ur] & \bullet
\end{tikzcd}
\qquad\qquad
\begin{tikzpicture}[baseline=(middle),scale=0.6]
  \path node[dot] (a) {} node[anchor= south east] {} +(3,0) node[dot] (b) {} node[anchor= south west] {} +(0,-3) node[dot] (c) {} node[anchor= north east] {} +(3,-3) node[dot] (d) {} node[anchor= north west] {}+(0,-1.5) coordinate (middle);
  \path (b) +(-.35,.25) coordinate (alpha1);
  \path (c) +(.35,-.25) coordinate (alpha2);
  \draw[arrow] (a) -- coordinate (l1) node[anchor=east] {$\scriptstyle s$} coordinate[very near end] (r1) (c);
  \draw[arrow] (b) -- coordinate[very near start] (l2) coordinate (r2) node[anchor=west] (rightlable) {$\scriptstyle t$} (d);
  \draw[twoarrow,thin] (l1) -- node[auto,pos=.4,inner sep=1pt] {} (l2);
  \draw[arrow] (a) .. controls +(1.5,.75) and +(-1.5,.75) .. coordinate (ss)  (b);
  \draw[arrow,thin] (c) .. controls +(1.5,.75) and +(-1.5,.75) .. coordinate (ts)  (d);
  \draw[arrow] (c) .. controls +(1.5,-.75) and +(-1.5,-.75) .. coordinate (tt) (d);
  \draw[twoarrowlonger,thin] (ts) --  (tt);
  \draw[arrow,thick] (a) .. controls +(1.5,-.75) and +(-1.5,-.75) .. coordinate (st) (b);
  \draw[twoarrowlonger,thick] (ss) --  (st);
  \draw[twoarrow,thick] (r1) -- node[auto,swap,pos=.6,inner sep=1pt] {} (r2);
\end{tikzpicture} 
$$
In the last diagram, only the $3$-cell filler is required to be invertible. All other displayed cells are non-invertible.

We now study the interaction of the Gray tensor products $\boxtimes_m$ with suspension.

\begin{prop}
\label{prop:localizedsuspension}
Let $A$ be an $\infty$-category and $m\geq 1$. The following squares are pushouts.
\[
\begin{tikzcd}[column sep=large, row sep=2em]
\partial\bD^1\times\bD^1
  \po \arrow[r] \arrow[d, two heads]
& (\Sigma A)\boxtimes\bD^1
  \po \arrow[r, two heads] \arrow[d, two heads]
& (\Sigma A)\boxtimes_m\bD^1 \arrow[d, two heads] \\
\partial\bD^1 \arrow[r]
& \Sigma(A\boxtimes\bD^1) \arrow[r, two heads]
& \Sigma(A\boxtimes_{m-1}\bD^1).
\end{tikzcd}
\]
In particular, all vertical arrows are epimorphisms, since the leftmost one is. 
\end{prop}
\begin{proof}
The left square is a pushout by \cite[Prop.~3.6.1(2), Thm.~3.6.8(3)]{gepnerheine}.

For the right square, observe that every non-invertible positive-dimensional cell of $\Sigma A$ is of the form $\Sigma\alpha$ for a cell $\alpha:\bD^a\to A$. The middle vertical functor sends $\chi_{\Sigma\alpha,\id_{\bD^1}}$ to $\Sigma\chi_{\alpha,\id_{\bD^1}}$. Thus pushing out the upper right horizontal localization amounts to inverting the cells $\Sigma\chi_{\alpha,\id_{\bD^1}}$ for $a\geq m$ in $\Sigma(A \boxtimes \bD^1)$. By the universal property of suspension, this gives the suspension of the localization of $A\boxtimes\bD^1$ at the $\chi_{\alpha,\id_{\bD^1}}$ for $a\geq m$, i.e.\ $\Sigma(A\boxtimes_{m-1}\bD^1)$.
\end{proof}

\begin{obs}
\label{obs:suspendedarrows}
For $m\geq 1$ and objects $c,d$ of an $\infty$-category $C$, there is a canonical identification
\[
\Hom_{\Arrmoplax(C)}(\id_c,\id_d)
\simeq \Arr^{(m-1)\oplax}(\Hom_C(c,d)).
\]
Indeed, this follows from the outer square of \cref{prop:localizedsuspension} and the universal property of suspension.
\end{obs}

\begin{rem}
More generally, a similar analysis shows that for $m\geq 1$ and morphisms $f:c\to d$ and $g:c'\to d'$ in $C$, the identification of \cite[Cor.~4.1.7]{gepnerheine} restricts to a pullback square
\[
\begin{tikzcd}[column sep=large, row sep=large]
\Hom_{\Arrmoplax(C)}(f,g)
  \pb \arrow[r] \arrow[d]
& \Arr^{(m-1)\oplax}(\Hom_C(c,d'))
  \arrow[d, "{(\ev_0,\ev_1)}"] \\
\Hom_C(c,c')\times\Hom_C(d,d')
  \arrow[r, "{(s,t)\mapsto(tf,gs)}"']
& \Hom_C(c,d')\times\Hom_C(c,d').
\end{tikzcd}
\]
\end{rem}

\newcommand\sh{\mathrm{sh}}
The \emph{shear map} $\sh:\bD^1\boxtimes\bD^1\longrightarrow\bD^1\boxtimes\bD^1$ is given by the following lax square in $\bD^1\boxtimes\bD^1$.
\[
\begin{tikzcd}[scale=0.5]
0 \boxtimes 0 \arrow[r] \arrow[dd, equal]
& 1 \boxtimes 0 \arrow[r]
& 1 \boxtimes 1 \arrow[dd, equal] \\
& & \\
0 \boxtimes 0 \arrow[r] \arrow[uurr, Rightarrow]
& 0 \boxtimes 1 \arrow[r]
& 1 \boxtimes 1.
\end{tikzcd}
\]
Thus $\sh$ collapses the vertical edges and fixes the generating $2$-cell.

\begin{lemma}
\label{prop:shear}
For every $\infty$-category $A$ and $m\geq 1$, the shear map induces a dashed factorization
\[
\begin{tikzcd}[column sep=large, row sep=2em]
A\boxtimes\bD^1\boxtimes\bD^1
  \arrow[r, "A\boxtimes\sh"] \arrow[d, two heads]
& A\boxtimes\bD^1\boxtimes\bD^1
  \arrow[d, two heads] \\
(A\boxtimes\bD^1)\boxtimes_m\bD^1
  \arrow[r, dashed, "{\sh_{A,m}}"']
& (A\boxtimes\bD^1)\boxtimes_m\bD^1.
\end{tikzcd}
\]
\end{lemma}
\begin{proof}
Since all four corners preserve colimits in $A$, we may assume that $A=\bD^k$. As in the proof of \cref{prop:mlaxadjoints}, it suffices to check this on interchangers with $\id_{\bD^1}$  of generating $b$-cells of $\bD^k\boxtimes\bD^1$  for $b\geq m+1$. These are either of the form
\[
\chi_{\alpha,i,\id_{\bD^1}}\quad (i=0,1)
\qquad\text{or}\qquad
\chi_{\alpha,\id_{\bD^1},\id_{\bD^1}}.
\]
The top horizontal functor sends the former to identities and fixes the latter. The right vertical functor then inverts the latter. 
\end{proof}

\subsection{Mate calculus}
In this section we establish a mate calculus for $\infty$-categories which keeps track of strongly commuting squares.

\begin{notat}
For an $\infty$-category $C$ we write $\Arr^{\mathrm{L}}(C) \subseteq \Arr(C):= \Fun(\bD^1, C) $ for the full subcategory of the (strong) arrow category on the left adjoint $1$-morphisms in $C$. 
\end{notat}
In the following, we will construct a functor $\Arr^{\mathrm{L}}(C) \to \Arroneoplax(C)$ that sends an arrow to its right adjoint and a commuting square to its oplax mate square. The target records that the higher comparison cells remain invertible, although the mate of a commuting square need not be invertible.

Recall that we write $\Adj$ for the walking adjunction $2$-category, see~\cite{riehlverity}, and write $i_l: \bD^1 \to \Adj$ and $i_r: \bD^1 \to \Adj$ for the $1$-morphism in $\Adj$ representing the left, resp. right adjoint. 

\begin{reminder}[{\cite[Prop.~3.3]{hopf}}]
	\label{reminder:matecalculus}
	For $C$ an $\infty$-category, restriction along the functor $i_l:\bD^1\to\Adj$ induces a sub-$\infty$-category inclusion
	\[
	i_l^*: \Funoplax(\Adj,C)\longrightarrow\Funoplax(\bD^1,C),
	\]
	whose image consists of those $k$-morphisms for which the associated top-dimensional $(k+1)$-morphism is a left adjoint in $C$, and whose source and target $(k-1)$-morphisms satisfy the analogous condition.
	
\end{reminder}

\begin{prop}
	\label{prop:pullbackadjoints}
	For an $\infty$-category $C$, the projection to the second component
	\[
	\Funoplax(\Adj, C) \times_{\Funoplax(\bD^1, C)} \Fun(\bD^1, C) \to \Fun(\bD^1, C)
	\]
 (where the pullback is taken along $i_l^*$) is fully faithful and identifies its domain with the full subcategory $\Arr^{\mathrm{L}}(C) \subseteq \Fun(\bD^1, C)$ on the left adjoint arrows in $C$. 
\end{prop}
\begin{proof}
By \cref{reminder:matecalculus} and \cref{prop:Funlaxmono}, both the functor $i_l^*: \Funoplax(\Adj, C) \to \Funoplax(\bD^1, C)$ and the functor $\Fun(\bD^1, C) \to \Funoplax(\bD^1, C)$ are subcategory inclusions. Hence, it suffices to calculate their intersection in $\Funoplax(\bD^1, C)$. But since any invertible $(k+1)$-cell is left and right adjoint, for $k\geq1$ the condition on the top-dimensional filler is automatic for $k$-cells in $\Fun(\bD^1,C)$. Thus only the condition on objects remains, where we obtain precisely the left adjoint $1$-morphisms.
\end{proof}

\begin{lemma}
\label{lem:unit2invertible}
Let $C$ be an $\infty$-category and $F: \Adj\longrightarrow\Funlax(\bD^1,C)$ a functor whose restriction along the inclusion of the left adjoint $i_l: \bD^1 \to \Adj$ factors through
$\Fun(\bD^1,C)$. Then the functor $F$ factors through 
the subcategory $\Fun^{1\mathrm{lax}}(\bD^1,C) \hookrightarrow \Funlax(\bD^1, C)$.
\end{lemma}

Equivalently, the canonical map  $\bD^1 \boxtimes \Adj \to \bD^1 \boxtimes \Adj \sqcup_{\bD^1 \boxtimes \bD^1} (\bD^1 \times \bD^1)$ factors through $\bD^1 \boxtimes_1 \Adj$. 

\begin{proof}
Since $\Adj$ is a $2$-category and all $2$-cells are generated under composition and whiskering from the unit and counit, it suffices to show that for the unit, resp.\ counit $2$-cell $\bD^2 \to \Adj$ the filler $\bD^3 \to \bD^1 \boxtimes \bD^2 \to \bD^1 \boxtimes \Adj \to C$ is invertible. 

By \cite[Lemma 6.1.5]{narukismash}, translated to our conventions, see~\cite[\S~3.1]{hopf},  a map $\bD^1 \boxtimes \bD^1 \to C$ given by a lax square 
\[
\begin{tikzcd}[sep=3em]
\bullet \arrow[r, "g"] \arrow[d, "f"'] &\arrow[d, "f'"] \bullet \\
\bullet \arrow[r, "g'"] \arrow[Rightarrow, ur, "\alpha"] & \bullet
\end{tikzcd}
\]
extends (uniquely) over $i_l: \bD^1 \to \Adj$ to a functor $\bD^1 \boxtimes \Adj \to C$ if and only if $f$ and $f'$ admit right adjoint $1$-morphisms $f^\rR$ and $f'^\rR$ and $\alpha: g' f \Rightarrow f'g$ admits a right adjoint $2$-morphism $\alpha^\rR$ in $C$. 
The proof of \cite[Lemma 6.1.5]{narukismash} further identifies the filler $3$-cells $\bD^3 \to \bD^1 \boxtimes \bD^2 \to \bD^1 \boxtimes \Adj$ associated to the unit and counit $\bD^2 \to \Adj$  (denoted $\widetilde{\eta}$ and $\widetilde{\epsilon}$ in loc.\ cit.) as whiskerings of the unit and counit of $\alpha \dashv \alpha^\rR$ composed with invertible $3$-cells implementing triangle identities. Hence, assuming that our original square  factors through $\bD^1 \times \bD^1$, i.e.\  $\alpha$ is invertible, it follows that so are the units and counits of $\alpha \dashv \alpha^\rR$ and hence the filler $3$-cells. 
\end{proof}

\begin{prop}
\label{prop:mate2lax}
Let $C$ be an $\infty$-category. The composite
\[
\Funoplax(\Adj,C)
\times_{\Funoplax(\bD^1, C)}\Fun(\bD^1, C)
\longrightarrow
\Funoplax(\Adj,C)
\xrightarrow{i_r^*}\Funoplax(\bD^1, C),
\]
where the pullback is taken along $i_l^*$, factors through $\Funoneoplax(\bD^1, C) \hookrightarrow \Funoplax(\bD^1, C)$. 
\end{prop}

\begin{proof}
For $k\geq 1$ set  $\Cube^k:=( \bD^1)^{\boxtimes k}$. Since the map $\bD^k \to \Cube^k$ picking out the unique non-trivial $k$-dimensional cell admits a retraction by \cite[Thm.~2.2]{campion2022cubes},  it suffices to show that for every $k\geq 2$ and every  functor 
\[
\Cube^k\boxtimes\Adj\longrightarrow C
\]
whose restriction along $i_l: \bD^1 \to \Adj$  factors through
$\Cube^k \boxtimes \bD^1 \to \Cube^k\times\bD^1$,  the cell $\bD^{k+1} \to \Cube^{k+1} =  \Cube^k \boxtimes \bD^1 \xrightarrow{\id\boxtimes i_r} \Cube^k \boxtimes \Adj \to C$ is invertible.

We first prove this for $k=2$, i.e.\ for a functor $\bD_a^1 \boxtimes \bD_b^1 \boxtimes \Adj \to C$, where the subscripts distinguish the tensor factors. We first show that the corresponding functor $\bD_b^1 \boxtimes \Adj \to \Funlax(\bD_a^1,C)$ factors through the subcategory $\Funonelax(\bD_a^1,C)$. Indeed, after restricting along $i_l:\bD^1\to\Adj$ and using the canonical map
\[
\bD_a^1 \boxtimes (\bD_b^1 \times \bD^1)
\longrightarrow
(\bD_a^1 \boxtimes \bD_b^1) \times \bD^1
\]
induced by the projections, the associated square $\bD_b^1 \boxtimes \bD^1 \to \Funlax(\bD_a^1,C)$ factors through $\bD_b^1 \times \bD^1$ and hence strictly commutes in $\Funlax(\bD_a^1,C)$. Since $\Funonelax(\bD_a^1,C)\hookrightarrow\Funlax(\bD_a^1,C)$ contains all objects, $1$-morphisms, and invertible $2$-cells, this square factors through a strictly commuting square in $\Funonelax(\bD_a^1,C)$.
By \cite[Lem.~6.1.5]{narukismash}, to factor the diagram $\bD_b^1 \boxtimes \Adj \to \Funlax(\bD_a^1, C)$ through $\Funonelax(\bD_a^1, C)$,  it therefore suffices to show that the two boundary adjunctions $\Adj\to\Funlax(\bD_a^1,C)$ factor through this subcategory; this follows from \cref{lem:unit2invertible}.
Restricting the resulting functor along $i_r:\bD^1\to\Adj$, we conclude that the filler cell
\[
\bD^3 \longrightarrow
\bD_a^1 \boxtimes \bD_b^1 \boxtimes \bD^1
\longrightarrow C
\]
is invertible, proving the $k=2$ claim.

For $k>2$, let $E:= \Funlax(\Cube^{k-2}, C)$. Our functor hence induces a functor $\Cube^2 \boxtimes \Adj \to E$ whose restriction along $i_l$ factors through $\Cube^2 \times \bD^1$ (using the canonical map $\Cube^{k-2} \boxtimes(\Cube^2 \times \bD^1) \to (\Cube^{k-2} \boxtimes \Cube^2) \times \bD^1$ induced by the projections). Thus, by the $k=2$ case, the $3$-cell $\bD^3 \to \Cube^2 \boxtimes \bD^1 \xrightarrow{\id\boxtimes i_r}
\Cube^2\boxtimes\Adj \to E$ is invertible. Hence, so is the interchanger $\bD^{k+1} \to \Cube^{k-2} \boxtimes \bD^3 \to \Cube^{k-2} \boxtimes \Cube^{3}  \to \Cube^{k-2} \boxtimes E$ and thus also its composite with the evaluation map $\Cube^{k-2} \boxtimes E \to C$. But that composite is our top cell in $C$. 
\end{proof}

	Combining \cref{prop:pullbackadjoints,prop:mate2lax}, we therefore obtain the following: 

\begin{cor}
	\label{cor:mates}
There is a functor 
	\[
	\Arr^{\mathrm L}(C)\longrightarrow\Arroneoplax(C)
	\]
	that sends a left adjoint arrow to its right adjoint and a commutative square to its mate square.
\end{cor}

\subsection{Higher retracts of mates}
The main goal of this section is to prove \cref{cor:retractsofmates}.

\begin{prop}\label{prop:oplaxarrowretracts}
Let $C$ be an $\infty$-category and $n\geq 1$.  If $f: c \to d$ is an $n$-retract of $g: c' \to d'$ in $\Arroplax(C)$, with $n$-section and $n$-retraction given by

\[
\begin{tikzcd}
c
  \arrow[r, "s"]
  \arrow[d, "f"']
&
c'
  \arrow[r, "r"]
  \arrow[d, "g"]
&
c
  \arrow[d, "f"]
\\
d
  \arrow[r, "s"']
  \arrow[ur, Rightarrow, "\sigma" description]
&
d'
  \arrow[r, "r"']
  \arrow[ur, Rightarrow, "\rho" description]
&
d
\end{tikzcd}
\]
	then $f$ is an $n$-retract of $r g s$ in $\Hom_C(c, d)$.
\end{prop}
\begin{proof}
We induct over $n$, including the case $n=0$, where the section and retraction are inverse equivalences and the claim is clear. For $n\geq 1$, by definition, $\id_f$ is an $(n-1)$-retract of $\rho \circ \sigma$ in $\Hom_{\Arroplax(C)}(f,f)$. Using  \cite[Cor. 4.1.7]{gepnerheine} to identify
\[ \Hom_{\Arroplax(C)}(f, f) \simeq (\Hom_C(c, c) \times \Hom_C(d,d)) \times_{\Hom_C(c,d) \times \Hom_C(c,d)} \Arroplax(\Hom_C(c,d)) \]
this in particular exhibits $\id_f$ as an $(n-1)$-retract of $\rho s \circ r \sigma : rsf \Rightarrow  frs $ in $\Arroplax(\Hom_C(c,d))$. Applying the induction hypothesis, this exhibits $\id_f$ as an $(n-1)$-retract of \[f \Rightarrow rsf \xRightarrow{r \sigma} rgs \xRightarrow{\rho s} frs \Rightarrow f\] in $\Hom_{\Hom_C(c,d)}(f,f)$. Thus, the $2$-morphisms $f\Rightarrow rsf \Rightarrow rgs$ and $rgs \Rightarrow frs \Rightarrow f$ exhibit $f$ as an $n$-retract of $rgs$ in $\Hom_C(c,d)$.
\end{proof}

\begin{obs}
\label{obs:universalcellretract}
Applying \cref{prop:oplaxarrowretracts} to the universal case $C=\Retr_n\boxtimes\bD^1$ yields a functor $\Sigma\Retr_n\to\Retr_n\boxtimes\bD^1$ fitting into a commutative square
\[
\begin{tikzcd}[column sep=large, row sep=2em]
\partial\bD^1
  \arrow[r] \arrow[d, "0\boxtimes\partial\bD^1"']
& \Sigma\Retr_n \arrow[d] \\
\Retr_n\boxtimes\partial\bD^1 \arrow[r]
& \Retr_n\boxtimes\bD^1.
\end{tikzcd}
\]
\end{obs}

\begin{obs}
\label{obs:retractfactorization}
Applying $-\boxtimes_1\bD^1$ to the functor from \cref{obs:universalcellretract} and composing with the shear map from \cref{prop:shear} yields the following factorization.
\[
\begin{tikzcd}[column sep=7.5em, row sep=2em]
(\Sigma\Retr_n)\boxtimes_1\bD^1
  \arrow[r] \arrow[d, two heads]
& (\Retr_n\boxtimes\bD^1)\boxtimes_1\bD^1
  \arrow[d, "{\sh_{\Retr_n,1}}"] \\
\Sigma(\Retr_n\times\bD^1)
  \arrow[r, dashed]
& (\Retr_n\boxtimes\bD^1)\boxtimes_1\bD^1.
\end{tikzcd}
\]
The left vertical epimorphism is constructed in \cref{prop:localizedsuspension} for $A=\Retr_n$ and $m=1$. Since $\sh$ collapses the vertical edges, the composite along the top and right collapses both copies of $\bD^1$ in $\partial\bD^1\times\bD^1$. The dashed factorization thus follows from the outer square of \cref{prop:localizedsuspension}.
\end{obs}

\begin{cor}
\label{cor:retractsofmates}
Let $C$ be an $\infty$-category and $n\geq 1$. Consider a functor $\Retr_n \to \Funoplax(\bD^1, \Arr(C))$ exhibiting the left commutative square as an $n$-retract of the right commutative square
\[
\begin{tikzcd}
  c_{00} \ar[r, "h"] \ar[d, "f"']
    & c_{10} \ar[d, "f'"] \\
  c_{01} \ar[r, "h'"']
    & c_{11}
\end{tikzcd}
\hspace{2cm}
\begin{tikzcd}
  c'_{00} \ar[r, "k"] \ar[d, "g"']
    & c'_{10} \ar[d, "g'"] \\
  c'_{01} \ar[r, "k'"']
    & c'_{11}
\end{tikzcd}.
\]
Assume that the vertical maps $f, f', g, g'$ admit right adjoints, and denote the associated Beck--Chevalley maps by 	$
\beta : k g^\rR \to g'^{\rR} g' k g^{\rR} \simeq g'^{\rR} k' g g^{\rR} \to  g'^{\rR} k'
$ and $
\beta' : h f^\rR  \to   f'^{\rR} h'
$. Then, $\beta'$ is an $n$-retract in $\Arr(\Hom_C(c_{01},c_{10}))$ of the whiskering $r_{10}\beta s_{01}$, where $s_{01}:c_{01}\to c'_{01}$ and $r_{10}:c'_{10}\to c_{10}$ are part of the original $n$-retraction.
\end{cor}
\begin{proof}
We are given a functor $\Retr_n \boxtimes \bD^1 \to \Arr(C)$ that by assumption factors through the full subcategory $\Arr^{\mathrm L}(C)$ on the left adjoint arrows. Postcomposing with the functor $\Arr^{\mathrm L}(C) \to \Arroneoplax(C)$ from \cref{cor:mates} sending left adjoint arrows in $C$ to their right adjoints and squares to their mates yields a functor $\Retr_n \boxtimes \bD^1 \to \Arroneoplax(C)$, i.e.\ a functor $(\Retr_n \boxtimes \bD^1) \boxtimes_1 \bD^1 \to C$.
Precomposing with the dashed functor of \cref{obs:retractfactorization} yields a functor
\[
\Sigma(\Retr_n\times\bD^1)\longrightarrow
(\Retr_n\boxtimes\bD^1)\boxtimes_1\bD^1\longrightarrow C.
\]
This unwinds to the desired functor $\Retr_n\to\Arr(\Hom_C(c_{01},c_{10}))$ sending $0$ to $\beta'$ and $1$ to $r_{10}\beta s_{01}$.
\end{proof}

\begin{obs}\label{obs:retractsofmatesfinite}
We will typically only use \cref{cor:retractsofmates}
when $C$ is an $n$-category and we are given a functor
$\Retr_n \to \Fun(\bD^1 \times \bD^1, C)$, in which case
the induced $n$-retract in $\Arr(\Hom_C(c_{01}, c_{10}))$
is in fact an $(n-1)$-retract by \cref{obs:retractdimension}
since the latter is an $(n-1)$-category.
\end{obs}

\bibliographystyle{alpha}
\bibliography{masterbib}

@misc{coolappendix,
	title={Modular categories as representations of the 3-dimensional bordism 2-category},
	author={Bartlett, Bruce and Douglas, Christopher L. and Schommer-Pries, Christopher J. and Vicary, Jamie},
	howpublished={\href{https://arxiv.org/abs/1509.06811}{arXiv:1509.06811}},
	year={2015}
}

@article{turaev1992state,
	title={State sum invariants of 3-manifolds and quantum $6j$-symbols},
	author={Turaev, Vladimir G. and Viro, Oleg Ya.},
	journal={Topology},
	volume={31},
	number={4},
	pages={865--902},
	year={1992}
}

@article{barrett1996invariants,
	title={Invariants of piecewise-linear 3-manifolds},
	author={Barrett, John W. and Westbury, Bruce W.},
	journal={Transactions of the American Mathematical Society},
	volume={348},
	number={10},
	pages={3997--4022},
	year={1996},
	note = {\href{https://arxiv.org/abs/hep-th/9311155}{arXiv:hep-th/9311155}}
}

@misc{heinespectra,
	title={Stable homotopy theory of higher categories},
	author={Heine, Hadrian},
	howpublished={\href{https://arxiv.org/abs/2605.05195}{arXiv:2605.05195}},
	year={2026}
}

@article {dsps,
	AUTHOR = {Douglas, Christopher L. and Schommer-Pries, Christopher and
	Snyder, Noah},
	TITLE = {Dualizable tensor categories},
	JOURNAL = {Mem. Amer. Math. Soc.},
	FJOURNAL = {Memoirs of the American Mathematical Society},
	VOLUME = {268},
	YEAR = {2020},
	NUMBER = {1308},
	PAGES = {vii+88},
	ISSN = {0065-9266,1947-6221},
	ISBN = {978-1-4704-4361-0; 978-1-4704-6347-2},
	MRCLASS = {57R56 (16D90 17B37 18M15 55U30 57K35 57R15)},
	MRNUMBER = {4254952},
	MRREVIEWER = {J\v ir\'i\ Rosick\'y},
	DOI = {10.1090/memo/1308},
	URL = {https://doi.org/10.1090/memo/1308},
	note = {\href{https://arxiv.org/abs/1312.7188}{arXiv:1312.7188}}
}

@article{orbifold2,
	title={Orbifolds of $n$-dimensional defect {TQFTs}},
	author={Carqueville, Nils and Runkel, Ingo and Schaumann, Gregor},
	journal={Geometry \& Topology},
	volume={23},
	number={2},
	pages={781--864},
	year={2019},
	publisher={Mathematical Sciences Publishers},
	note = {\href{https://arxiv.org/abs/1705.06085}{arXiv:1705.06085}}
}

@article{orbifold1,
	title={Orbifold completion of defect bicategories},
	author={Carqueville, Nils and Runkel, Ingo},
	journal={Quantum Topology},
	volume={7},
	number={2},
	pages={203--279},
	year={2016},
	note = {\href{https://arxiv.org/abs/1210.6363}{arXiv:1210.6363}}
}

@inproceedings{orbifOld,
	title={Defect lines, dualities, and generalised orbifolds},
	author={Fr{\"o}hlich, J{\"u}rg and Fuchs, J{\"u}rgen and Runkel, Ingo and Schweigert, Christoph},
	booktitle={XVIth International Congress on Mathematical Physics},
	pages={608--613},
	year={2010},
	organization={World Scientific},
	note = {\href{https://arxiv.org/abs/0909.5013}{arXiv:0909.5013}}
}

@article {twistedambi,
	AUTHOR = {Cnossen, Bastiaan},
	TITLE = {Twisted ambidexterity in equivariant homotopy theory},
	JOURNAL = {J. Topol.},
	FJOURNAL = {Journal of Topology},
	VOLUME = {19},
	YEAR = {2026},
	NUMBER = {2},
	PAGES = {Paper No. e70083, 61},
	ISSN = {1753-8416,1753-8424},
	MRCLASS = {55U30 (55P91 55U35)},
	MRNUMBER = {5086794},
	DOI = {10.1112/topo.70083},
	URL = {https://doi.org/10.1112/topo.70083},
	note = {\href{https://arxiv.org/abs/2303.00736}{arXiv:2303.00736}}
}

@misc{hopkinslurie,
	title={Ambidexterity in {$K(n)$}-local stable homotopy theory},
	author={Hopkins, Michael and Lurie, Jacob},
	howpublished={\url{https://www.math.ias.edu/~lurie/papers/Ambidexterity.pdf}},
	year={2013}
}

@misc{gepnerheine,
	title={Oriented category theory},
	author={Gepner, David and Heine, Hadrian},
	howpublished={\href{https://arxiv.org/abs/2510.10504}{arXiv:2510.10504}},
	year={2025}
}

@misc{pushouts,
	title={Fully faithful functors and pushouts of $\infty$-categories},
	author={Haine, Peter J. and Ramzi, Maxime and Steinebrunner, Jan},
	howpublished={\href{https://arxiv.org/abs/2503.03916}{arXiv:2503.03916}},
	year={2025}
}

@misc{ramzi2024locally,
	title={Locally rigid $\infty$-categories},
	author={Ramzi, Maxime},
	howpublished={\href{https://arxiv.org/abs/2410.21524}{arXiv:2410.21524}},
	year={2024}
}

@misc{hopf,
	title={How to build a {Hopf} algebra},
	author={Johnson-Freyd, Theo and Reutter, David},
	howpublished={\href{https://arxiv.org/abs/2508.16787}{arXiv:2508.16787}},
	year={2025}
}

@misc{campion2023gray,
	title={The {Gray} tensor product of $(\infty, n)$-categories},
	author={Campion, Timothy},
	howpublished={\href{https://arxiv.org/abs/2311.00205}{arXiv:2311.00205}},
	year={2023}
	}

@article {lawvere,
	AUTHOR = {Lawvere, F. William},
	TITLE = {Metric spaces, generalized logic, and closed categories},
	JOURNAL = {Rend. Sem. Mat. Fis. Milano},
	FJOURNAL = {Rendiconti del Seminario Matematico e Fisico di Milano},
	VOLUME = {43},
	YEAR = {1973},
	PAGES = {135--166},
	ISSN = {0370-7377},
	MRCLASS = {18D15 (54E25)},
	MRNUMBER = {352214},
	DOI = {10.1007/BF02924844},
	URL = {https://doi.org/10.1007/BF02924844},
	}

@article {riehlverity,
	AUTHOR = {Riehl, Emily and Verity, Dominic},
	TITLE = {Homotopy coherent adjunctions and the formal theory of monads},
	JOURNAL = {Adv. Math.},
	FJOURNAL = {Advances in Mathematics},
	VOLUME = {286},
	YEAR = {2016},
	PAGES = {802--888},
	ISSN = {0001-8708,1090-2082},
	MRCLASS = {18G55 (18C15 55U10 55U35 55U40)},
	MRNUMBER = {3415698},
	MRREVIEWER = {R.\ H.\ Street},
	DOI = {10.1016/j.aim.2015.09.011},
	URL = {https://doi.org/10.1016/j.aim.2015.09.011},
	note = {\href{https://arxiv.org/abs/1310.8279}{arXiv:1310.8279}}
	}

@misc{narukismash,
	title={The algebra of categorical spectra},
	author={Masuda, Naruki},
	howpublished={\href{https://arxiv.org/abs/2605.03114}{arXiv:2605.03114}},
	year={2026}
	}

@incollection{lack2companion,
   author = {Stephen Lack}, title = {A 2-Categories Companion},
   booktitle = {Towards Higher Categories}, year = {2010}, pages = {105--191},
   publisher = {Springer},
   eprint = {math/0702535}, archivePrefix = {arXiv},
   note = {\href{https://arxiv.org/abs/math/0702535}{arXiv:math/0702535}}}

@misc{schreibercohesive,
   author = {Urs Schreiber},
   title = {Differential cohomology in a cohesive infinity-topos},
   year = {2013}, eprint = {1310.7930}, archivePrefix = {arXiv},
   url = {https://arxiv.org/abs/1310.7930},
   howpublished = {\href{https://arxiv.org/abs/1310.7930}{arXiv:1310.7930}}}

@misc{brinkcondensed,
   author = {Emma Brink}, title = {Condensed Group Cohomology},
   year = {2025}, eprint = {2512.03648}, archivePrefix = {arXiv},
   url = {https://arxiv.org/abs/2512.03648},
   howpublished = {\href{https://arxiv.org/abs/2512.03648}{arXiv:2512.03648}}}

@misc{stefanichtannaka,
	title={Tannaka duality and 1-affineness},
	author={Stefanich, Germ{\'a}n},
	howpublished={\href{https://arxiv.org/abs/2311.04515}{arXiv:2311.04515}},
	year={2023}
	}

@article {loop,
	AUTHOR = {Gepner, David and Groth, Moritz and Nikolaus, Thomas},
	TITLE = {Universality of multiplicative infinite loop space machines},
	JOURNAL = {Algebr. Geom. Topol.},
	FJOURNAL = {Algebraic \& Geometric Topology},
	VOLUME = {15},
	YEAR = {2015},
	NUMBER = {6},
	PAGES = {3107--3153},
	ISSN = {1472-2747,1472-2739},
	MRCLASS = {55P48 (19D23 55P43)},
	MRNUMBER = {3450758},
	MRREVIEWER = {John\ A.\ Lind},
	DOI = {10.2140/agt.2015.15.3107},
	URL = {https://doi.org/10.2140/agt.2015.15.3107},
	note = {\href{https://arxiv.org/abs/1305.4550}{arXiv:1305.4550}}
	}

@misc{bienriched,
	title={On bi-enriched $\infty$-categories},
	author={Heine, Hadrian},
	howpublished={\href{https://arxiv.org/abs/2406.09832}{arXiv:2406.09832}},
	year={2024}
	}

@misc{heineweighted,
	title={The higher algebra of weighted colimits},
	author={Heine, Hadrian},
	howpublished={\href{https://arxiv.org/abs/2406.08925}{arXiv:2406.08925}},
	year={2024}
	}

@article{joyal2002quasi,
	title={Quasi-categories and {Kan} complexes},
	author={Joyal, Andr{\'e}},
	journal={Journal of Pure and Applied Algebra},
	volume={175},
	number={1-3},
	pages={207--222},
	year={2002},
	publisher={Elsevier}
	}

@book {gr,
	AUTHOR = {Gaitsgory, Dennis and Rozenblyum, Nick},
	TITLE = {A study in derived algebraic geometry. {V}ol. {I}.
	{C}orrespondences and duality},
	SERIES = {Mathematical Surveys and Monographs},
	VOLUME = {221},
	PUBLISHER = {American Mathematical Society, Providence, RI},
	YEAR = {2017},
	PAGES = {xl+533},
	ISBN = {978-1-4704-3569-1},
	MRCLASS = {14F05 (18D05 18G55)},
	MRNUMBER = {3701352},
	MRREVIEWER = {Adrian\ Langer},
	DOI = {10.1090/surv/221.1},
	URL = {https://doi.org/10.1090/surv/221.1},
	}

@article {fernandomate,
	AUTHOR = {Abell\'an, Fernando and Gagna, Andrea and Haugseng, Rune},
	TITLE = {Straightening for lax transformations and adjunctions of
	{$(\infty,2)$}-categories},
	JOURNAL = {Selecta Math. (N.S.)},
	FJOURNAL = {Selecta Mathematica. New Series},
	VOLUME = {31},
	YEAR = {2025},
	NUMBER = {4},
	PAGES = {Paper No. 85, 81},
	ISSN = {1022-1824,1420-9020},
	MRCLASS = {18N65},
	MRNUMBER = {4958559},
	DOI = {10.1007/s00029-025-01084-z},
	URL = {https://doi.org/10.1007/s00029-025-01084-z},
	note = {\href{https://arxiv.org/abs/2404.03971}{arXiv:2404.03971}}
	}

@misc{ramzi2024dualizable,
	title={Dualizable presentable $\infty$-categories},
	author={Ramzi, Maxime},
	howpublished={\href{https://arxiv.org/abs/2410.21537}{arXiv:2410.21537}},
	year={2024}
	}

@article{ben2024naturality,
	title={Naturality of the $\infty$-categorical enriched {Yoneda} embedding},
	author={Ben-Moshe, Shay},
	journal={Journal of Pure and Applied Algebra},
	volume={228},
	number={6},
	pages={107625},
	year={2024},
	publisher={Elsevier},
	note = {\href{https://arxiv.org/abs/2301.00601}{arXiv:2301.00601}}
	}

@misc{gaiotto,
	title={Condensations in higher categories},
	author={Gaiotto, Davide and Johnson-Freyd, Theo},
	howpublished={\href{https://arxiv.org/abs/1905.09566}{arXiv:1905.09566}},
	year={2019}
	}

@misc{presentablen,
	title={Presentable $(\infty, n)$-categories},
	author={Stefanich, Germ{\'a}n},
	howpublished={\href{https://arxiv.org/abs/2011.03035}{arXiv:2011.03035}},
	year={2020}
	}

@article{ambidexterity,
	title={Ambidexterity and height},
	author={Carmeli, Shachar and Schlank, Tomer M. and Yanovski, Lior},
	journal={Advances in Mathematics},
	volume={385},
	pages={107763},
	year={2021},
	publisher={Elsevier},
	note = {\href{https://arxiv.org/abs/2007.13089}{arXiv:2007.13089}}
	}

@misc{stockall2025large,
	title={Large condensation in enriched $\infty$-categories},
	author={Stockall, Devon},
	howpublished={\href{https://arxiv.org/abs/2506.23632}{arXiv:2506.23632}},
	year={2025}
	}

@misc{markedalgebras,
	title={Enriched $\infty$-operads as marked algebras},
	author={Zetto, Markus},
	howpublished={\href{https://arxiv.org/abs/2607.06676}{arXiv:2607.06676}},
	year={2026}
	}

@misc{marked,
	title={Enriched $\infty$-categories as marked module categories},
	author={Reutter, David and Zetto, Markus},
	howpublished={\href{https://arxiv.org/abs/2501.07697}{arXiv:2501.07697}},
	year={2025}
	}

@article {heinemonads,
	AUTHOR = {Heine, Hadrian},
	TITLE = {A derived {M}ilnor-{M}oore theorem},
	JOURNAL = {Selecta Math. (N.S.)},
	FJOURNAL = {Selecta Mathematica. New Series},
	VOLUME = {32},
	YEAR = {2026},
	NUMBER = {2},
	PAGES = {Paper No. 39, 101},
	ISSN = {1022-1824,1420-9020},
	MRCLASS = {18N70},
	MRNUMBER = {5060174},
	DOI = {10.1007/s00029-026-01145-x},
	URL = {https://doi.org/10.1007/s00029-026-01145-x},
	note = {\href{https://arxiv.org/abs/2408.06917}{arXiv:2408.06917}}
	}

@article{rectification,
	title={Rectification of enriched $\infty$-categories},
	author={Haugseng, Rune},
	journal={Algebraic \& Geometric Topology},
	volume={15},
	number={4},
	pages={1931--1982},
	year={2015},
	publisher={Mathematical Sciences Publishers},
	note = {\href{https://arxiv.org/abs/1312.3881}{arXiv:1312.3881}}
	}

@misc{macpherson2019operad,
	title={The operad that corepresents enrichment},
	author={Macpherson, Andrew W.},
	howpublished={\href{https://arxiv.org/abs/1902.08881}{arXiv:1902.08881}},
	year={2019}
	}

@incollection{flagged,
	title={Flagged higher categories},
	author={Ayala, David and Francis, John},
	booktitle={Topology and Quantum Theory in Interaction},
	series={Contemporary Mathematics},
	publisher={American Mathematical Society},
	volume={718},
	pages={137--173},
	year={2018},
	note = {\href{https://arxiv.org/abs/1801.08973}{arXiv:1801.08973}}
	}

@misc{soergel,
	title={A braided monoidal $(\infty,2)$-category of {Soergel} bimodules},
	author={Liu, Yu Leon and Mazel-Gee, Aaron and Reutter, David and Stroppel, Catharina and Wedrich, Paul},
	howpublished={\href{https://arxiv.org/abs/2401.02956}{arXiv:2401.02956}},
	year={2024}
	}

@article{redshift,
	title={Higher semiadditive algebraic {K-theory} and redshift},
	author={Ben-Moshe, Shay and Schlank, Tomer M.},
	journal={Compositio Mathematica},
	volume={160},
	number={2},
	pages={237--287},
	year={2024},
	publisher={London Mathematical Society},
	note = {\href{https://arxiv.org/abs/2111.10203}{arXiv:2111.10203}}
	}

@article{hinich,
	title={Yoneda lemma for enriched $\infty$-categories},
	author={Hinich, Vladimir},
	journal={Advances in Mathematics},
	volume={367},
	pages={107129},
	year={2020},
	publisher={Elsevier},
	note = {\href{https://arxiv.org/abs/1805.07635}{arXiv:1805.07635}}
	}

@article {heine,
	AUTHOR = {Heine, Hadrian},
	TITLE = {An equivalence between enriched {$\infty$}-categories and
	{$\infty$}-categories with weak action},
	JOURNAL = {Adv. Math.},
	FJOURNAL = {Advances in Mathematics},
	VOLUME = {417},
	YEAR = {2023},
	PAGES = {Paper No. 108941, 140},
	ISSN = {0001-8708,1090-2082},
	MRCLASS = {18N60 (18N70)},
	MRNUMBER = {4554672},
	DOI = {10.1016/j.aim.2023.108941},
	URL = {https://doi.org/10.1016/j.aim.2023.108941},
	note = {\href{https://arxiv.org/abs/2009.02428}{arXiv:2009.02428}}
	}

@misc{berman,
	title={Enriched infinity categories {I}: enriched presheaves},
	author={Berman, John D.},
	howpublished={\href{https://arxiv.org/abs/2008.11323}{arXiv:2008.11323}},
	year={2020}
	}

@phdthesis{stefanich,
	title={Higher quasicoherent sheaves},
	author={Stefanich, Germ{\'a}n},
	year={2021},
	school={University of California, Berkeley}
	}

@misc{haugseng2023tensor,
	title={On the tensor product of enriched $\infty$-categories}, 
	author={Rune Haugseng},
	year={2023},
	eprint={2311.13362},
	archivePrefix={arXiv},
	primaryClass={math.CT},
	howpublished = {\href{https://arxiv.org/abs/2311.13362}{arXiv:2311.13362}}
	}

@book{HTT,
	title={Higher topos theory},
	author={Lurie, Jacob},
	year={2009},
	publisher={Princeton University Press},
	note = {\href{https://arxiv.org/abs/math/0608040}{arXiv:math/0608040}}
	}

@misc{HA,
	title={Higher algebra},
	author={Lurie, Jacob},
	year={2017},
	howpublished={\url{https://www.math.ias.edu/~lurie/papers/HA.pdf}}
	}

@misc{kerodon,
	title        = {Kerodon},
	author       = {Jacob Lurie},
	howpublished = {\url{https://kerodon.net}},
	year         = {2018},
	}

@article{haugseng,
	title={Enriched $\infty$-categories via non-symmetric $\infty$-operads},
	author={Gepner, David and Haugseng, Rune},
	journal={Advances in Mathematics},
	volume={279},
	pages={575--716},
	year={2015},
	publisher={Elsevier},
	note = {\href{https://arxiv.org/abs/1312.3178}{arXiv:1312.3178}}
	}

@misc{cobo,
	doi = {10.48550/ARXIV.0905.0465},
	
	url = {https://arxiv.org/abs/0905.0465},
	
	author = {Lurie, Jacob},
	
	title = {On the Classification of Topological Field Theories},
	
	publisher = {arXiv},
	
	year = {2009},
	
	copyright = {arXiv.org perpetual, non-exclusive license},
	howpublished = {\href{https://arxiv.org/abs/0905.0465}{arXiv:0905.0465}}
	}

@misc{BSP,
  author = {Barwick, Clark and Schommer-Pries, Christopher},
  title = {On the unicity of the theory of higher categories},
  howpublished = {\href{https://arxiv.org/abs/1112.0040v6}{arXiv:1112.0040v6}},
  year = {2020},
  url = {https://arxiv.org/abs/1112.0040v6}
}

@phdthesis{araujo,
  author = {Ara{\'u}jo, Manuel},
  title = {Coherence for 3-dualizable objects},
  school = {University of Oxford},
  year = {2017},
  url = {https://ora.ox.ac.uk/objects/uuid:a4b8f8de-a8e3-48c3-a742-82316a7bd8eb}
}

@phdthesis{zettothesis,
  author = {Zetto, Markus},
  title = {{Cauchy}-completions and higher fusion categories},
  school = {Universit{\"a}t Hamburg},
  year = {2026},
  url = {https://markus-zetto.com/thesis-rootfile.pdf}
}

@article{scheimbauerstempfhuber,
  author = {Scheimbauer, Claudia and Stempfhuber, Thomas},
  title = {Relative field theories via relative dualizability},
  journal = {Letters in Mathematical Physics},
  volume = {115},
  pages = {65},
  year = {2025},
  doi = {10.1007/s11005-025-01948-7},
  note = {\href{https://arxiv.org/abs/2312.05051}{arXiv:2312.05051}}
}

@misc{campion2022cubes,
  author = {Campion, Tim},
  title = {Cubes are dense in {$(\infty,\infty)$-categories}},
  howpublished = {\href{https://arxiv.org/abs/2209.09376}{arXiv:2209.09376}},
  year = {2022}
}

@misc{higherfusion,
  author = {Reutter, David and Zetto, Markus},
  title = {Higher fusion categories},
  note = {in preparation}
}

@article{tillmann,
  author = {Tillmann, Ulrike},
  title = {{$S$}-structures for {$k$}-linear categories and the definition of a modular functor},
  journal = {J. London Math. Soc. (2)},
  volume = {58},
  number = {1},
  pages = {208--228},
  year = {1998},
  doi = {10.1112/S0024610798006383},
  note = {\href{https://arxiv.org/abs/math/9802089}{arXiv:math/9802089}}
}

@article{berger2002cellular,
  author = {Berger, Clemens},
  title = {A cellular nerve for higher categories},
  journal = {Advances in Mathematics},
  volume = {169},
  number = {1},
  pages = {118--175},
  year = {2002},
  doi = {10.1006/aima.2001.2056}
}

\end{document}